\documentclass{amsart}
\usepackage{graphicx,amsmath,amsthm,amssymb,enumerate,subcaption}

\newcommand{\al}{\alpha}      
\newcommand{\be} {\beta}       

\newcommand{\ga}{\gamma}    

\newcommand{\de}{\delta}

\newcommand{\vep}{\varepsilon}

\newcommand{\ka}{\kappa}
\newcommand{\la}{\lambda}      
\newcommand{\La}{\Lambda}

\newcommand{\si}{\sigma}       
\newcommand{\Si}{\Sigma}

\newcommand{\om}{\omega}
\newcommand{\Om}{\Omega}

\newcommand{\SU}{{\mathcal U}}

\newcommand{\SX}{{\mathcal X}}

\newcommand{\N}{\mathbb{N}}
\newcommand{\R}{\mathbb{R}}

\newcommand{\Z}{\mathbb{Z}}

\newcommand{\wt}{\widetilde}
\newcommand{\ov}{\overline}

\usepackage[percent]{overpic}
\usepackage[all,cmtip]{xy}
\usepackage{tikz-cd}
\usetikzlibrary{arrows.meta}
\newcommand{\leaderline}[5][black]{%
  \put(0,0){\begin{tikzpicture}[x=\unitlength,y=\unitlength,overlay]
    \draw[#1,line width=.3pt,-{Stealth[length=3.5pt,width=2.5pt]}] (#2,#3) -- (#4,#5);
  \end{tikzpicture}}}

\usepackage[margin=1.2in]{geometry}
\usepackage{etoc}
\etocsettocstyle{\begin{center}\normalfont\scshape\large\contentsname\end{center}\medskip}{}
\etocsetstyle{section}
  {}                                   
  {}                                   
  {\noindent\etocnumber\quad\etocname\dotfill\etocpage\par}  
  {\medskip}                           

\etocsetstyle{subsection}
  {}
  {}
  {\noindent\hspace{2.2em}\etocnumber\quad\etocname\dotfill\etocpage\par}
  {}
\usepackage[svgnames,dvipsnames]{xcolor}
\usepackage{comment}
\usepackage{hyperref}
\usepackage{wasysym}
\hypersetup{colorlinks=true,
allcolors=NavyBlue}

\newcommand{\st}{\;|\;}

\newcommand{\Ch}{\widehat{C}}

\newcommand{\cirr}[1]{\text{\textcircled{\scriptsize #1}}}

\definecolor{figorange}{HTML}{D1600F}
\definecolor{figblue}{HTML}{2A78D6}
\definecolor{figpurple}{HTML}{7B4FB8}

\newcommand{\mk}[4][figorange]{%
  \put(#2,#3){\makebox(0,0){\tikz\node[circle,draw=#1,fill=white,
        line width=.6pt,inner sep=0pt,minimum size=1.5em,text=#1]{#4};}}}

\newtheorem{THM}{Theorem}

\newtheorem*{theoremHC}{Theorem HC}
\newtheorem{thm}{Theorem}[section]
\newtheorem{lemma}[thm]{Lemma}
\newtheorem{prop}[thm]{Proposition}
\newtheorem{qst}[thm]{Question}
\newtheorem{cor}[thm]{Corollary}
\newtheorem{conj}[thm]{Conjecture}

\theoremstyle{definition}
\newtheorem{remark}[thm]{Remark}

\newtheorem{definition}[thm]{Definition}

\title[Discontinuity of the prime end rotation number]{Discontinuity of the prime end rotation number of a Conley attractor in the Lozi family}\thanks{This work was supported by the National Science Centre, Poland (NCN), grant no. 2019/34/E/ST1/00237: ``Topological and Dynamical Properties in Parameterized Families of Non-Hyperbolic Attractors: the inverse limit approach''.}
\author{Jan P. Boro\'{n}ski}
\author{Dyi-Shing Ou}
\email{jan.boronski@uj.edu.pl}
\address{Faculty of Mathematics and Computer Science, Jagiellonian University in Krak\'ow,
ul. Łojasiewicza 6, 30-348 Kraków, Poland -- and -- National Supercomputing Centre IT4Innovations, Division of the University of Ostrava, 30. dubna 22, 70103 Ostrava, Czech Republic}

\author{Nelson Schuback}
\email{nelson.schuback@uj.edu.pl}
\address{Faculty of Mathematics and Computer Science, Jagiellonian University in Krak\'ow,
ul. Łojasiewicza 6, 30-348 Kraków, Poland}
\author{Alexandre Trilles}
\email{alexandre.trilles@uj.edu.pl}
\address{Faculty of Mathematics and Computer Science, Jagiellonian University in Krak\'ow,
ul. Łojasiewicza 6, 30-348 Kraków, Poland}
\date{\today}

\begin{document}

\begin{abstract}
We study the orientation-preserving Lozi maps, a two-parameter family of piecewise affine homeomorphisms of the plane. On an explicit set of parameters we consider the spinning attractor $\mathcal{X}$, an invariant non-separating continuum that is an attractor in the sense of Conley and contains every compact invariant set that avoids a certain saddle fixed point. We prove that its prime end rotation number equals $1/2$ on an open region of parameters, and $1/3$ on an arc contained in its boundary, along which a $3$-periodic orbit is born in a border-collision bifurcation. In consequence, this rotation number is discontinuous, and so is the spinning attractor in the Hausdorff metric. This gives a negative answer to the Lozi analogue of a problem of J.~A.~Yorke on H\'enon attractors. To the best of our knowledge, this is the first explicit family of plane homeomorphisms in which the prime end rotation number of a non-separating attractor is shown to be discontinuous. Although the rotation number is the same for all maps on the arc where it equals $1/3$, we show that these maps fall into infinitely many topological conjugacy classes. Combining the two results, we construct smooth one-parameter subfamilies of Lozi maps along which the prime end rotation number is discontinuous exactly on a Cantor set of parameters, whose Lebesgue measure can be arbitrarily close to full, at maps that belong to infinitely many conjugacy classes. This contrasts with the isolated jumps conjectured by Alligood and Yorke for typical families of diffeomorphisms.
\end{abstract}


\maketitle

\tableofcontents

\section{Introduction}
\subsection{The Lozi family}

In 1978, Lozi \cite{Lozi78} introduced a two-parameter family of piecewise affine homeomorphisms of the plane as a piecewise linear model of the H\'enon family. In 1980, Misiurewicz \cite{Mis80} proved that for an explicit open set of parameters the Lozi maps admit strange attractors. Since then the Lozi family has served as a testing ground for questions about non-hyperbolic attractors in the plane. We refer the reader to \cite{Ishii97a,Ishii97b,MisiurewiczStimac2016} for kneading theory, to \cite{Yildiz11} for the discontinuity of topological entropy, to \cite{Young85,Rychlik83} for invariant measures, to \cite{BS21} for tree models of the attractors, to \cite{BYG98,GS20,GS21} for robust chaos, and to \cite{Ou22} for the order in which periodic orbits are created.

The Lozi family is also a special case of the two-dimensional border-collision normal form of Nusse and Yorke \cite{NY92}. Near a border collision of a fixed point, a continuous piecewise smooth map of the plane is approximated, to leading order, by this normal form, which is affine on each side of a switching line \cite{NY92,Simpson10}. Piecewise smooth maps arise in models of mechanical systems with impacts or friction and of switching electronic circuits; see \cite{dBBCK08}. In a border-collision bifurcation a periodic orbit hits the switching line, and it may be created, destroyed, or replaced by an orbit of a different period; for instance, a period-two orbit may be replaced by a period-three orbit \cite{NY92}. The phenomenon described in the present paper is organized by a border collision, and it can be seen as a transition of this kind taking place on the circle of prime ends of the attractor. Namely, when the parameter reaches the bifurcation curve, a periodic orbit of period two on that circle is replaced by a periodic orbit of period three (Theorem~\ref{thmA}).

Throughout the paper we write the Lozi maps in the form
\begin{equation}\label{eq:lozi}
  f_{a,b}(x,y) \;=\; \bigl(-a|x| - by + (a-b-1),\; x\bigr),
\end{equation}
whose Jacobian determinant is $b$. We restrict to $0<b\le1$, so that $f_{a,b}$ is orientation-preserving. We write $\Lambda_+$ and $\Lambda_-$ for the affine maps that agree with $f_{a,b}$ on $\{x\ge0\}$ and on $\{x\le0\}$, respectively. For $a>b+1$ each of them has a hyperbolic fixed point, $z_+\in\{x>0\}$ and $z_-=(-1,-1)$, respectively, and these are the two fixed points of $f_{a,b}$. The linear change of coordinates $(x,y)\mapsto\frac{1}{a-b-1}\,(x,\,-by)$ conjugates \eqref{eq:lozi} to $(x,y)\mapsto(1+y-a|x|,\,-bx)$, that is, to the more familiar form $L_{a,B}(x,y)=(1+y-a|x|,\,Bx)$ with $B=-b$. Since $\det DL_{a,B}=-B$, the orientation-preserving Lozi maps are those with $B<0$, while the theorem of Misiurewicz concerns the orientation-reversing case $B>0$.

The orientation-preserving case has received less attention. In 1998, Cao and Liu \cite{CaoLiu} extended the result of Misiurewicz to orientation-preserving Lozi maps with $b>0$ small; see also the discussion in \cite{Kuc23}. In 2021, Glendinning and Simpson \cite{GS21} constructed a forward invariant triangle and an invariant expanding cone for the orientation-preserving border-collision normal form, and hence for the orientation-preserving Lozi maps. They obtained an attractor with a positive Lyapunov exponent on an explicit open set of parameters. Under the additional assumption $a>(b+2)/\sqrt2$, they proved that the closure of the unstable manifold of $z_+$ is an attractor on which the map is transitive. In 2023, Kucharski \cite{Kuc23} proved that for an open set of parameters with $\sqrt2<a<2$ the closure of the unstable manifold of a fixed point is a strange attractor, and that on an open subset accumulating at $(a,B)=(2,0)$ this attractor varies continuously with the parameters in the Hausdorff metric. In the present paper we show that elsewhere in the orientation-preserving parameter space the attractor may vary discontinuously, together with its prime end rotation number; see Theorem~\ref{thmA}.

\subsection{Prime ends and the accessible rotation number}\label{ss:primeends}

Recall that a \emph{continuum} is a compact connected metric space, and that a plane continuum $K$ is \emph{non-separating} if $\mathbb{R}^2\setminus K$ is connected. Let $K\subset\mathbb{R}^2$ be a nondegenerate non-separating continuum, invariant under an orientation-preserving homeomorphism $f$ of the plane, and let $U=\mathbb{R}^2\setminus K$. In 1913, Carath\'eodory \cite{Cara13} introduced the prime ends of simply connected domains. They form an ideal boundary $\mathbb{P}(U)$ of $U$, which is a topological circle, in such a way that $(U\cup\{\infty\})\sqcup\mathbb{P}(U)$ is a closed disk, and $f$ induces a homeomorphism $\hat f$ of $\mathbb{P}(U)$. Concretely, a conformal map $\phi$ from $\{|w|>1\}\cup\{\infty\}$ onto $U\cup\{\infty\}$ with $\phi(\infty)=\infty$ identifies $\mathbb{P}(U)$ with the unit circle, and we orient $\mathbb{P}(U)$ by the counterclockwise orientation of that circle. Since $f$ preserves orientation, so does $\hat f$, and its Poincar\'e rotation number
\[
  \rho(K) \;:=\; \rho\bigl(\hat f|_{\mathbb{P}(U)}\bigr)\in\mathbb{R}/\mathbb{Z}
\]
is called the \emph{prime end rotation number} of $K$. It is the \emph{exterior} prime end rotation number in the sense of \cite{Barge93}. If $K$ is an attractor and $\rho(K)\ne0$, then $K$ is called a \emph{rotational attractor}.

The prime end rotation number is one of the important invariants in the study of boundary dynamics of surface homeomorphisms. In 1982, Mather \cite{Mather82} gave a topological account of the theory of Carath\'eodory suited for dynamical applications. Barge and Gillette \cite{BG91} and Koropecki \cite{Kor16} studied the realization of rational prime end rotation numbers by periodic orbits, Matsumoto \cite{Mat12} (see also \cite{HC16}) located the prime end rotation number in the rotation interval, and Koropecki, Le~Calvez and Nassiri \cite{KLN15} used prime ends to resolve Walker's conjecture; see also \cite{KoropeckiNassiri2018} and \cite{APAK}.

The prime end rotation number can be read off from the orbits of $K$ itself. A point $p\in K$ is \emph{accessible} from $U$ if there is an arc $\alpha$ with endpoint $p$ and $\alpha\setminus\{p\}\subset U$; such an arc is called an \emph{access} to $p$. Accessible points are dense in $\partial U$. We shall use the following standard facts; see \cite{Mather82}, \cite[Ch.~2]{Pom92} and \cite[\S11.1]{KH95}.
\begin{enumerate}[(P1)]
\item Every access $\alpha$ to a point $p$ determines a prime end $\mathfrak{p}_{[\alpha]}\in\mathbb{P}(U)$, whose principal set is $\{p\}$. Two accesses $\alpha$ and $\alpha'$ to $p$ determine the same prime end if and only if, for every neighborhood $V$ of $p$, some arc in $U\cap V$ joins $\alpha\setminus\{p\}$ to $\alpha'\setminus\{p\}$; in particular, an access and each of its subarcs ending at $p$ determine the same prime end.
\item $\hat f(\mathfrak{p}_{[\alpha]})=\mathfrak{p}_{[f(\alpha)]}$ for every access $\alpha$, and $f$ maps the principal set of each prime end $\mathfrak{p}$ onto the principal set of $\hat f(\mathfrak{p})$.
\item Let $\Gamma_1,\dots,\Gamma_k$ be pairwise disjoint closed sets such that each $\Gamma_j$ is homeomorphic to $[0,\infty)$, meets $K$ only in its endpoint $p_j$, and coincides with a straight ray outside a compact set, the directions of these rays being pairwise distinct. Then the prime ends determined by $\Gamma_1,\dots,\Gamma_k$ (that is, by their compact subarcs ending at $p_1,\dots,p_k$) have the same cyclic order on $\mathbb{P}(U)$ as the directions of the rays on the circle of directions, both circles being oriented counterclockwise. (To see this, pull the $\Gamma_j$ back by $\phi$, which near $\infty$ is a rotation composed with a homothety, up to bounded terms.)
\item (Poincar\'e) If an orientation-preserving circle homeomorphism has a periodic point of least period $q$, then its rotation number is $p/q$ for an integer $0\le p<q$ coprime to $q$, and it maps each point of such an orbit to the $p$-th point after it in the positive cyclic order of the orbit.
\end{enumerate}
In consequence, $\rho(K)$ can be computed from an accessible periodic point with an invariant access. Namely, if $p$ has least period $q$ and $f^q$ maps an access $\alpha$ to $p$ into itself, then by (P1) and (P2) the prime end $\mathfrak{p}_{[\alpha]}$ is a periodic point of $\hat f$ of least period $q$, and by (P3) and (P4) the cyclic order of its orbit, read off from suitable rays, determines $\rho(K)$. Theorem~\ref{thmA} below is proved along these lines. Note that the sign of $\rho$ depends on the orientation chosen for $\mathbb{P}(U)$; since $\frac12\neq\pm\frac13$ in $\mathbb{R}/\mathbb{Z}$, our conclusions about discontinuity do not.

A deeper link between prime ends and orbits is provided by the following result of Hern\'andez-Corbato from 2019. It is stated for the half-open annulus $\mathbb{A}=S^1\times[0,1)$.

\begin{theoremHC}[\cite{HC19}]
Let $f$ be an orientation-preserving homeomorphism of $\mathbb{A}$ and let $Y\subset\mathbb{A}$ be a closed $f$-invariant set such that $\mathbb{A}\setminus Y$ is homeomorphic to $\mathbb{A}$. Then either every point of $Y$ that is accessible from $\mathbb{A}\setminus Y$ and has a relatively compact forward semi-orbit has a well-defined forward rotation number, equal to the prime end rotation number, or the same holds for backward semi-orbits.
\end{theoremHC}

Theorem HC justifies the name \emph{accessible rotation number} for $\rho$: a computation of $\rho$ is a statement about the orbits one sees when approaching the attractor from outside.

\subsection{The continuity problem}\label{ss:continuity}
In 1993, Barge \cite{Barge93} studied the prime end rotation numbers of the attractors of the orientation-preserving H\'enon maps
\[ H_{a,b}(x,y) \;=\; \bigl(1+y-ax^2,\; -bx\bigr) \]
with $1<a<2$ and $b>0$ small. For these parameters the attracting set $\Lambda(a,b)$ is a nowhere dense non-separating plane continuum, and Barge denotes by $\rho_e(a,b)$ its exterior prime end rotation number. He recorded the following problem, which goes back to J.~A.~Yorke.

\begin{qst}[J.~A.~Yorke; see {\cite[p.~16]{Barge93}}]\label{q:yorke}
Is the prime end rotation number $\rho_e(a,b)$ of the H\'enon attractor a continuous function of the parameters?
\end{qst}
Question~\ref{q:yorke} remains open, and most of the work on it has been partial or numerical. In 1988 and 1993, Alligood and Sauer \cite{AS88,AS93} computed rotation numbers of periodic orbits of the H\'enon maps and accessible rotation numbers for chaotic states. In 1992, Alligood and Yorke \cite{AY92} studied accessible saddles on fractal basin boundaries, and formulated the following conjecture on the rotation number of the accessible points of an attractor, which is its prime end rotation number in our terminology.
\begin{conj}[Alligood--Yorke {\cite[\S4, p.~388]{AY92}}]\label{conj:AY}
For a typical area-contracting plane diffeomorphism depending on a parameter $\lambda$, the rotation number $\rho(\lambda)$ of an attractor varies continuously, except possibly at a discrete set of values of $\lambda$, and is irrational for a non-empty set of values of $\lambda$ of measure zero.
\end{conj}

Different than Question~\ref{q:yorke}, Conjecture~\ref{conj:AY} also allows for the possibility that the prime end rotation number of an attractor jumps, but only at isolated parameters. Question~\ref{q:yorke} and Conjecture~\ref{conj:AY} are the motivation for the present paper, in which we study the continuity of the prime end rotation number for the Lozi family, a piecewise affine counterpart of the H\'enon family.

Two results of \cite{Barge93} are relevant for us. The first one is a general continuity criterion \cite[Prop.~2.2]{Barge93}: \emph{if $F_a$, $a\in J$, is a continuous one-parameter family of orientation-preserving homeomorphisms of the plane, and $\Lambda(a)$ is a nondegenerate non-separating plane continuum invariant under $F_a$ that varies continuously with $a$ in the Hausdorff metric, then $a\mapsto\rho_e\bigl(F_a,\Lambda(a)\bigr)$ is continuous.} The proof is an intersection number count. For an arc $\gamma$ accessing $\Lambda(a)$ from its complement one has $\bigl|\,i(F_a^n\circ\gamma,\gamma)/n-\rho_e(a)\bigr|\le 2/n$, an estimate uniform in the parameter, and Hausdorff convergence of the $\Lambda(a)$ allows the accessing arcs to be chosen convergent as well. The argument is local in the parameter: it gives continuity of $\rho_e$ at every $a_0$ at which $a\mapsto\Lambda(a)$ is continuous in the Hausdorff metric, and this is the form in which we shall use it. Barge combines this criterion with the mechanism that produces Hausdorff continuity in the smooth setting, namely a hyperbolic saddle $p(a)$ depending continuously on $a$, a continuously varying trapping region $B(a)$, and the identification $\Lambda(a)=\overline{W^u(p(a))}=\bigcap_{n\ge0}F_a^n(B(a))$; the trapping region gives upper semicontinuity, and the continuity of local unstable manifolds gives lower semicontinuity. In consequence, $\rho_e$ is continuous for such families \cite[Prop.~2.3, Cor.~2.4]{Barge93}. Read contrapositively, the criterion says that a discontinuity of the prime end rotation number can only occur together with a discontinuity of the invariant continuum, and indeed of the local basin of attraction \cite[p.~16]{Barge93}.

The second result is an explicit computation in the one-dimensional limit. Using inverse limits and the approximation theorem of Brown, Barge embeds the $b=0$ H\'enon family in a family $F_{a,b}$, $b\ge0$, of plane homeomorphisms that are topologically conjugate to $H_{a,b}$ near the attractor when $b>0$. He proves \cite[Thm.~3.2]{Barge93} that $a\mapsto\rho_e(a,0)$ is continuous on $(1,2)$, with $\rho_e(a,0)\to\frac12$ as $a\to1^+$ and $\rho_e(a,0)\to1$ as $a\to2^-$ (as real numbers, for his choice of lift), that $\rho_e(a,b)\to\rho_e(a,0)$ as $b\to0^+$ for every $a\in(1,2)$, and that the prime end homeomorphism is a Denjoy homeomorphism when $\rho_e(a,0)$ is irrational. The computation identifies $\rho_e(a,0)$ with the rotation number of an explicit monotone degree-one circle map. Thus, in the one-dimensional limit every value between $\frac12$ and $1$ is attained and no discontinuity is visible. For $b>0$ the problem remained open, as did the question whether $\rho_e$ is ever irrational. We refer the reader to \cite{Barge87,BH95,BS21,BS23,dCLM,LM,LM2} for the topology of H\'enon attractors and their inverse limit models. Note that the value $\frac12$ obtained in \cite{Barge93} as $a\to1^+$, where the attractor is an arc through a fixed point with negative unstable eigenvalue, arises by a mechanism closely analogous to the one that gives $\rho=\frac12$ in Theorem~\ref{thmA} below. 

The families of attractors about which the most is known are inverse limits of unimodal maps, embedded in the plane by the Brown--Barge--Martin construction. In 2013, Boyland, de~Carvalho and Hall \cite{BdCH13} realized the natural extensions of a family of unimodal maps as the global attractors of a continuously varying family of plane homeomorphisms. In \cite{BdCH17} they gave a complete description of the prime ends of these embeddings; in particular, the prime end rotation number is the height of the kneading sequence, and so it depends monotonically on the parameter. They also proved statistical stability for the resulting attractors derived from tent maps \cite{BdCH20}; see also \cite{BdCH16} for rotation sets of a related family of torus homeomorphisms. In 2020, the first named author, \v{C}in\v{c} and Liu \cite{BCL19} constructed a parametrized family of rotational attractors that are Lakes of Wada continua, whose exterior prime end rotation number is strictly increasing in the parameter, and, from the reduced Arnol'd family, Birkhoff-like cofrontier attractors with two distinct irrational prime end rotation numbers for uncountably many parameters. In 2022, \v{C}in\v{c} and Oprocha \cite{CO22} constructed a continuously varying family of pseudo-arc attractors whose prime end rotation numbers vary continuously in $[0,\frac12]$. In all of these constructions the dependence on the parameter is controlled by the construction itself.

A related, but different, setting is that of Birkhoff attractors of dissipative twist maps of the annulus. In 1988, Le~Calvez \cite{LeCalvez88} associated with the Birkhoff attractor two rotation numbers $\rho^-$ and $\rho^+$, related to the points that are radially accessible from below and from above \cite[\S5.1]{LeCalvez88}, and proved that the Birkhoff attractor depends lower semicontinuously, but not continuously, on the map in the $C^1$ topology. Recently, Bernardi, Florio and Leguil \cite{BFL25} showed that for dissipative billiards in convex tables the Birkhoff attractor is a normally contracted manifold under strong dissipation, for a generic table with pinched curvature, and that it is generically complicated, both topologically and dynamically, under mild dissipation. Hausdorff discontinuity of attractors is thus classical in that setting. However, we did not find in the literature a result asserting that $\rho^-$ or $\rho^+$ jumps. Moreover, Birkhoff attractors separate the annulus, while our continua are non-separating and carry a single circle of prime ends.

To the best of our knowledge, before the present paper there was no explicit family of plane homeomorphisms for which the prime end rotation number of a non-separating attractor was known to be discontinuous.

Barge's criterion also tells us where to look for such an example. Wherever the attractors of a family are known to vary continuously in the Hausdorff metric, their prime end rotation numbers vary continuously as well, by \cite[Prop.~2.2]{Barge93}. For the orientation-preserving Lozi family this excludes the region of Kucharski \cite{Kuc23} described above. Glendinning and Simpson \cite{GS20} gave conditions under which a chaotic attractor of a piecewise smooth family varies continuously in the Hausdorff metric, as a sharpening of the notion of robust chaos. They illustrated them on coupled skew tent maps, on the orientation-reversing Lozi maps in the parameter region of Misiurewicz, and numerically on the border-collision normal form. A discontinuity of $\rho$ must therefore be sought where the mechanism behind \cite[Prop.~2.3]{Barge93}, a continuously varying hyperbolic saddle whose unstable manifold fills out the attractor, may break down. Border-collision bifurcations are natural candidates: at such a bifurcation a periodic orbit is created on the switching line, and the corresponding iterate of the map is not differentiable at it. The parameters we exhibit lie on such a curve, along which a period-three orbit is born.

\subsection{Main results}
Fix $(a,b)$ in the region $P_{\mathrm{het}}$ of \S\ref{ss:regions}, on which $0<b\le1$ and $a>\max\{b+1,\,2b+\frac12\}$, write $f=f_{a,b}$, and let $\lambda=\frac12\bigl(a+\sqrt{a^2-4b}\,\bigr)>1$ be the expanding eigenvalue at $z_-$. In Section~\ref{sec:renorm_model} we construct a closed triangle $T$ bounded by three lines: the lines through $z_-$ in its stable and unstable eigendirections (the formal stable and unstable manifolds of $z_-$), and the image of the latter under $\Lambda_+$. By Lemma~\ref{lem:T-invariance}, $f(T)\subset T$ if and only if $(\lambda-1)\bigl(\lambda-1+\frac{2b}{\lambda}\bigr)\le1-b$, and we work on the region $P_{\mathrm{att}}$ of parameters in $P_{\mathrm{het}}$ for which this inequality is strict. This inequality appears already in the work of Glendinning and Simpson \cite{GS21} (Remark~\ref{rmk:GS21}). For such parameters we consider the \emph{maximal attractor}
\[
  \mathcal{M} \;=\; \bigcap_{n\ge0} f^n(T).
\]

Although $\mathcal{M}$ is a nondegenerate non-separating continuum, it is of no interest to study its rotation number. Indeed, a segment of the lower branch of the stable manifold of $z_-$ ending on $z_-$ lies outside $T$, except for its endpoint, and it is an access to the fixed point $z_-\in\mathcal{M}$ that $f$ maps into itself. By (P1) and (P2) the map $\hat f$ has a fixed point, and so $\rho(\mathcal{M})=0$ throughout $P_{\mathrm{att}}$. Because of that, we focus on the rotation number of a smaller set. Let $\mathcal{H}=W^u(z_-)\cap T$ be the \emph{hair}, the branch of the unstable manifold of $z_-$ that enters $T$. By Theorem~\ref{thm:decomposition}, the maximal attractor decomposes as the disjoint union $\mathcal{M} \;=\; \mathcal{X} \sqcup \mathcal{H}$, where $\mathcal{X}$ is the \emph{spinning attractor}, defined in Section~\ref{sec:lozi_att}.

The spinning attractor $\SX$ is the largest attractor without $z_-$, and consequently, by invariance, without the hair, and it attracts every bounded orbit that is not on $W^s(z_-)$ (Theorem~\ref{thm:decomposition}). It is an attractor in the sense of Conley: it has a compact neighborhood whose forward images converge to $\SX$ in the Hausdorff metric (Proposition~\ref{prop:conley}). It plays for the Lozi maps the role of the attracting set $\Lambda(a,b)$ in Question~\ref{q:yorke}. It is a non-separating continuum that contains $W^u(z_+)$, so its prime end rotation number is defined (Lemma~\ref{lem:nondegenerate}). We compute its rotation number on two adjacent pieces of the parameter space, described in \S\ref{ss:regions}, the open region $P_{\mathcal{X},1/2}$, on which the map is period-doubling renormalizable and has no $3$-periodic orbit, and the curve $P_{\mathcal{X},1/3}$, a piece of the curve $\kappa_{3,\mathrm{bif}}$ contained in the boundary of $P_{\SX,1/2}$, on which a unique $3$-periodic orbit is born in a border-collision bifurcation. The two rotation numbers are different, which answers negatively the analogue of Question~\ref{q:yorke} for the Lozi family. Question~\ref{q:yorke} itself remains open.

\begin{THM}[Theorems~\ref{thm:local-structure-half} and \ref{thm:local-structure-third} and Corollary~\ref{cor:hausdorff-discontinuity}]\label{thmA}
The prime end rotation number of the spinning attractor is
\[
  \rho(\mathcal{X}_{a,b}) \;=\; \tfrac12 \quad\text{for } (a,b)\in P_{\mathcal{X},1/2},
  \qquad
  \rho(\mathcal{X}_{a,b}) \;=\; \tfrac13 \quad\text{for } (a,b)\in P_{\mathcal{X},1/3}.
\]
Consequently, the prime end rotation number $(a,b)\mapsto\rho(\mathcal{X}_{a,b})$ is discontinuous at every point of $P_{\mathcal{X},1/3}$, and so is the spinning attractor $(a,b)\mapsto\mathcal{X}_{a,b}$ in the Hausdorff metric.
\end{THM}

In particular, $\mathcal{X}$ is a rotational attractor on $P_{\mathcal{X},1/2}\cup P_{\mathcal{X},1/3}$. Both computations follow the scheme described in \S\ref{ss:primeends}: we find a periodic point of $\mathcal{X}$ that is accessible along invariant straight arcs, and we describe $\mathcal{X}$ near it. Write $W^s_0(z_+)$ and $W^u_0(z_+)$ for the maximal straight segments of $W^s(z_+)$ and $W^u(z_+)$ containing $z_+$, and $\gamma_1$ for the segment of $W^s_0(z_+)$ joining the heteroclinic point $p$ of \S\ref{ss:regions} to $f(p)$; it contains $z_+$. On $P_{\mathcal{X},1/2}$ there is a neighborhood $\mathcal{U}$ of $\gamma_1$, relative to $D_M$, such that $\mathcal{X}\cap\mathcal{U}=W^u_0(z_+)\cap\mathcal{U}$ (Theorem~\ref{thm:local-structure-half}). Near the fixed point $z_+$ the attractor is therefore a single arc, accessible from both sides along $W^s_0(z_+)$. Both eigenvalues of $\Lambda_+$ are negative, so $f$ interchanges the two sides, and hence the two distinct prime ends determined by these accesses. They form a periodic orbit of $\hat f$ of period two, and $\rho=\frac12$ by (P4). This is the configuration of \cite[Fig.~8(b)]{AY92}, in which an accessible fixed point lies on an arc whose two sides are interchanged, so that a fixed point carries the rotation number $\frac12$. Under the hypotheses of \cite[Thm.~6.1]{AY92}, which include smoothness and hyperbolicity of the periodic points, Alligood and Yorke showed that this degeneracy can only occur for the denominator $2$: if the rotation number is a reduced fraction $p/q\neq0$ with $q\neq2$, then every accessible periodic saddle has minimal period $q$ \cite[Prop.~7.2]{AY92}. Accordingly, for $\rho=\frac13$ the accessible point $z_3$ below has period three.

On $P_{\mathcal{X},1/3}$ the same role is played by the point $z_3\in\{y=0\}$ of the $3$-periodic orbit born on $\kappa_{3,\mathrm{bif}}$. The map $f^3$ is not differentiable at $z_3$. Namely, it is affine on each side of a curve through $z_3$, with linear parts $J_+$ and $J_-$ of the same determinant $b^3$ and opposite traces, so that $J_+$ has two positive and $J_-$ two negative eigenvalues (Lemma~\ref{lemma:z_3_notdiff}). Only $J_+$ has invariant rays, and in consequence each of $W^s_{\mathrm{loc}}(z_3)$ and $W^u_{\mathrm{loc}}(z_3)$ consists of a \emph{single} branch issuing from $z_3$. In other words, $z_3$ is a degenerate saddle (Proposition~\ref{prop:single-branch}). Near $z_3$ the attractor lies in a closed region that meets the stable branch only at $z_3$ (Theorem~\ref{thm:local-structure-third}), so a short piece of $W^s_{\mathrm{loc}}(z_3)$ is an access to $z_3$ that $f^3$ maps into itself. The prime end it determines has period exactly three by (P1) and (P2), and the cyclic order of its orbit, read off from three disjoint rays to infinity by (P3), gives $\rho=\frac13$.

The set $P_{\mathcal{X},1/3}$ lies in the boundary of $P_{\mathcal{X},1/2}$ and contains the arc of $\kappa_{3,\mathrm{bif}}$ given by $\frac15\le b\le\frac14$ (Theorem~\ref{thm_b_quarter}), which joins $(\frac75,\frac15)$ to $(\frac{3+\sqrt{61}}{8},\frac14)$. Moreover, for every $(a_*,b_*)\in P_{\mathcal{X},1/3}$, the segment $\{(a,b_*)\mid b_*+1<a<a_*\}$ lies in $P_{\mathcal{X},1/2}$. This gives the discontinuity of the rotation number at every point of $P_{\mathcal{X},1/3}$, and, by Barge's continuity criterion \cite[Prop.~2.2]{Barge93} recalled in \S\ref{ss:continuity}, we obtain the discontinuity of the spinning attractor in the Hausdorff metric at the same parameters. It is worth noting that the discontinuity in the Hausdorff metric can also be proved directly using the renormalization model, and this was in fact the starting point of this project.

Along $P_{\mathcal{X},1/3}$ itself the prime end rotation number is constant, equal to $\frac13$, and one may ask whether the dynamics is constant there as well. Our next result shows that it is not, and that the rotation number does not see the difference.

\begin{THM}[Theorem~\ref{thm:infty_values_Z}, Lemma~\ref{lem:finite} and Corollary~\ref{cor:conjugacy}]\label{thm_inf_classes}
There are infinitely many topological conjugacy classes among the Lozi maps $f_{a,b}$ with $(a,b)\in P_{\mathcal{X},1/3}$.
\end{THM}

The proof uses what we call \emph{one-sided} periodic points, whose local unstable set is a single ray issuing from the point, as we saw for $z_3$, instead of an arc passing through it. These points are preserved by topological conjugacy, and by Proposition~\ref{prop:onesided} they are exactly the periodic points whose orbit meets the critical line $\{x=0\}$. Hence the least period $Z(f)\ge4$ of a one-sided periodic point is a conjugacy invariant, and smaller periods are excluded because of $z_3$. On $P_{\mathcal{X},1/3}$ the periodic orbits of period at least four lie in the cycle $C_2\to B_2\to C_2$ of the renormalization model (Theorem~\ref{thm:decomposition} and Proposition~\ref{prop:per}), where they are coded by sequences of signs \cite{Ou22}. In this coding we find formal periodic orbits $O_m$ of period $2(m+5)$ accumulating on a formal homoclinic orbit of the period-two saddle $z_2$, which is admissible at $b=\frac15$ but not at $b=\frac14$. For large $m$, the intermediate value theorem gives some $b\in(\frac15,\frac14)$ at which $O_m$ hits the critical line. Since formal orbits depend analytically on the parameters \cite{Ou22}, each period is one-sided at only finitely many points of $P_{\mathcal{X},1/3}$, so $Z$ takes infinitely many values.

The homoclinic orbit used in the proof has a further consequence. For the parameters of the arc close to $(\frac75,\frac15)$ it is an actual orbit of $f$ that stays off the critical line, so $f$ is affine near each of its points, and $W^u(z_2)$ and $W^s(z_2)$ intersect transversally along it, so $f$ has a horseshoe, which lies in $\mathcal{X}$ by Theorem~\ref{thm:decomposition}. Therefore, $f|_{\mathcal{X}}$ has positive topological entropy for these parameters, and also on an open neighborhood of them in the parameter plane, since a transverse homoclinic orbit that avoids the critical line persists under small perturbations.

Our last result puts Theorems~\ref{thmA} and~\ref{thm_inf_classes} together. Along a smooth one-parameter subfamily of Lozi maps, the rotation number of the spinning attractor can jump at every point of a Cantor set of parameters, of Lebesgue measure as close to full as we wish, and the maps at which it jumps belong to infinitely many conjugacy classes. 

\begin{THM}[Theorem~\ref{thm:cantor}]\label{thm_cantor}
For every $c\in[0,1)$ there exist a Cantor set $K\subset[0,1]$ of Lebesgue measure $c$ and a smooth one-parameter subfamily $(f_t)_{t\in[0,1]}$ of Lozi maps such that $\rho(\mathcal{X}_t)=\frac13$ for $t\in K$ and $\rho(\mathcal{X}_t)=\frac12$ for $t\notin K$, where $\mathcal{X}_t$ is the spinning attractor of $f_t$. Moreover, $K$ can be taken so that the maps $f_t$ with $t\in K$ belong to infinitely many topological conjugacy classes.
\end{THM}

The subfamily is a smooth curve in the parameter plane, obtained from the arc of $\kappa_{3,\mathrm{bif}}$ with $\frac15\le b\le\frac14$. We parametrize this arc by $t\in[0,1]$ and move some points to the left, into $P_{\mathcal{X},1/2}$, by a smooth nonnegative function of $t$ that vanishes exactly on $K$. Such a curve is far from typical, so Theorem~\ref{thm_cantor} does not contradict Conjecture~\ref{conj:AY}, which in any case concerns diffeomorphisms. It shows, however, that in the Lozi family the typicality assumption cannot be dropped: without it, the discontinuities of the prime end rotation number need not be isolated, nor even form a set of measure zero. Along such a curve the rotation number takes only the two values $\frac12$ and $\frac13$, so what can be arbitrarily wild is not the set of values of $\rho$ but the set of parameters at which it jumps.

Let us point out two more things. First, Theorem~\ref{thmA} concerns the spinning attractor, and we do not know whether it extends to the maximal attractor.

\begin{qst}\label{q:maximal}
Is the maximal attractor $\mathcal{M}_{a,b}$ discontinuous in the Hausdorff metric at the points of $P_{\mathcal{X},1/3}$?
\end{qst}

\begin{figure}[htbp]
  \centering
  \centering
  \begin{overpic}[width=1\linewidth,tics=10]{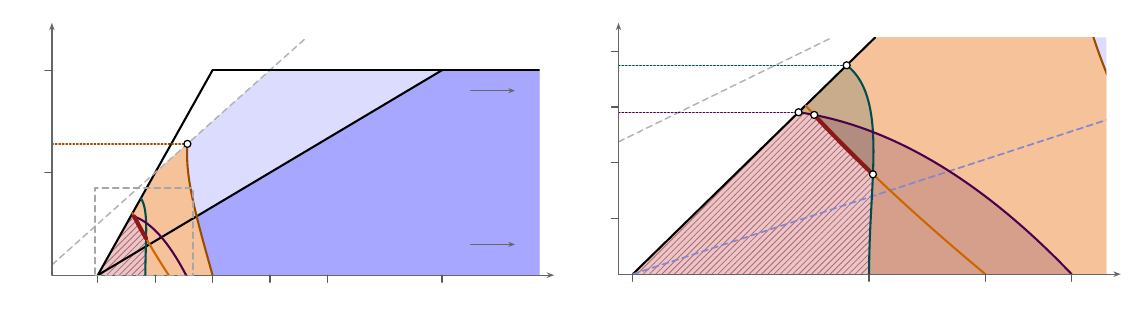}
  \put( 4.5, 27){\footnotesize \llap{$b$}}
  \put( 49,  4.3){\footnotesize $a$}
  \put(  8.60,  3){\tiny \clap{$1$}}
  \put( 13.64,  3){\tiny \clap{$1.5$}}
  \put( 18.69,  3){\tiny \clap{$2$}}
  \put( 23.73,  3){\tiny \clap{$2.5$}}
  \put( 28.78,  3){\tiny \clap{$3$}}
  \put( 38.87,  3){\tiny \clap{$4$}}
  \put(  3.8, 13.75){\tiny \llap{$0.5$}}
  \put(  4, 22.76){\tiny \llap{$1$}}
  \put(  4.56,  3.44){\scriptsize \llap{$0$}}
  \put( 22, 18){\footnotesize $ P_{\mathrm{het}}$}
  \put( 36.35, 10.41){\footnotesize $ P_{\mathrm{mod}}$}
  \put( 2.8, 16.2){\scriptsize {\color{BurntOrange!60!black}$b^{*}$}}
  \put(  8.09, 24.65){\scriptsize $a=k_{\mathrm{hyp}}(b)$}
  \leaderline[black]{12.84}{24}{17}{20}
  \put( 27, 26){\scriptsize {\color{gray}$a=k_{\mathrm{het}}(b)$}}
  \put( 6,  18){\scriptsize {\color{BurntOrange!60!black}$a=k_{\mathrm{att}}(b)$}}
  \leaderline[BurntOrange!60!black]{11}{17.5}{16.6}{13}
  \put( 53.5, 27){\footnotesize \llap{$b$}}
  \put( 99,  4.30){\footnotesize $a$}
  \put( 55.63,  3){\tiny \clap{$1$}}
  \put( 76.41,  3.2){\tiny \clap{$\sqrt2$}}
  \put( 86.63,  3.2){\tiny \clap{$k_{3,\mathrm{bif}}(0)$}}
  \put( 94.22,  3.2){\tiny \clap{$k_{3,\mathrm{trap}}(0)$}}
  \put( 53.6,  9.60){\tiny \llap{$0.1$}}
  \put( 53.6, 15.2){\tiny \llap{$0.2$}}
  \put( 53.6, 19.4){\tiny \llap{$0.3$}}
  \put( 53.6, 24.30){\tiny \llap{$0.4$}}
  \put( 50.5, 23){\scriptsize {\color{Teal!60!black}$b_{2,\mathrm{re}}$}}
  \put( 49.2, 18.7){\scriptsize {\color{DarkMagenta!55!black}$b_{3,\mathrm{trap}}$}}
  \put( 65,  11){\footnotesize $ P_{\mathcal X,1/2}$}
  \put( 59, 16){\footnotesize {\color{FireBrick!80!black}$\mathcal P_{\mathcal X,1/3}$}}
   \leaderline[FireBrick!80!black]{65.4}{16.5}{73.2}{17.09}
  \put( 60, 25.30){\scriptsize {\color{Teal!60!black}$a=k_{2,\mathrm{re}}(b)$}}
  \leaderline[Teal!60!black]{66.5}{24.7}{75.4}{22.34}
  \put( 83.2, 17.9){\scriptsize {\color{DarkMagenta!55!black}$k_{3,\mathrm{trap}}$}}
  \leaderline[DarkMagenta!55!black]{85.63}{17.34}{82.1}{14.89}
  \put( 87.73, 12.69){\scriptsize {\color{BurntOrange!70!black}$\kappa_{3,\mathrm{bif}}$}}
  \leaderline[BurntOrange!70!black]{87.63}{12.93}{80.5}{10.38}
  \put( 90.74, 21.50){\footnotesize $ P_{\mathrm{att}}$}
  \end{overpic}
  \caption{The parameter space of the orientation-preserving Lozi family \eqref{eq:lozi}. Left: the nested regions
  $P_{\mathrm{hyp}}\supset P_{\mathrm{het}}\supset P_{\mathrm{att}}$, bounded by $a=k_{\mathrm{hyp}}(b)=b+1$, $a=k_{\mathrm{het}}(b)=2b+\frac12$ and $a=k_{\mathrm{att}}(b)$, and the region $P_{\mathrm{mod}}=\{a>3b+1\}$ on which the renormalization model of \cite{Ou22} was originally constructed. Right: a detail near the corner $(a,b)=(1,0)$ showing $P_{2,\mathrm{re}}$, bounded by $a=k_{2,\mathrm{re}}(b)$, which meets $b=0$ at $a=\sqrt2$ and the line $a=b+1$ at $b=b_{2,\mathrm{re}}\approx0.374881$; $P_{3,\mathrm{trap}}$, bounded by $a=k_{3,\mathrm{trap}}(b)$, which meets the line $a=b+1$ at $b=b_{3,\mathrm{trap}}=\frac{\sqrt{10}-2}{4}$; and the bifurcation curve $\kappa_{3,\mathrm{bif}}$. The dotted line $b=b^*$, $b^*=\frac{1+\sqrt{17}}{8}$, marks the top of $P_{\mathrm{att}}$, where $k_{\mathrm{att}}(b)=k_{\mathrm{het}}(b)$. The region $P_{\mathcal{X},1/2}$ is the shaded intersection lying to the left of $\kappa_{3,\mathrm{bif}}$, and $P_{\mathcal{X},1/3}$ is the part of its boundary lying on $\kappa_{3,\mathrm{bif}}$.}\label{fig:parameters}
\end{figure}
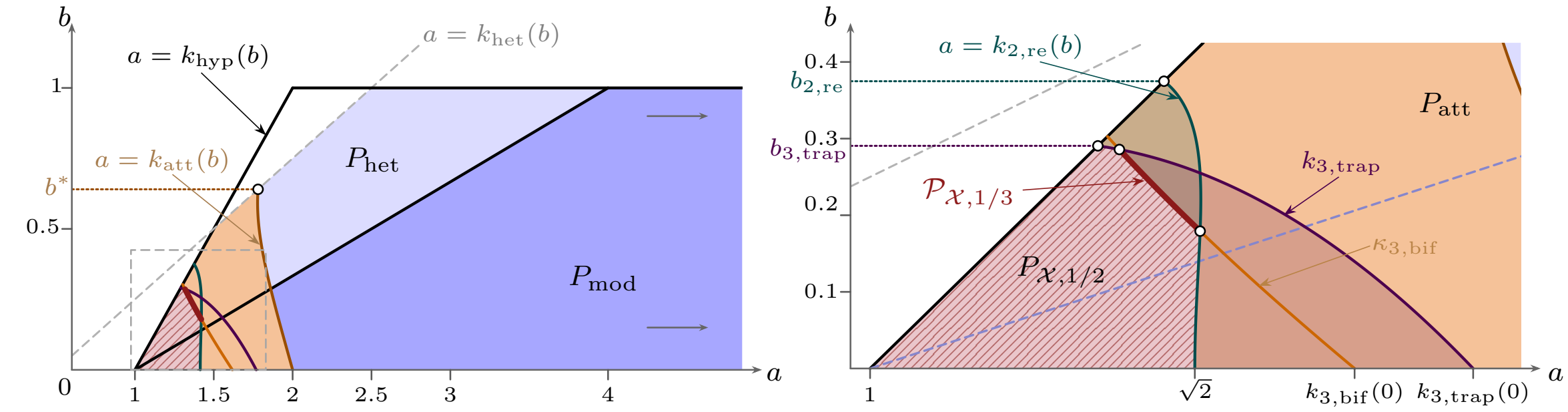

Second, the description in \cite{GS21} of an attractor as the closure of $W^u(z_+)$, as well as the region of Kucharski \cite{Kuc23}, require $\lambda>\sqrt2$, that is, $a>(b+2)/\sqrt2$. Glendinning and Simpson pointed out that this description may fail without this assumption \cite{GS21}. Our results concern the complementary regime. Indeed, $P_{\mathcal{X},1/2}\cup P_{\mathcal{X},1/3}\subset P_{2,\mathrm{re}} \subset\{\lambda<\sqrt2\}$ by Theorem~\ref{thm:C2-renormalizable}, and along the arc of $\kappa_{3,\mathrm{bif}}$ with $\frac15\le b\le\frac14$ one has $\frac{3+\sqrt{61}}{8}\le a\le\frac75$ and $1.13005\ldots\le\lambda\le1.23851\ldots<\sqrt2$. This arc lies in the detail near the corner $(a,b)=(1,0)$ shown on the right of Figure~\ref{fig:parameters}.

\subsection{Consequences for border-collision bifurcations}\label{ss:applications}
As recalled in Remark~\ref{rmk:GS21}, the Lozi maps are linearly conjugate to the two-dimensional border-collision normal form of Nusse and Yorke \cite{NY92} with traces $\tau=a$ on $\{x\le0\}$ and $\tau=-a$ on $\{x\ge0\}$, and determinant $\delta=b$ on both sides. This normal form is the leading-order model of a continuous piecewise smooth planar map near a border collision of a fixed point, as it arises in models of impacting mechanical systems and of switching electronic circuits \cite{dBBCK08,Simpson10}. Our results can therefore be read as statements about a two-parameter slice of the normal form, and we explain here what they mean in the language used in applications.

First, the bifurcation along $\kappa_{3,\mathrm{bif}}$ is a \emph{nonsmooth fold} of period-three orbits. For $a>k_{3,\mathrm{bif}}(b)$ there are two period-three orbits (Theorem~\ref{thm_trichotomy}): one of them has a point with $p_3>0$ and its return map has two positive eigenvalues, so it is a regular saddle, while the other one has a point with $p_3<0$ and its return map has two negative eigenvalues, so it is a flip saddle. At $a=k_{3,\mathrm{bif}}(b)$ they coalesce on the switching line into the degenerate saddle $z_3$, at which $f^3$ has two affine branches with linear parts of opposite traces (Lemma~\ref{lemma:z_3_notdiff}). The mechanism that produces the rotation number $\frac13$ uses only these features, namely continuity, piecewise affinity, and the opposite signs of the traces of the two branches at the collision, together with the accessibility of the new orbit from the outside of the attracting set. We therefore expect the same phenomenon in continuous piecewise smooth planar families in which a regular saddle and a flip saddle are created together by a border collision on the boundary of a chaotic attracting set.

Second, the accessible rotation number has a concrete dynamical meaning. By Theorem~HC it is the rotation number of the accessible points, that is, of the orbits one sees when approaching the attracting set from its basin. Alligood and Yorke \cite{AY92} showed that accessible periodic saddles organize the boundary of the basin, and that their periods are constrained by the rotation number: if $\rho=p/q\neq0$ with $q\neq2$, then every accessible periodic saddle has minimal period $q$ \cite[Prop.~7.2]{AY92}. Such accessible saddles are the natural candidates for the orbits involved in boundary crises. The jump of $\rho$ from $\frac12$ to $\frac13$ thus means that the accessible periodic structure of the attracting set changes abruptly at the border collision. For $a<k_{3,\mathrm{bif}}(b)$ the attracting set is reached from outside through the two sides of the fixed point $z_+$, which the map interchanges. At $a=k_{3,\mathrm{bif}}(b)$ the newly born saddle $z_3$ becomes accessible, and the attracting set is reached through a cycle of three accessible points, while the attracting set itself acquires the unstable manifold of the new orbit (Theorem~\ref{thm:local-structure-third}). In particular, an attracting set computed numerically as the intersection of the forward images of a trapping region changes abruptly at the bifurcation.

Third, the discontinuity occurs along an arc of the codimension-one curve $\kappa_{3,\mathrm{bif}}$, and this determines how it can be seen in one-parameter families. Let $t\mapsto(a(t),b(t))$ be a $C^1$ family of parameters, and put $g(t)=a(t)-k_{3,\mathrm{bif}}(b(t))$, so that the parameters of the family lying on $P_{\mathcal X,1/3}$ are zeros of $g$. At a zero $t_0$ with $g'(t_0)\neq0$ the family crosses $\kappa_{3,\mathrm{bif}}$ transversally. Such a zero is isolated, and the rotation number of the spinning attractor jumps there from $\frac12$, on the side where $a(t)<k_{3,\mathrm{bif}}(b(t))$, to $\frac13$. A family may cross $\kappa_{3,\mathrm{bif}}$ back and forth infinitely many times. However, the crossing parameters can accumulate only at parameters $t_0$ with $g'(t_0)=0$, that is, where the family is tangent to $\kappa_{3,\mathrm{bif}}$. In particular, every point of the Cantor set in Theorem~\ref{thm_cantor} is a tangency of this kind. By the transversality theorem, a generic $C^1$ one-parameter family over a compact parameter interval meets $\kappa_{3,\mathrm{bif}}$ only transversally, hence only finitely many times, in agreement with Conjecture~\ref{conj:AY}. Note also that we do not compute the rotation number on the side $a>k_{3,\mathrm{bif}}(b)$, where two $3$-periodic orbits exist, so at a transversal crossing we only assert the jump as the parameter approaches $\kappa_{3,\mathrm{bif}}$ from within $P_{\mathcal X,1/2}$.

\subsection{The parameter space}\label{ss:regions}
Let us now describe the regions of the parameter space used above. First,
\[
  P_{\mathrm{hyp}}=\{(a,b)\mid a>b+1,\ 0<b\le1\}
\]
is the region on which both fixed points $z_\pm$ are hyperbolic saddles of the corresponding affine branches, and
\[
  P_{\mathrm{het}}=\bigl\{(a,b)\in P_{\mathrm{hyp}}\bigm| a>2b+\tfrac12\bigr\}
\]
is the region on which the segments $W^u_0(z_-)$ and $W^s_0(z_+)$ of the invariant manifolds through the fixed points meet at a heteroclinic point $p=(\nu,-\nu)$ with $f(p)\in\{x>0\}$ (Proposition~\ref{prop:het}). Note that $P_{\mathrm{het}}=P_{\mathrm{hyp}}$ for $b\le\frac12$. Next,
\[
  P_{\mathrm{att}}
  =\Bigl\{(a,b)\in P_{\mathrm{het}}\Bigm|
     (\lambda-1)\Bigl(\lambda-1+\frac{2b}{\lambda}\Bigr)<1-b\Bigr\}
  =\bigl\{(a,b)\in P_{\mathrm{het}}\bigm| a<k_{\mathrm{att}}(b)\bigr\},
\]
where, for $0<b<1$, $k_{\mathrm{att}}(b)=\lambda_{\mathrm{att}}(b)+b/\lambda_{\mathrm{att}}(b)$ and $\lambda_{\mathrm{att}}(b)$ is the unique root greater than $1$ of $\lambda^3-2\lambda^2+3b\lambda-2b$. Indeed, the defining inequality is equivalent to $\lambda^3-2\lambda^2+3b\lambda-2b<0$, and $a=\lambda+b/\lambda$ is increasing in $\lambda>1$. In particular, $P_{\mathrm{att}}\subset\{b<\frac{1+\sqrt{17}}{8}\}$, since $k_{\mathrm{att}}(b)\le2b+\frac12$ for larger $b$.

In Section~\ref{subsec:renormalization-model} we introduce a renormalization model for Lozi maps with parameters in $P_{\mathrm{het}}$ generalizing the model introduced in \cite{Ou22} for a smaller set of parameters. The model gives a quadrilateral $C$, and regions $C_n\subset C$ that are the sets of its points with first return time $n$. The map $f$ is \emph{period-doubling renormalizable} if $f^2(C_2)\subset C_2$. In Section~\ref{sec:3trapped} we introduce the \emph{$3$-trapping condition}, under which the first return of every point of $C$ lands in $C_2\cup C_3$ (Remark~\ref{rmk_trappingCn}). We set
\begin{align*}
  P_{2,\mathrm{re}}
   &= \{(a,b)\in P_{\mathrm{het}} \mid f \text{ is period-doubling
        renormalizable}\},\\
  P_{3,\mathrm{trap}}
   &= \{(a,b)\in P_{\mathrm{het}} \mid f \text{ satisfies the $3$-trapping
        condition}\}.
\end{align*}
By Theorems~\ref{thm:C2-renormalizable} and \ref{thm_3trapcurve} (see Section~\ref{sec:C2-param}, Definition~\ref{def_P3trap} and Corollary~\ref{cor:P3trap-char}),
\begin{align*}
  P_{2,\mathrm{re}}&=\bigl\{(a,b)\bigm| 0<b<b_{2,\mathrm{re}},\ b+1<a<k_{2,\mathrm{re}}(b)\bigr\},\\
  P_{3,\mathrm{trap}}&=\bigl\{(a,b)\bigm| 0<b<b_{3,\mathrm{trap}},\ b+1<a<k_{3,\mathrm{trap}}(b)\bigr\},
\end{align*}
where $k_{2,\mathrm{re}}$ and $k_{3,\mathrm{trap}}$ are analytic functions, obtained by a sign analysis of two explicit polynomials of degrees eight and five, $b_{2,\mathrm{re}}=0.374881\ldots$ is the root in $(0,1)$ of $2b^4+4b^3+2b-1$, and $b_{3,\mathrm{trap}}=\frac{\sqrt{10}-2}{4}=0.290569\ldots$. Finally,
\[
  \kappa_{3,\mathrm{bif}} = \{(a,b) \mid a = k_{3,\mathrm{bif}}(b)\},
  \qquad
  k_{3,\mathrm{bif}}(b)
   = \frac{(1-b)+\sqrt{5b^2-6b+5}}{2},
\]
is the curve along which the $3$-periodic orbits of $f$ are created: for $(a,b)\in P_{\mathrm{hyp}}$, the map $f$ has no $3$-periodic orbit if $a<k_{3,\mathrm{bif}}(b)$, exactly one if $a=k_{3,\mathrm{bif}}(b)$, and exactly two if $a>k_{3,\mathrm{bif}}(b)$ (Theorem~\ref{thm_trichotomy}). On $\kappa_{3,\mathrm{bif}}$ one point of the unique $3$-periodic orbit lies on the critical line $\{x=0\}$ (Lemma~\ref{lemma_signs_period3} and the proof of Theorem~\ref{thm_trichotomy}), so the orbit is born in a border-collision bifurcation. The curve $\kappa_{3,\mathrm{bif}}$ meets $P_{\mathrm{hyp}}$ exactly for $0<b<\frac{\sqrt{13}-3}{2}=0.302775\ldots$.

These regions satisfy
\[
  P_{2,\mathrm{re}}\subset P_{\mathrm{att}}
  \subset P_{\mathrm{het}}\subset P_{\mathrm{hyp}}
  \qquad\text{and}\qquad
  P_{3,\mathrm{trap}}\subset P_{\mathrm{att}}
\]
(Lemma~\ref{lem:P2re-att} and Section~\ref{sec:3trapped}). The two sets carrying the rotation numbers of Theorem~\ref{thmA} are
\[
  P_{\mathcal{X},1/2}
   = P_{2,\mathrm{re}}\cap P_{3,\mathrm{trap}}
     \cap\{a<k_{3,\mathrm{bif}}(b)\},
  \qquad
  P_{\mathcal{X},1/3}
   = P_{2,\mathrm{re}}\cap P_{3,\mathrm{trap}}
     \cap\kappa_{3,\mathrm{bif}},
\]
and $P_{\mathcal{X},1/3}\subset\partial P_{\mathcal{X},1/2}$, since for $(a_*,b_*)\in P_{\mathcal{X},1/3}$ the whole segment $\{(a,b_*)\mid b_*+1<a<a_*\}$ lies in $P_{\mathcal{X},1/2}$ (see the proof of Corollary~\ref{cor:hausdorff-discontinuity}). The three conditions play distinct roles. The condition $P_{3,\mathrm{trap}}$ confines all first returns to the two pieces $C_2\cup C_3$ of the renormalization model; the inequality $a<k_{3,\mathrm{bif}}(b)$ rules out $3$-periodic orbits, so that no orbit returns to $C_3$ infinitely often; and $P_{2,\mathrm{re}}$ traps the remaining dynamics in the two-piece cycle $C_2\to B_2=f(C_2)\to C_2$. Numerically, $P_{\mathcal{X},1/3}$ is a single arc of $\kappa_{3,\mathrm{bif}}$, namely $\{(k_{3,\mathrm{bif}}(b),b)\mid 0.17922<b<0.28581\}$, along which $a$ decreases from $1.42099$ to $1.31803$. Its lower endpoint lies on the boundary curve of $P_{2,\mathrm{re}}$ and its upper endpoint on that of $P_{3,\mathrm{trap}}$. We do not use this description.

\subsection{Organization of the paper}
The paper is organized as follows. In Section~\ref{sec_Lozifamily} we fix notation for the Lozi family and identify the region $P_{\mathrm{het}}$; the heteroclinic point $p=(\nu,-\nu)\in W^u_0(z_-)\cap W^s_0(z_+)$ is the seed of everything that follows. In Section~\ref{subsec:graph-transformations} we introduce regular curves and quadrilaterals and the graph transformations. Note that $f$ maps regular horizontal curves contained in $\{x\ge0\}$ or in $\{x\le0\}$ to regular horizontal curves, and $f^{-1}$ maps regular vertical curves contained in $\{y\ge0\}$ or in $\{y\le0\}$ to regular vertical curves (Lemma~\ref{lem:regular-invariance}). In Section~\ref{subsec:model-dynamics} we extend the renormalization model of the second named author \cite{Ou22} from $\{a>3b+1\}$ to all of $P_{\mathrm{het}}$. The first return map to the quadrilateral $C$ is described by the partition $\{C_n\}_{n\ge2}$ according to first return time. In Section~\ref{sec:lozi_att} we construct the trapping triangle $T$, cut out the region $P_{\mathrm{att}}$, define $\mathcal{M}$, $\mathcal{X}$ and $\mathcal{H}$, show that $\mathcal{X}$ is a nondegenerate non-separating continuum containing $W^u(z_+)$ (Lemma~\ref{lem:nondegenerate}), so that $\rho(\mathcal{X})$ is defined, and prove the decomposition $\mathcal{M}=\mathcal{X}\sqcup\mathcal{H}$ (Theorem~\ref{thm:decomposition}).

In Section~\ref{sec:C2} we analyze the first two pieces of the partition. In Section~\ref{sec:c2_criteria} we characterize period-doubling renormalizability as the negativity of an explicit polynomial $\phi(\lambda,b)$ of degree eight, and thereby produce the curve $a=k_{2,\mathrm{re}}(b)$. In Section~\ref{sec:3trapped} we do the same for the $3$-trapping condition, with a polynomial $\psi(\lambda,b)$ of degree five. In Section~\ref{sec:bif} we determine the bifurcation curve $\kappa_{3,\mathrm{bif}}$ along which $3$-periodic orbits are created, and show that $\kappa_{3,\mathrm{bif}}$ meets $P_{2,\mathrm{re}}\cap P_{3,\mathrm{trap}}$ (Theorem~\ref{thm_b_quarter}).

In Section~\ref{sec:att_c2} we compute the rotation number of $\mathcal{X}$, in both cases by exhibiting an accessible periodic point with an invariant access and applying (P1)--(P4). In Section~\ref{sec:struct_half} we show that on $P_{\mathcal{X},1/2}$ the spinning attractor is locally the single arc $W^u_0(z_+)$ near $\gamma_1$, so that the fixed point $z_+$ is accessible from both sides. In Section~\ref{sec:struct_third} we first describe the degenerate saddle structure of the local invariant manifolds of $z_3$, and then show in Section~\ref{sec:rot_third} that on $P_{\mathcal{X},1/3}$ the $3$-periodic point $z_3$ is again accessible, with an access that $f^3$ maps into itself. This gives the two rotation numbers of Theorem~\ref{thmA}. In Section~\ref{sec:discontinuity} we prove the discontinuity, which completes the proof of Theorem~\ref{thmA}.

In Section~\ref{sec:conj} we study the maps on $P_{\mathcal{X},1/3}$. In Section~\ref{sec:signseq} we introduce the one-sided periodic points and recall the coding of periodic orbits by sequences of signs. In Section~\ref{sec:homoclinic} we construct a formal homoclinic orbit of the $2$-periodic point $z_2$ and formal periodic orbits accumulating on it. In Section~\ref{sec:conjclasses} we show that the least period of a one-sided periodic point takes infinitely many values on $P_{\mathcal{X},1/3}$. This proves Theorem~\ref{thm_inf_classes}. We then construct one-parameter families of Lozi maps whose prime end rotation number is discontinuous exactly on a prescribed Cantor set, and prove Theorem~\ref{thm_cantor}.

The proofs that are direct computations are collected in two appendices, so that the main line of the argument is not interrupted. In Appendix~\ref{app:model} we give the computations for the renormalization model of Section~\ref{sec:renorm_model}. In Appendix~\ref{app:signs} we carry out the sign analysis of the polynomials $\phi$ and $\psi$, which is elementary but long and does not involve the dynamics, and we prove Theorems~\ref{thm:C2-renormalizable}, \ref{thm_3trapcurve} and~\ref{thm_b_quarter}.

\section{The renormalization model}\label{sec:renorm_model}
In this section, we generalize the renormalization model for Lozi maps introduced in \cite{Ou22} to a wider set of parameters. Originally, this renormalization model was shown to exist for parameters in $P_{\textup{mod}}= \{(a,b) \mid a >3b+1, \ 0<b\leq 1\}.$ Here we construct a similar model on the larger region$$P_{\mathrm{het}}=\left\{(a,b)\in P_{\mathrm{hyp}}\mid a>2b+\tfrac12\right\},$$ where a heteroclinic intersection between the two fixed points occurs. This extension is essential for our purposes since the parameters at which the discontinuity occurs do not belong to $P_{\textup{mod}}$.

\subsection{The Lozi family and the heteroclinic point}\label{sec_Lozifamily}
Given parameters $a,b\in\mathbb{R}$ with $b\neq0$, the \emph{Lozi map} is the piecewise affine plane homeomorphism $f_{a,b}$ defined in \eqref{eq:lozi}. Throughout the whole text we write $f:=f_{a,b}$ whenever the parameters are clear from the context, and we denote by $\pi_1,\pi_2\colon\mathbb{R}^2\to\mathbb{R}$ the two coordinate projections. By
\eqref{eq:lozi} we have the identity $\pi_2\circ f \;=\; \pi_1.$

On the half-plane $\{x\ge0\}$ the Lozi map $f$ agrees with the affine map
\[
  \Lambda_+(x,y) \;=\; \bigl(-ax-by+(a-b-1),\,x\bigr),
\]
and on $\{x\le 0\}$ it agrees with the affine map
\[
  \Lambda_-(x,y) \;=\; \bigl(ax-by+(a-b-1),\,x\bigr).
\]
Note that, since $f(\{x=0\}) = \{y=0\}$, the inverse map $f^{-1}$ is also affine on $\{y\ge0\}$ and $\{y\le0\}$. The maps $\Lambda_+$ and $\Lambda_-$ are called the \emph{affine branches} of $f$, and the line $\{x=0\}$ is the \emph{critical locus}. Each affine branch has a unique fixed point, namely $z_+=(\zeta_+,\zeta_+)$ and $z_-=(\zeta_-,\zeta_-)$, where
\[
  \zeta_+:=\frac{a-b-1}{a+b+1}
  \qquad\text{and}\qquad
  \zeta_-:=-1 .
\]
Since $z_+ \in \{x>0\}$ and $z_- \in \{x<0\}$, we conclude that  $f$ has exactly two fixed points, $z_+$ and $z_-$.

We work throughout with parameters in $P_{\mathrm{hyp}}$, for which the two fixed points above are hyperbolic saddles of the corresponding affine branch. Let 
\[
k_{\mathrm{hyp}}(b)=b+1
\qquad\text{and}\qquad
P_{\textup{hyp}} = \{(a,b) \mid a>k_{\mathrm{hyp}}(b),\  0<b\leq1\}.
\]

Consider the set $S = \{+,-\}$ and fix the constants
$$ \lambda = \frac{a + \sqrt{a^2-4b}}{2} \quad \textup{and} \quad \mu = \frac{b}{\lambda}.$$
For $\sigma \in S$, the stable and unstable multipliers of $z_\sigma$ are $-\sigma\mu$ and $-\sigma\lambda$, with contracting and expanding directions $e^s_\sigma =(-\sigma\mu,1)$ and $e^u_\sigma =(-\sigma\lambda, 1)$. The lines $FW^s_\sigma$ and $FW^u_\sigma$ passing through $z_\sigma$, spanned by the contracting and expanding directions of $z_\sigma$ respectively, correspond to the stable and unstable manifolds of $z_\sigma$ under the affine branch $\Lambda_\sigma$, hereby called \emph{formal} stable and unstable manifolds of $z_\sigma$.

For $\sigma \in S$, denote by $W^s(z_\sigma)$ and $W^u(z_\sigma)$ the stable and unstable sets of $z_\sigma$ under $f$, i.e.
\begin{align*}
    W^s(z_\sigma) := \{z \in \R^2 \mid f^{n}(z)\longrightarrow z_\sigma \ \ \textup{as} \ n\xrightarrow{}\infty \},\\[0.8ex]
    W^u(z_\sigma) := \{z \in \R^2 \mid f^{-n}(z)\longrightarrow z_\sigma \ \ \textup{as} \ n\xrightarrow{}\infty \}.
\end{align*}
As is customary in the literature on piecewise affine maps, we call them the stable and unstable \emph{manifolds}, even though they are not differentiable manifolds. More precisely, $W^s(z_\sigma)$ and $W^u(z_\sigma)$ are piecewise-linear embedded lines which are linear on the complement of $\bigcup_{n\in \Z} f^n_{a,b} (\{x=0\})$.

Let $W^s_0(z_\sigma)$ and $W^u_0(z_\sigma)$ be the (maximal) line segments of $W^s(z_\sigma)$ and $W^u(z_\sigma)$ containing the fixed point $z_\sigma$; these are called the \emph{intermediate components}.

We parametrize the formal stable manifold of $z_+$ and the formal unstable manifold of $z_-$ by
\[
  FW^s_+(t) = z_+ + t\,e^s_+ , \qquad FW^u_-(t) = z_- + t\,e^u_- ,
  \qquad \textup{with } t \in \R .
\]
Thus $FW^s_+(0)=z_+$ and $FW^u_-(0)=z_-$, the function $\pi_1 \circ FW^s_+$ is strictly decreasing (since $\mu = \frac{b}{\la} > 0$) and $\pi_2 \circ FW^u_-$ is strictly increasing; and, $e^s_+$ and $e^u_-$ being eigenvectors of $\Lambda_+$ and $\Lambda_-$, we get that
\[
  \Lambda_+\circ FW^s_+(t) = FW^s_+(-\mu t)
  \qquad\text{and}\qquad
  \Lambda_-\circ FW^u_-(t) = FW^u_-(\la t).
\]

As we will see in the following proposition, the values
$$ v_\infty \;=\; \frac{(\la-1)(\la-b)}{b(\la+1)} \;>\;0
  \qquad \textup{and} \qquad
  u_\infty \;=\; \la-1 \;>\;0$$
will help us determine the first turning points of the stable/unstable manifolds $W^s(z_+)$ and $W^u(z_-)$.

\begin{prop}\label{prop:WS-plus}
For any $(a,b)\in P_{\mathrm{hyp}}$ and $\sigma \in S$, we have  $W^s_0(z_\sigma) \subset FW^s_\sigma$ and $W^u_0(z_\sigma) \subset FW^u_\sigma.$ In particular, $W^s_0(z_+)$ corresponds to the segment of $FW^s_+$ joining $f^{-1}(0,v_\infty)$ to $(0,v_\infty)$. Equivalently,
\[
  W^s_0(z_+) \;=\; \bigl\{\,z\in FW^s_+ \st 0\le \pi_1(z)\le v_\infty \,\bigr\};
\]
and $W^u_0(z_-)$ is the closed half-line of $FW^u_-$ with endpoint $(u_\infty,0)$ and containing $z_-$, equivalently,
\[
  W^u_0(z_-) \;=\; \bigl\{\,z\in FW^u_- \st \pi_2(z)\le 0 \,\bigr\}.
\]
\end{prop}

The proof of Proposition~\ref{prop:WS-plus} is given in Appendix~\ref{app:model} (Section~\ref{app:proof-WS}).

We now identify a region of the parameter space for which there exists a heteroclinic point connecting the two fixed points: a point whose backward orbit converges to $z_-$ along $W^u_0(z_-)$ and whose forward orbit converges to $z_+$ along $W^s_0(z_+)$. Let
\[
k_{\mathrm{het}}(b) = 2b + \tfrac{1}{2}
\qquad\text{and}\qquad
P_{\mathrm{het}} = \{(a,b) \in P_{\mathrm{hyp}} \st a > k_{\mathrm{het}}(b)\}.
\]

Before we state the main result on the heteroclinic point (Proposition \ref{prop:het}), we need two auxiliary lemmas.

\begin{lemma}\label{lem:khet}
Let $(a,b) \in P_{\mathrm{hyp}}$. Then $(a,b)\in P_{\mathrm{het}}$ if and only if
$\la - 2b > 0$. Also, $\la - 2b = 0$ if and only if
$a = k_{\mathrm{het}}(b)$.
\end{lemma}

\begin{proof}
Fix $b \in (0,1]$. By the identity $a = \la + \frac{b}{\la}$, the parameter $a$ is a function of $\la$ on $(1,\infty)$ with
\[
\frac{\mathrm{d}a}{\mathrm{d}\la} = 1 - \frac{b}{\la^2}
  = \frac{\la^2 - b}{\la^2} > 0,
\]
since $\la > 1 \geq b$. Hence $a = \la + \frac{b}{\la}$ is a strictly increasing bijection from $\la \in (1,\infty)$ onto $a \in (b+1,\infty)$; equivalently, the map $a \mapsto \la(a)$ is a strictly increasing bijection of $(k_{\mathrm{hyp}}(b),\infty)$ onto $(1,\infty)$. 

We split the parameter space into two components:

\textit{If $b \leq \frac{1}{2}$} then $\la - 2b > 1 - 2b \geq 0$ for all $(a,b) \in P_{\mathrm{hyp}}$, so $\la - 2b$ never vanishes. On the other hand, $k_{\mathrm{het}}(b) = 2b + \frac{1}{2} \leq b + 1 = k_{\mathrm{hyp}}(b)$, so every $(a,b) \in P_{\mathrm{hyp}}$ satisfies $a > k_{\mathrm{het}}(b)$, and $a = k_{\mathrm{het}}(b)$ never occurs. Both equivalences hold.

\textit{If $b > \frac{1}{2}$} then $2b > 1$, so $\la = 2b$ is attained by the bijection above, at the parameter
\[
a = 2b + \frac{b}{2b} = 2b + \frac{1}{2} = k_{\mathrm{het}}(b);
\]
note that $k_{\mathrm{het}}(b) > k_{\mathrm{hyp}}(b)$ in this case, so the parameter belongs to the closure of $P_{\mathrm{hyp}}$. Since $a \mapsto \la(a) - 2b$ is strictly increasing and vanishes exactly at $a = k_{\mathrm{het}}(b)$, both equivalences follow.
\end{proof}

Let \(\nu = \frac{\la - 1}{\la + 1}\). Note that $0 < \nu < 1$ for $(a,b) \in P_{\mathrm{hyp}}$, and that the identity $\zeta_+ = \frac{(\la-1)(\la-b)}{(\la+1)(\la+b)}$ gives
\begin{equation}\label{eq:zeta-nu}
\zeta_+ = \nu\,\frac{\la - b}{\la + b};
\end{equation}
in particular, $\zeta_+ = \nu$ when $b = 0$.

\begin{lemma}[The candidate heteroclinic point]\label{lem:het-point}
If $(a,b) \in P_{\mathrm{hyp}}$, then the formal manifolds $FW^u_-$ and $FW^s_+$ have a unique intersection point at $(\nu, -\nu)$, which lies in the fourth quadrant. Moreover:
\begin{enumerate}
\item $(\nu,-\nu) \in W^u_0(z_-)$;
\item $(\nu,-\nu) = (\zeta_+ + \Delta_x,\, \zeta_+ + \Delta_y)$,
where
\[
\Delta_x = \frac{2b(\la-1)}{(\la+1)(\la+b)}
\qquad\text{and}\qquad
\Delta_y = -\frac{2\la(\la-1)}{(\la+1)(\la+b)};
\]
in particular, $\Delta_y = -\frac{\la}{b}\,\Delta_x$ when $b > 0$.
\end{enumerate}
\end{lemma}

The proof of Lemma~\ref{lem:het-point} is a direct computation, and it is given in Appendix~\ref{app:model} (Section~\ref{app:proof-het-point}).

Now we can identify the parameter region where a heteroclinic intersection occurs.

\begin{prop}\label{prop:het}
Let $(a,b) \in P_{\mathrm{hyp}}$. Then $(a,b) \in P_{\mathrm{het}}$ if
and only if $W^u_0(z_-)$ and $W^s_0(z_+)$ intersect at
$(\nu,-\nu)$ and $\pi_1 \circ f(\nu,-\nu) > 0$. In this case,
$W^u_0(z_-) \cap W^s_0(z_+) = \{(\nu,-\nu)\}$. Moreover,
\begin{equation}\label{eq:het-t0}
\pi_1 \circ f(\nu,-\nu) = \frac{(\la-1)(\la-2b)}{\la(\la+1)}.
\end{equation}
\end{prop}

The proof of Proposition~\ref{prop:het} is a direct computation based on Proposition~\ref{prop:WS-plus} and on Lemmas~\ref{lem:khet} and~\ref{lem:het-point}, and it is given in Appendix~\ref{app:model} (Section~\ref{app:proof-het}).

\subsection{Graph transformations}
\label{subsec:graph-transformations}

In this subsection, we define the graph transformations on the phase space that allows us to construct our renormalization model. Throughout this subsection, we assume $(a,b) \in P_\textup{het}$.

First, we introduce some notation based on the developments of Section 14.2 in \cite{Ou18}.

 A \emph{regular vertical curve} is a set of the form
\(
\omega=\{(\omega(y),y)\mid y\in J\},
\)
where $J\subset\mathbb{R}$ is an interval and $\omega\colon J\to\mathbb{R}$ is Lipschitz with constant at most $\frac{b}{\lambda}$. Similarly, a \emph{regular horizontal curve} is a set of the form
\(
\eta=\{(x,\eta(x))\mid x\in J\},
\)
where $\eta\colon J\to\mathbb{R}$ is Lipschitz with constant at most $\frac{1}{\lambda}$. As in these formulas, we use the same letter for a curve and for the function whose graph it is. When such a curve is a line segment, we call it a regular vertical (horizontal) line segment, and we write $k_\omega$ for the slope of a regular vertical line segment $\omega$, that is, the constant value of $\omega'$. For instance, the lines $FW^s_\pm$ are regular vertical, since they have direction $(\mp\mu,1)$, while $FW^u_\pm$ and every horizontal line are regular horizontal. Given two regular vertical curves $\omega$ and $\omega'$, we write $\omega\prec\omega'$ if $\omega(y)<\omega'(y)$ for every $y$ in the common domain, that is, if $\omega$ lies strictly to the left of $\omega'$.

A \emph{regular quadrilateral} $Q$ is a closed region bounded by two disjoint regular horizontal curves and two disjoint regular vertical curves, each of which meets both of the others. These four curves are the edges of $Q$, and we denote them as follows:
\begin{itemize}
  \item the \emph{top edge} $E^T_Q$ is the upper regular horizontal curve;
  \item the \emph{bottom edge} $E^B_Q$ is the lower regular horizontal curve;
  \item the \emph{left edge} $E^L_Q$ is the regular vertical curve on the left;
  \item the \emph{right edge} $E^R_Q$ is the regular vertical curve on the right.
\end{itemize}
We also allow the right edge to be absent. In that case $Q$ is the closed region lying to the right of $E^L_Q$ and between $E^B_Q$ and $E^T_Q$, and we call $Q$ a regular quadrilateral without right boundary.

\begin{lemma}\label{lem:regular-invariance}
If $(a,b) \in P_{\mathrm{hyp}}$, then $f$ preserves regularity in the following sense:
\begin{enumerate}
  \item if $\eta$ is a regular horizontal curve contained in $\{x\ge 0\}$ or in $\{x\le 0\}$, then $f(\eta)$ is a regular horizontal curve;
  \item if $\omega$ is a regular vertical curve contained in $\{y\ge 0\}$ or in $\{y\le 0\}$, then $f^{-1}(\omega)$ is a regular vertical curve.
\end{enumerate}
\end{lemma}

\begin{proof}
For item (1), write $\eta=\{(x,\eta(x))\mid x\in J\}$, where $J$ is an interval on which $x$ has a constant sign $\sigma\in\{+1,-1\}$. By \eqref{eq:lozi}, the image $f(\eta)$ consists of the points $(X(x),x)$ with $x\in J$, where
\[
X(x)=-a\sigma x-b\,\eta(x)+(a-b-1).
\]
For $x_1,x_2\in J$, the Lipschitz bound on $\eta$ gives
\[
|X(x_2)-X(x_1)|\ \ge\ a|x_2-x_1|-b\,|\eta(x_2)-\eta(x_1)|\ \ge\ \Big(a-\frac{b}{\lambda}\Big)|x_2-x_1| \ =\ \lambda\,|x_2-x_1|.
\]
Hence $X$ is continuous and injective on $J$, so it is strictly monotone and maps $J$ onto an interval $J'$. Moreover, $f(\eta)$ is the graph over $J'$ of the function $X^{-1}$. By the inequality above, $X^{-1}$ is Lipschitz with constant $\frac{1}{\lambda}$, so $f(\eta)$ is a regular horizontal curve.

For item (2), write $\omega=\{(\omega(y),y)\mid y\in J\}$, where $J$ is an interval on which $y$ has a constant sign $\sigma\in\{+1,-1\}$. Inverting \eqref{eq:lozi} gives
\[
f^{-1}(X,Y)=\Big(Y,\ \frac{(a-b-1)-a|Y|-X}{b}\Big),
\]
so $f^{-1}(\omega)$ consists of the points $(y,g(y))$ with $y\in J$, where
\(
g(y)=\frac{(a-b-1)-a\sigma y-\omega(y)}{b}.
\)
For $y_1,y_2\in J$, the Lipschitz bound on $\omega$ gives
\[
|g(y_2)-g(y_1)|\ \ge\ \frac{1}{b}\Big(a|y_2-y_1|-\frac{b}{\lambda}|y_2-y_1|\Big)\ =\ \frac{\lambda}{b}\,|y_2-y_1|.
\]
As before, $g$ is a strictly monotone map of $J$ onto an interval $J'$. Moreover, $f^{-1}(\omega)$ is the graph over $J'$ of the function $g^{-1}$, whose Lipschitz constant is at most $\frac{b}{\lambda}$. Hence $f^{-1}(\omega)$ is a regular vertical curve.
\end{proof}

Next, we set up the necessary objects for the definition of the graph transformations.

Let $p=(\nu,-\nu)$ be the intersection of $W^u_0(z_-)$ and
$W^s_0(z_+)$, as given by Lemma \ref{lem:het-point}. Moreover, for $n \geq 0$,  let $f^n(p):=(\nu_n,\nu_{n-1})\in W^s_0(z_+)$. In particular,
\[
\nu_{0} = \nu > 0, \qquad
\nu_{-1} = -\nu<0, \qquad
\nu_1 = \frac{(\lambda-1)(\lambda-2b)}{(\lambda+1)\lambda}>0.
\]
Consider the horizontal rays
\begin{align*}
    Y_- = \{(x,\nu_{-1}) \mid x \ge \nu_{0}\} \quad \textup{ and } \quad 
    Y_+ = \{(x,\nu_{0}) \mid x \ge \nu_{1}\}.
\end{align*}

Let $\gamma_1 = \beta_1$ be the closed line segment in $W_0^s(z_+)$ joining $p$ to $f(p)$. Let $\hat{C}$ be the regular quadrilateral without right boundary such that $E^B_{\hat{C}} = Y_-$, $E^T_{\hat{C}} = Y_+$, and $E^L_{\hat{C}} = \gamma_1$. Since the parallel rays $Y_-$ and $Y_+$ are contained in $\{x\geq 0\}$, we have that $f(Y_-) = \Lambda_+(Y_-)$ and $f(Y_+) = \Lambda_+(Y_+)$ are parallel rays  contained in $\{y\geq 0\}$ and with slope $-\frac1a$. The endpoints of $f(Y_-)$ and $f(Y_+)$ are $f(p)$ and $f^2(p)$, both located on the first quadrant. Let $\beta_\infty$ be the line segment in $FW^s_-$ joining $z_-$ to $f(Y_-)$. Let $A$ be the regular quadrilateral such that $E^T_A = f(Y_-)$, $E^B_A = FW^u_-$, $E^L_A = \beta_\infty$, and $E^R_A = \beta_1$.

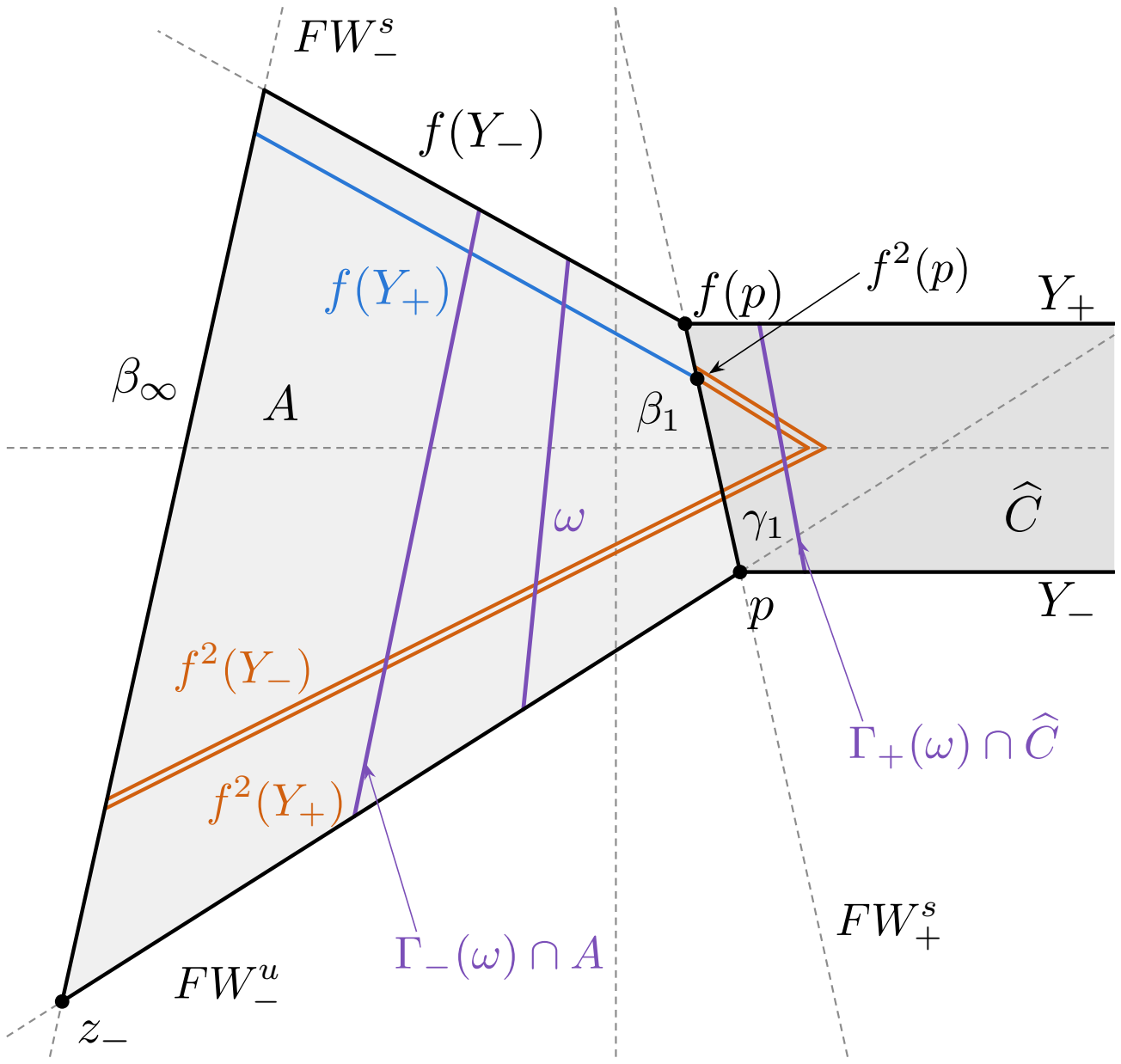
\begin{figure}[h]
    \begin{overpic}[width=0.55\textwidth, tics=10]{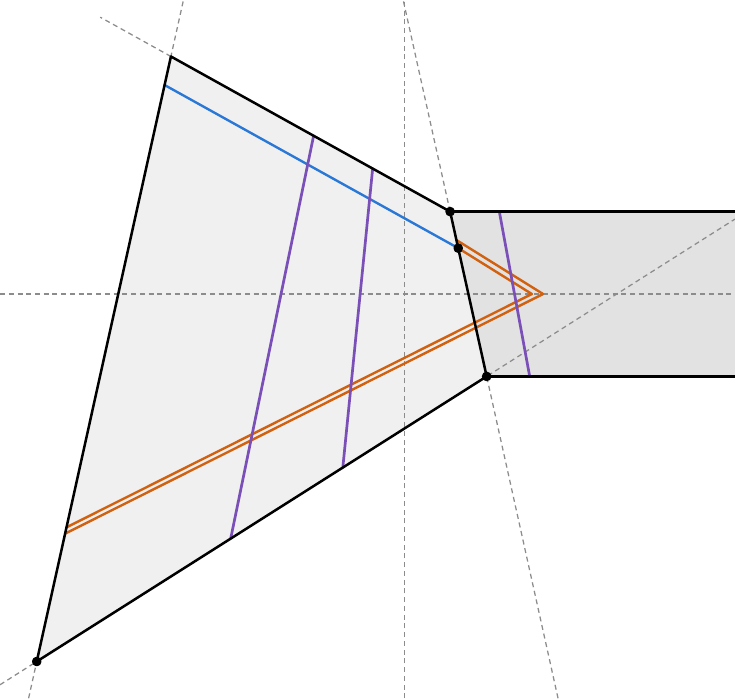}
        \put (6.3,1.3) {{\color{black}\large$\displaystyle z_-$}}
        \put (67.0,39.5) {{\color{black}\large$\displaystyle p$}}
        \put (61.8,67.7) {{\color{black}\large$\displaystyle f(p)$}}
        \put (77.5,70.0) {{\color{black}\normalsize$\displaystyle f^2(p)$}}
        \leaderline[black]{77.0}{70.8}{63.4}{61.7}
        \put (9.4,60.0) {{\color{black}\large$\displaystyle \be_\infty$}}
        \put (56.8,57.2) {{\color{black}\normalsize$\displaystyle \be_1$}}
        \put (66.4,47.5) {{\color{black}\normalsize$\displaystyle \ga_1$}}
        \put (23.0,57.5) {{\color{black}\large$\displaystyle A$}}
        \put (90.0,47.5) {{\color{black}\large$\displaystyle \Ch$}}
        \put (93.0,67.5) {{\color{black}\large$\displaystyle Y_+$}}
        \put (93.0,39.8) {{\color{black}\large$\displaystyle Y_-$}}
        \put (37.0,82.2) {{\color{black}\large$\displaystyle f(Y_-)$}}
        \put (28.5,68.0) {{\color{figblue}\large$\displaystyle f(Y_+)$}}
        \put (15.0,33.8) {{\color{figorange}\normalsize$\displaystyle f^2(Y_-)$}}
        \put (18.0,21.8) {{\color{figorange}\normalsize$\displaystyle f^2(Y_+)$}}
        \put (49.4,47.5) {{\color{figpurple}\large$\displaystyle \omega$}}
        \put (35.0,8.0) {{\color{figpurple}\normalsize$\displaystyle \Gamma_-(\omega)\cap A$}}
        \leaderline[figpurple]{37.0}{11.3}{32.4}{26.5}
        \put (76.0,27.0) {{\color{figpurple}\normalsize$\displaystyle \Gamma_+(\omega)\cap\Ch$}}
        \leaderline[figpurple]{77.3}{30.3}{71.5}{46.8}
        \put (25.8,90.8) {{\color{black}\normalsize$\displaystyle FW^s_-$}}
        \put (15.0,5.3) {{\color{black}\normalsize$\displaystyle FW^u_-$}}
        \put (74.8,11.0) {{\color{black}\normalsize$\displaystyle FW^s_+$}}
    \end{overpic}
    \caption{Setup for the definition of the graph transformations $\Gamma_-$ and $\Gamma_+$.}\label{imag1}
\end{figure}

Since $f(Y_-)$ and $f(Y_+)$ both intersect the vertical $\{x=0\}$, both $f^2(Y_-)$ and $f^2(Y_+)$ are V-line segments, bounded above on the first and second coordinates, with flip points at the horizontal $\{y=0\}$ and endpoints $f^2(p)$ and $f^3(p)$, respectively. Consequently, both $f^2(Y_-)  \cap A$ and $f^2(Y_+)  \cap A$ are line segments on the lower half plane with endpoints on $\beta_\infty$ and $\beta_1$. This setting is illustrated in Figure \ref{imag1}.

\begin{definition}\textbf{(Graph transformations)}
    For every line segment $L$, we define the line segments
    \begin{align*}
        \Gamma_-(L):= f^{-1}(L \cap \{y \le 0\}) = \La_-^{-1}(L \cap \{y \le 0\}),\\[0.8ex]
        \Gamma_+(L) := f^{-1}(L \cap \{y \ge 0\}) = \La_+^{-1}(L \cap \{y \ge 0\}).
    \end{align*}
\end{definition}

\begin{lemma}
\label{lem:graph-transf-lines-A}
Let $\omega \subset A$ be a regular vertical
line segment with endpoints on $E^T_A$ and $E^B_A$. Then:
\begin{enumerate}
  \item $\Gamma_-(\omega) \cap A$ is a regular vertical line segment with endpoints on
        $E^T_A$ and $E^B_A$. Moreover, the mapping $\omega \longmapsto \Gamma_-(\omega) \cap A$ is
        increasing with respect to the ordering $\prec$.

        \vspace*{0.1cm}
        
  \item $\Gamma_+(\omega) \cap \hat{C}$ is a regular vertical line segment with endpoints on $E^T_{\hat{C}}$ and $E^B_{\hat{C}}$. Moreover, the mapping $\omega \longmapsto \Gamma_+(\omega) \cap \hat{C}$ is decreasing with respect to the ordering $\prec$.

        \vspace*{0.1cm}

        \item Write $q_B = \omega \cap FW^u_-$ for the bottom endpoint of $\omega$, and let $k_\omega$ denote the slope of $\omega$ as a vertical curve. Then the bottom endpoint and the slope of $\Gamma_-(\omega) \cap A$ satisfy
       \begin{align*}
         \pi_1\bigl(\La_-^{-1}(q_B)\bigr) - \zeta_-
         = \frac{1}{\lambda}\bigl(\pi_1(q_B) - \zeta_-\bigr)
          \qquad \textup{ and } \qquad
           \Bigl| k_{\Gamma_-(\omega)} - \frac{b}{\lambda} \Bigr|
           \le \frac{b}{\lambda^2} \Bigl| k_\omega - \frac{b}{\lambda} \Bigr| .
       \end{align*}
\end{enumerate}
\end{lemma}

The proof of Lemma~\ref{lem:graph-transf-lines-A} is given in Appendix~\ref{app:model} (Section~\ref{app:proof-gt}). The condition $(a,b)\in P_{\mathrm{het}}$ is used in the proof of item (1) to ensure that $\la>2b$ (Lemma~\ref{lem:khet}) which guarantees that $\Gamma_-(\omega)$ crosses the top edge $E^T_A$ of $A$.

\subsection{The model and its dynamics}\label{subsec:model-dynamics}
\label{subsec:renormalization-model}
Now, we are ready to define the renormalization model. Let $(a,b) \in P_\textup{het}$. Recall from Section~\ref{subsec:graph-transformations} the regular quadrilaterals $A$ and $\hat C$ (see Figure~\ref{imag1}), and recall that $\beta_1 = \gamma_1$ is the closed line segment in $W^s_0(z_+)$ joining $p$ to $f(p)$, and that $\beta_\infty$ is the line segment in $FW^s_-$ joining $z_-$ to $f(Y_-)$. Define inductively
\begin{align*}
    \beta_{n+1} = \Gamma_-(\beta_n) \cap A \quad \textup{ for } 1 \le n < \infty,
    \qquad \textup{ and } \qquad
    \gamma_n = \Gamma_+(\beta_n) \cap \hat{C} \quad \textup{ for } 1 < n \le \infty.
\end{align*}
By Lemma \ref{lem:graph-transf-lines-A}, these sets are well defined: for every $1 \le n \le \infty$, the segment $\beta_n \subset A$ is a regular vertical line segment with endpoints on $E^T_A$ and $E^B_A$, and the segment $\gamma_n \subset \hat{C}$ is a regular vertical line segment with endpoints on $E^T_{\hat{C}}$ and $E^B_{\hat{C}}$. We write $r_n = \ga_n(0)$ for $1\leq n \leq \infty$.

Observe that, for $\omega \in \{\beta,\gamma\}$, the segments $\{\omega_n\}_{1 \le n \le \infty}$ are pairwise disjoint, with $\omega_n \subset W^s(z_+)$ for $1 \le n < \infty$ and $\omega_\infty \subset W^s(z_-)$. Moreover, the sequence $\{\omega_n\}_{1 \le n \le \infty}$ is monotone with respect to the relation $\prec$. More precisely, for any $1 \le n<m \le \infty$, we have that $\beta_m \prec \beta_n$, while  $\gamma_m \succ \gamma_n$. Finally, due to the contraction factor of $f^{-1}$ along $W_0^u(z_-)$ (see Lemma \ref{lem:graph-transf-lines-A} item (3) for more details), the segments $\beta_n$ accumulate on $\beta_\infty$ from the right, while $\gamma_n$ accumulate on $\gamma_\infty$ from the left.

Let $C$ be the bounded quadrilateral defined as $C = \{(x,y) \in \hat{C} \mid x < \gamma_\infty(y)\}$, and let $\{C_n\}_{n=2}^{\infty}$ be a partition of $C$ defined by
    $
        C_n = \{(x,y) \in \hat{C} \mid \gamma_{n-1}(y) \le x < \gamma_n(y)\}
        \quad \textup{ for } n \ge 2 .
    $

 Let $B$ be the quadrilateral bounded by edges on $\beta_2$, $\beta_1$, $f(Y_-)$, and $FW^u_-$, that is,
\begin{align*}
    B = \{(x,y) \mid \beta_2(y) < x \le \beta_1(y) \textup{ and }
    FW^u_-(x) \le y \le f(Y_-)(x)\} .
\end{align*}
For $2 \le n < \infty$, let $B_n = f^{\,n-1}(C_n)$. Then $B_n$ is a trapezoid in $B$ whose open leg lies on $\beta_2$ and whose closed leg lies on $\beta_1$, and the bases of $B_n$ converge to $FW^u_- \cap B$ as $n \to \infty$.

For $1 \le m < \infty$, let $A_m$ be the region of $A$ bounded between $\beta_{m+1}$ and $\beta_m$, containing $\beta_m$ and excluding $\beta_{m+1}$. The family $\{A_m\}_{1 \le m < \infty}$ is a partition of $A \setminus \beta_\infty$, and $A_1$ is the quadrilateral $B$. Note that $A_m \subset \{x \le 0\}$ for $m \ge 2$, so that $f$ restricted to $A_m$ coincides with the affine branch $\La_-$, whereas $B$ meets both half planes and its image is folded along the horizontal $\{y=0\}$.

Let $U_n = f(B_n)$ for $2 \le n < \infty$. Since $B_n$ meets the vertical $\{x=0\}$, the set $U_n$ is the union of two trapezoids sharing a leg on the horizontal $\{y=0\}$: one contained in $\{y \ge 0\}$ with a leg on $\gamma_1$, the other contained in $\{y \le 0\}$ with a leg on $\gamma_1$. Denote by $(u^L_n,0)$ and $(u^R_n,0)$ the endpoints of the common leg, labeled so that $u^L_n \le u^R_n$, and recall that $(u_\infty,0)$ is the endpoint of $W^u_0(z_-)$. 

As in Proposition 2.9 in \cite{Ou22}, our renormalization model for $P_{\textup{het}}$ also satisfies the \textit{forcing relation} in the family of sets $\{U_n\}_{n\geq 2}$.

\begin{prop}[Forcing relation]\label{prop:forcing}
If $(a,b)\in P_{\mathrm{het}}$, then
$$
    r_1 < u^L_2 < u^R_2 < u^L_3 < u^R_3 < \cdots < u_\infty.
$$
\end{prop}

\begin{proof}
Observe that $f(0,k)=(a-b-1-bk,0)$, that is, the restriction $f|_{\{x=0\}}$ is an affine bijection onto $\{y=0\}$ that reverses order because we assume $b>0$. Moreover, $FW^u_-$ meets $\{x=0\}$ at one point $(0,k_\infty)$, and $f(0,k_\infty)=(u_\infty,0)$.

By construction, each $B_n$ is a non-degenerate trapezoid in $B$ with its open leg on $\be_2\subset\{x \leq 0\}$ and its closed leg on $\be_1\subset\{x>0\}$. Set $J_n=B_n\cap \{x=0\}$. Then each $J_n$ is a line segment and $f(J_n)$ is the common leg of the two trapezoids of $U_n$, with endpoints $(u^L_n,0)$ and $(u^R_n,0)$. In particular, $u^L_n < u^R_n$ for every $n \in \N$. The segment $J_n$ is closed since $C_n$ contains its two horizontal edges on $Y_\mp$ and hence $B_n$ contains its two bases, on which the endpoints of $J_n$ lie. 

Note that the sets $B_n=f^{\,n-1}(C_n)$ are pairwise disjoint, and that each of them crosses $B$ from $\be_2$ to $\be_1$. Hence, the $J_n$ are pairwise disjoint subsegments of $B\cap\{x=0\}$. By construction $B_{n+1}$ lies between $B_n$ and the side $FW^u_-$ of $B$, and the bases of $B_n$ converge to $FW^u_-\cap B$, so $J_{n+1}$ lies between $J_n$ and the endpoint $(0,k_\infty)$, and $J_n$ accumulate on $(0,k_\infty)$ with no $J_n$ containing that point. Writing $J_n=[k^+_n,k^-_n]$, this means
$$
    k_\infty<\cdots<k^+_{n+1}<k^-_{n+1}<k^+_n<k^-_n<\cdots<k^+_2<k^-_2.
$$
All the inequalities being strict because the $J_n$ are closed, disjoint and non-degenerate. Since $f|_{\{x=0\}}$ reverses order, and sends $(0,k_\infty)$ to $(u_\infty,0)$ from the chain above, we obtain
$$u^L_2 < u^R_2 < \cdots < u^L_n < u^R_n < u^L_{n+1} < \cdots <u_\infty.
$$

It remains to prove $r_1<u^L_2$. By direct computations, one has
$$
    u^L_2=\frac{(\la-1)\left(\la^4+(1-2b)\la^3-b\la^2+b\la-b^2\right)}{\la(\la+1)(\la^2+b)},
$$
and consequently,
\begin{align*}
    u^L_2-r_1=\frac{\la^2(\la-1)(\la-2b)}{(\la+1)(\la^2+b)},
\end{align*}
which is positive exactly when $\la-2b>0$, that is, on $P_{\mathrm{het}}$ by Lemma~\ref{lem:khet}.
\end{proof}
Here, the inequalities $u^L_n<u^R_n<u^L_{n+1}$ are strict because we assume $b>0$ and $r_1<u^L_2$ holds precisely on $P_{\textup{het}}$.

\begin{remark}
The turning points $u^L_n$ and $u^R_n$ converge exponentially to $u_\infty$ as $n\to\infty$. Indeed, by Lemma~\ref{lem:model-transitions} below we have $B_n=\Lambda_-^{\,n-2}(f(C_n))$ with $f(C_n)\subset A$, and $\Lambda_-$ preserves the line $FW^u_-$ and contracts by the factor $\mu$ in the direction of $FW^s_-$. Hence the distance from $J_n$ to $(0,k_\infty)$ is at most a constant times $\mu^n$, and the same holds for $u_\infty-u^L_n$ and $u_\infty-u^R_n$.
\end{remark}

\begin{remark}
For every $m\geq 2$ the regions $A_m$, $C_m$ and $B_m$ vary continuously with $(a,b) \in P_{\textup{het}}$. Therefore, we say that the renormalization model depends continuously on the parameters.
\end{remark}

\begin{definition}[Renormalization model] The  families $\{C_n\}_{n \ge 2}$, $\{A_n\}_{n \ge 2}$, $\{B_n\}_{n \ge 2}$ and $\{U_n\}_{n \ge 2}$ constitute the \textit{renormalization model} of $f_{a,b}$, for parameters $(a,b) \in P_\textup{het}$. Since $f^{n}(C_n) = U_n \subset \hat{C}$ for every $2 \le n < \infty$, this model
defines a \textit{renormalization map} given by the first return map to $\hat C$. 
\end{definition}

\begin{figure}[h]
    \begin{overpic}[width=0.65\textwidth, tics=10]{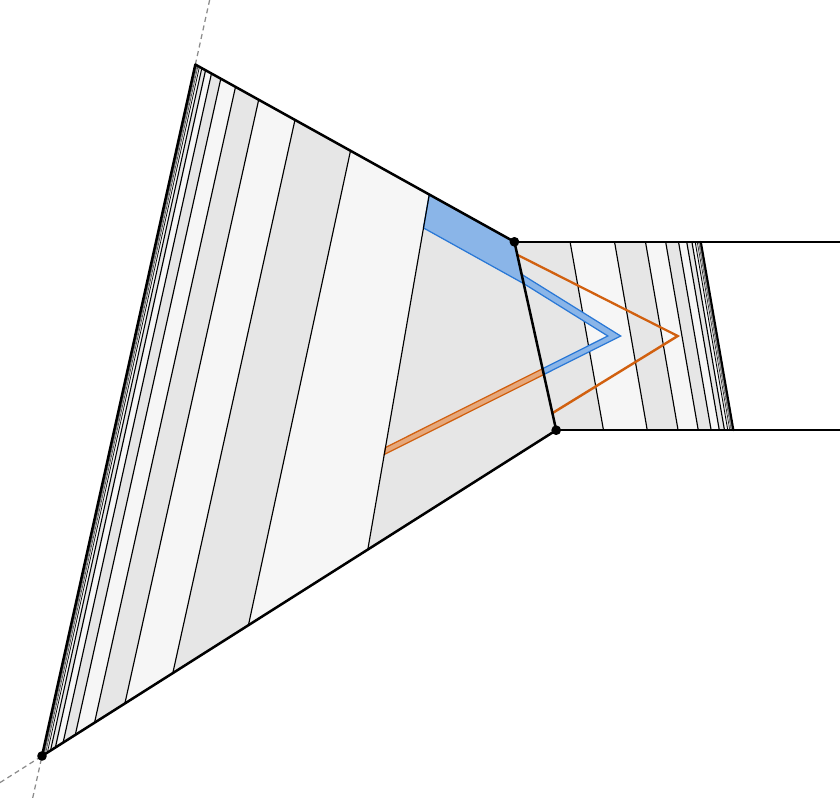}
        \put (6.3,1.3) {{\color{black}\large$\displaystyle z_-$}}
        \put (9.9,60.0) {{\color{black}\large$\displaystyle \be_\infty$}}
        \put (50.6,59.0) {{\color{black}\normalsize$\displaystyle A_1=B$}}
        \put (41.4,59.0) {{\color{black}\normalsize$\displaystyle A_2$}}
        \put (32.1,59.0) {{\color{black}\normalsize$\displaystyle A_3$}}
        \put (25.9,59.0) {{\color{black}\normalsize$\displaystyle A_4$}}
        \put (21.2,59.0) {{\color{black}\normalsize$\displaystyle \cdots$}}
        \put (44.8,25.8) {{\color{black}\normalsize$\displaystyle \be_2$}}
        \put (30.6,16.8) {{\color{black}\normalsize$\displaystyle \be_3$}}
        \put (21.6,11.1) {{\color{black}\normalsize$\displaystyle \be_4$}}
        \put (60.0,37.5) {{\color{black}\normalsize$\displaystyle \be_1$}}
        \put (64.7,40.0) {{\color{black}\normalsize$\displaystyle p$}}
        \put (61.9,67.5) {{\color{black}\normalsize$\displaystyle \ga_1$}}
        \put (68.1,67.5) {{\color{black}\normalsize$\displaystyle \ga_2$}}
        \put (73.4,67.5) {{\color{black}\normalsize$\displaystyle \ga_3$}}
        \put (83.7,67.5) {{\color{black}\normalsize$\displaystyle \ga_\infty$}}
        \put (67.2,40.0) {{\color{black}\normalsize$\displaystyle C_2$}}
        \put (72.6,40.0) {{\color{black}\normalsize$\displaystyle C_3$}}
        \put (77.1,40.0) {{\color{black}\normalsize$\displaystyle C_4$}}
        \put (92.0,53.5) {{\color{black}\large$\displaystyle \hat C$}}
        \put (94.0,67.5) {{\color{black}\normalsize$\displaystyle Y_+$}}
        \put (94.0,40.0) {{\color{black}\normalsize$\displaystyle Y_-$}}
        \put (37.0,19.8) {{\color{black}\normalsize$\displaystyle FW^u_-$}}
        \put (14.3,7.3) {{\color{black}\normalsize$\displaystyle \cdots$}}
        \put (78.4,68.0) {{\color{black}\normalsize$\displaystyle \cdots$}}
        \put (81.4,40.5) {{\color{black}\normalsize$\displaystyle \cdots$}}
        \put (29.0,85.8) {{\color{black}\normalsize$\displaystyle f(Y_-)$}}
        \put (56.0,76.5) {{\color{black}\normalsize$\displaystyle f(p)$}}
        \leaderline[black]{58.8}{76.0}{60.9}{67.1}
        \put (38.0,80.0) {{\color{figblue}\large$\displaystyle B_2$}}
        \leaderline[figblue]{42.3}{80.2}{55.3}{67.4}
        \put (50.0,23.0) {{\color{figorange}\large$\displaystyle B_3$}}
        \leaderline[figorange]{52.5}{26.3}{55.2}{45.4}
        \put (69.8,27.8) {{\color{figblue}\large$\displaystyle U_2$}}
        \leaderline[figblue]{72.2}{31.3}{72.0}{53.8}
        \put (84.6,27.8) {{\color{figorange}\large$\displaystyle U_3$}}
        \leaderline[figorange]{86.3}{31.3}{80.2}{53.9}
    \end{overpic}
    \caption{The renormalization model: $\{C_n\}_{n \ge 2}$, $\{A_n\}_{n \ge 2}$, $\{B_n\}_{n \ge 2}$ and $\{U_n\}_{n \ge 2}$.}\label{imag2}
\end{figure}
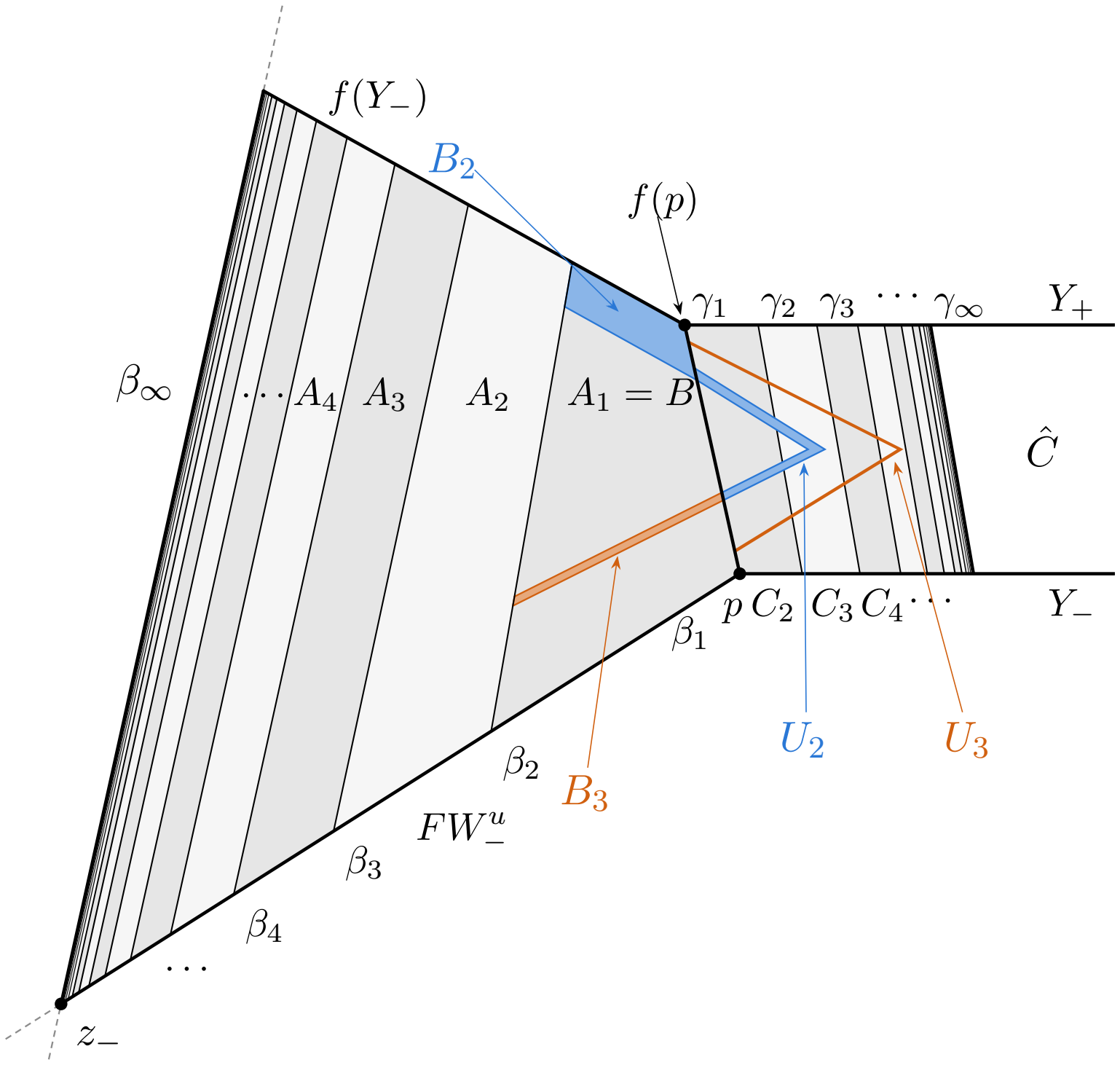

We now describe how an orbit travels through the pieces of the renormalization model.

\begin{lemma}
\label{lem:model-transitions}
The following hold for the pieces of the renormalization model.
\begin{enumerate}
    \item $f(C_n) \subset A_{n-1}$ for every $2 \le n < \infty$.

    \vspace*{0.1cm}
    \item $f(A_m) \subset A_{m-1}$ for every $m \ge 2$.

    \vspace*{0.1cm}
    \item $f(\beta_\infty) \subset \beta_\infty$ and $f(\gamma_\infty) \subset \beta_\infty$.
    Moreover, the orbit of a point on $\beta_\infty \cup \gamma_\infty$ converges to
    $z_-$.
\end{enumerate}
\end{lemma}

\begin{proof}
Since $\hat C \subset \{x \ge 0\}$, the restriction of $f$ to $\hat C$ is the branch $\La_+$. By definition $\gamma_n = \Gamma_+(\beta_n) \cap \hat C$, and therefore $f(\gamma_n) \subset \beta_n$ for $1 < n \le \infty$. Since $\La_+$ is a bijection and $C_n$ is the region of $\hat C$ bounded between $\gamma_{n-1}$ and $\gamma_n$, its image is the region bounded between $\beta_{n-1}$ and $\beta_n$, which is $A_{n-1}$. This proves item (1).

For item (2), note that $A_m \subset \{x \le 0\}$ when $m \ge 2$, so that $f|_{A_m} = \La_-$. By construction, $\La_-(\beta_{m+1}) \subset \beta_m$ and $\La_-(\beta_m) \subset \beta_{m-1}$. Since $\La_-$ is an affine bijection with positive determinant $b$, it maps the region bounded between $\beta_{m+1}$ and $\beta_m$ into the region bounded between $\beta_m$ and $\beta_{m-1}$, which is $A_{m-1}$.

For item (3), the segment $\beta_\infty$ is contained in $FW^s_-$, which is invariant under $\La_-$, and $f(\gamma_\infty) \subset \beta_\infty$ by the first paragraph. The restriction of $\La_-$ to $FW^s_-$ is affine with multiplier $\frac{b}{\lambda} < 1$ and fixed point $z_-$, so every orbit on $\beta_\infty$ converges to $z_-$.
\end{proof}

In other words, an orbit entering $C_n$ is carried to the left across the regions $A_{n-1}, A_{n-2}, \dots, A_1 = B$, one region per iterate, and is then folded back into $\hat C$. In particular, iterating items (1) and (2) of Lemma \ref{lem:model-transitions} gives $f^{\,n-1}(C_n) \subset A_1 = B$, which justifies the assertion that $B_n\subset B$. Observe that points in $B$ can be mapped within $\hat C\setminus \overline C$, which is the region strictly to the right of $\gamma_\infty$.

Let $E$ be the set of points lying strictly on the left of $FW^s_-$ and in the negative half plane $\{x \le 0\}$, which we call the escaping region.

\begin{lemma}\label{lem:escape}
The escaping region satisfies $f(E) \subset E$, and both coordinates of $f^n(z)$ tend to $-\infty$ as $n \to \infty$, for every $z \in E$. Moreover, if $v \in \hat{C}$ lies strictly on the right of $\gamma_\infty$, then $f(v) \in E$.
\end{lemma}

\begin{proof}
By studying the affine map $\Lambda_-$, one can easily prove that $\Lambda_-(E) \subset E$ and that both coordinates of $\Lambda_-^n(z)$ tend to $-\infty$ as $n \to \infty$ for every $z \in E$. Since $E \subset \{x \le 0\}$, we have that $f\vert_E = \Lambda_-\vert_E$. Hence, $f(E) \subset E$ and both coordinates of $f^n(z)$ tend to $-\infty$ as $n \to \infty$, for every $z \in E$.

For the last assertion, note that on $\hat C \subset \{x \ge 0\}$ we have $f = \La_+$, whose eigenvalues are both negative; hence $\La_+$ interchanges the two closed half planes bounded by $FW^s_-$. Since $f(\gamma_\infty) \subset \beta_\infty \subset FW^s_-$ by Lemma \ref{lem:model-transitions}, and since $\gamma_\infty$ separates $\hat C$, the points lying strictly on the right of $\gamma_\infty$ are mapped strictly to the left of $FW^s_-$. The second assertion follows because $FW^s_- \subset \{x \le 0\}$, the segment $W^s_0(z_-)$ meeting the horizontal $\{y=0\}$ at the origin.
\end{proof}

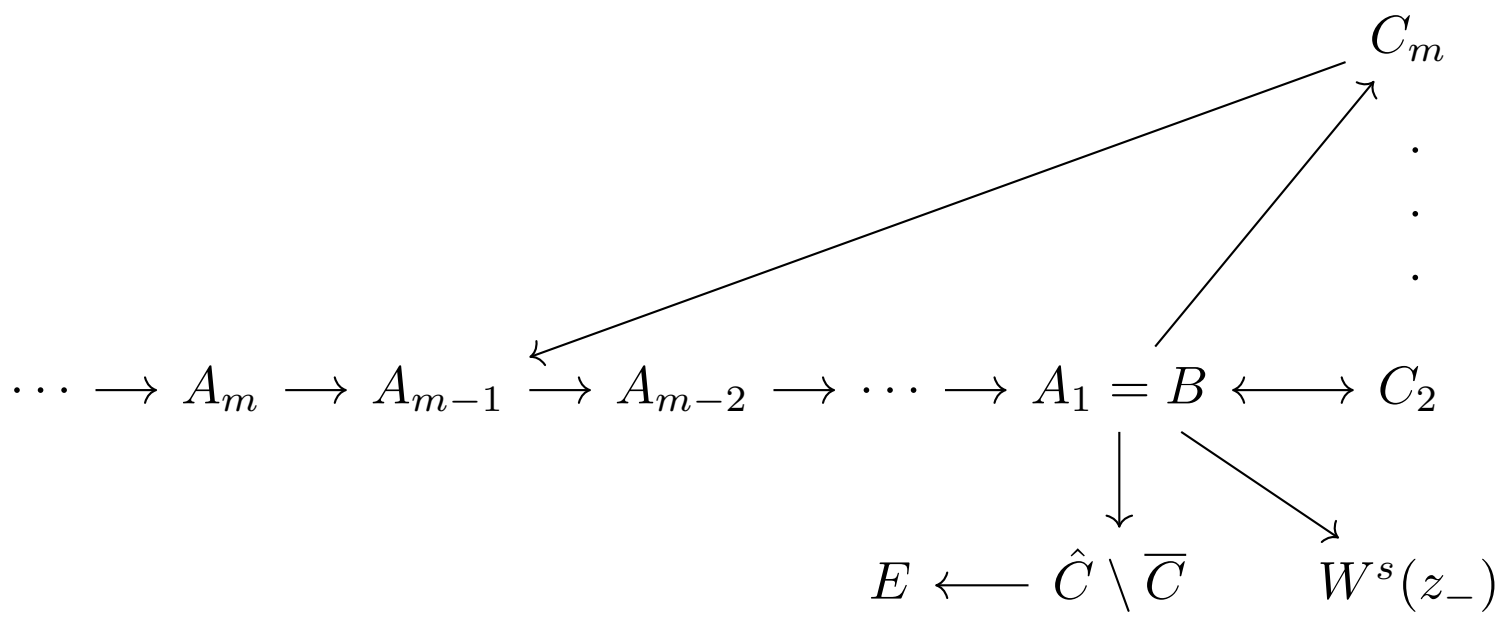
\begin{figure}[h]
    \centering
    \begin{tikzcd}[row sep=small, column sep=small]
        &&&&&& C_m &\\
        &&&&&& \parbox[t]{0.1mm}{. . .} &\\
        \cdots & A_m & A_{m-1} & A_{m-2} & \cdots & A_1 = B & C_2 & \\[2ex]
        &&& & E  & \hat C\setminus \overline C & W^s(z_-) &  \ \ \ 
        \arrow[from=3-1, to=3-2]
        \arrow[from=3-2, to=3-3]
        \arrow[from=3-3, to=3-4]
        \arrow[from=3-4, to=3-5]
        \arrow[from=3-5, to=3-6]
        \arrow[leftrightarrow, from=3-6, to=3-7]
        \arrow[from=3-6, to=1-7]
        \arrow[from=1-7, to=3-3]
        \arrow[from=3-6, to=4-6]
        \arrow[from=3-6, to=4-7]
        \arrow[from=4-6, to=4-5]
    \end{tikzcd}
    \caption{The trajectory of a point through the pieces of the renormalization model.}\label{imag3}
\end{figure}

The trajectories described by Lemmas \ref{lem:model-transitions} and \ref{lem:escape} are summarized in the diagram of Figure \ref{imag3}.

\subsection{The trapping region and the spinning attractor}\label{sec:lozi_att}
We now construct the trapping region that allows us to define the attractor. Consider the lines
\begin{align*}
    \ell_{\textup{left}} = FW^s_-, \qquad \ell_{\textup{bot}} = FW^u_-, \qquad \textup{ and } \qquad
    \ell_{\textup{top}} = \La_+(\ell_{\textup{bot}}),
\end{align*}
and recall that $(u_\infty,0)$, with $u_\infty = \lambda-1$, is the endpoint of $W^u_0(z_-)$. By construction, we know that the lines $\ell_{\textup{left}}$ and $\ell_{\textup{bot}}$ intersect at the point $z_-$, and the lines $\ell_{\textup{bot}}$ and $\ell_{\textup{top}}$ intersect at the point $(u_\infty,0)$. 

\begin{lemma}
\label{lem:triangle}
The lines $\ell_{\textup{left}}$ and $\ell_{\textup{top}}$ intersect at the point $ q_T = \Bigl( \frac{2b\lambda^2 + 2b^2 - \lambda^3 - 3b\lambda}{\lambda(\lambda^2+3b)},\ \frac{\lambda^2-b}{\lambda^2+3b} \Bigr) \in \beta_\infty.$ In particular, the lines $\ell_{\textup{left}}$, $\ell_{\textup{bot}}$ and $\ell_{\textup{top}}$ bound a triangle contained in the region $A \cup \hat C$.
\end{lemma}

\begin{proof}
By applying $\La_+$ on the line $\ell_{\textup{bot}}$, one can deduce that
$
    \ell_{\textup{top}} = \{(x,y) \;|\;
    x = u_\infty - (\lambda + \tfrac{2b}{\lambda}) y \} .
$
Since $\ell_{\textup{left}} = \{x = \frac{b}{\lambda}(y+1)-1\}$, the intersection point is given by $\frac{b}{\lambda}(y+1)-1 = (\lambda-1) - (\lambda+\frac{2b}{\lambda})y.$ By isolating the variable, and substituting in the equation of $\ell_{\textup{left}}$, we can find the coordinates of $q_T$. The second coordinate of $q_T$ is positive because $\lambda > 1 \ge b$, and its first coordinate is negative because $\lambda(\lambda^2+3b) - 2b(\lambda^2+b) = \lambda^2(\lambda - 2b) + b(3\lambda - 2b) > 0$, using $\lambda > 2b$ for $(a,b) \in P_{\textup{het}}$  by Lemma \ref{lem:khet}. So $q_T$ lies in the second quadrant. 

Recall from Section \ref{subsec:graph-transformations} that, the line carrying $f(Y_-)$ is $\{x = \nu_1 - a(y-\nu)\}$. By direct computation,
\begin{align*}
    \pi_2\bigl(\ell_{\textup{left}} \cap f(Y_-)\bigr)
    = \frac{\lambda\,(\lambda^2+\lambda-2b)}{(\lambda+1)(\lambda^2+2b)}.
\end{align*}
This allows us to conclude that $\pi_2(q_T) \le \pi_2(\ell_{\textup{left}} \cap f(Y_-))$, because
\begin{align*}
    \lambda(\lambda^2+\lambda-2b)(\lambda^2+3b) - (\lambda^2-b)(\lambda+1)(\lambda^2+2b)
    = 2b\bigl(\lambda^2 - 2b\lambda + b\bigr) \ge 0 .
\end{align*}

Recall that $\beta_\infty$ is a segment in $\ell_{\textup{left}}$ joining $z_-=(-1,-1)$ to the intersection point in $\ell_{\textup{left}} \cap f(Y_-)$, which lies in the second quadrant. Since $-1 < \pi_2(q_T)< \pi_2(\ell_{\textup{left}} \cap f(Y_-))$, we get $q_T \in \beta_\infty$.
\end{proof}

\begin{definition}\textbf{(Trapping region)}
\label{def:trapping-region}
    Let $T$ be the closed triangle bounded by $\ell_{\textup{left}}$, $\ell_{\textup{bot}}$ and $\ell_{\textup{top}}$, whose vertices are $z_-$, the point $(u_\infty,0)$, and the point in $\ell_{\textup{left}} \cap \ell_{\textup{top}}$ given by Lemma~\ref{lem:triangle}.
\end{definition}

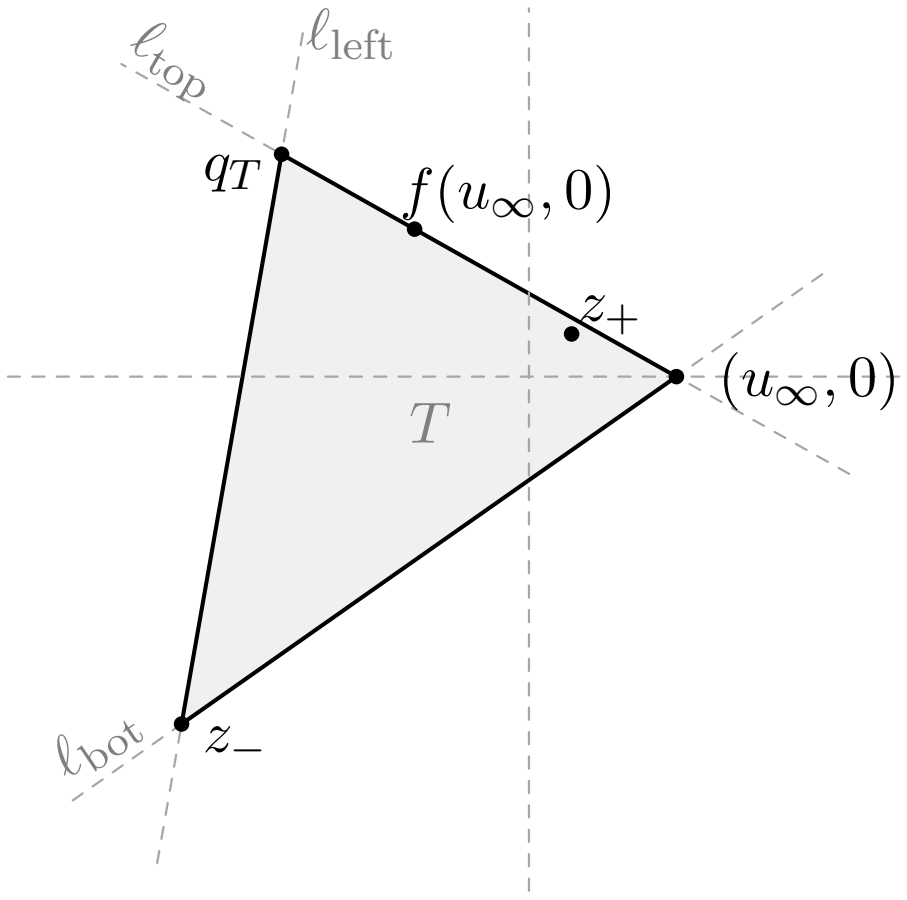
\begin{figure}[h!]
    \centering
\begin{overpic}[width=0.4\textwidth, tics=10]{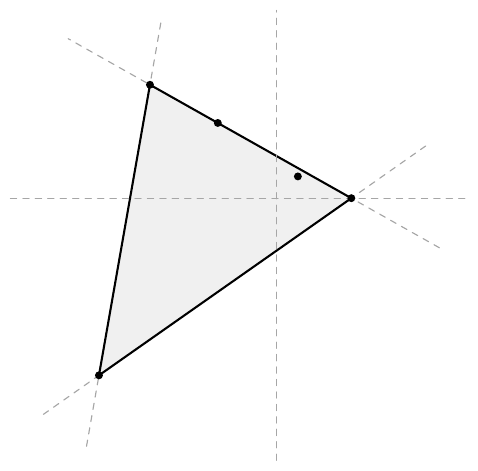}
    \put (23,17) {{\color{black}\large$\displaystyle z_-$}}
    \put (23,78) {{\color{black}\large$\displaystyle q_T$}}
    \put (63,63) {{\color{black}\large$\displaystyle z_+$}}
    \put (44,75) {{\color{black}\large$\displaystyle f(u_\infty,0)$}}
    \put (78,55) {{\color{black}\large$\displaystyle (u_\infty,0)$}}
    \put (45,50) {{\color{gray}\large$\displaystyle T$}}
    \put (14,92) {\rotatebox{-30}{\color{gray}\large$\displaystyle \ell_{\mathrm{top}}$}}
    \put (34,92) {{\color{gray}\large$\displaystyle \ell_{\mathrm{left}}$}}
    \put (6,14) {\rotatebox{34}{\color{gray}\large$\displaystyle \ell_{\mathrm{bot}}$}}
\end{overpic}
    \caption{The trapping region $T$ bounded by the lines $FW^s_-$, $FW^u_-$ and $\La_+(FW^u_-)$.}\label{imag4}
\end{figure}

Before we define the attractor, we state Ou's global dichotomy for Lozi maps (Theorem B.1 in \cite{Ou22}). In fact, here we present an alternative formulation  under the hypothesis that $T$ is forward-invariant. This version will be relevant for our purposes, especially to prove Theorem \ref{thm:decomposition}, and it follows from studying the dynamics of $f$ in each edge of the trapping region $T$. The details are left to the reader.

\begin{thm}[{\cite[Theorem B.1]{Ou22}}]\label{thm:original_dicothomy}
    Let $(a,b) \in P_{\mathrm{het}}$ and $v \in \mathbb{R}^2$. If $T$ is forward invariant, then exactly one of the
following holds:
\begin{enumerate}
\item The point $v$ lies on the lower branch of $W^s(z_-)$, that means, $v \in \ell_{\textup{left}} \cap \{y < \pi_2(z_-)\};$
 \vspace*{0.1cm}
    \item $\lim_{n \to \infty} \pi_1 \circ f^{n}(v)
           = \lim_{n \to \infty} \pi_2 \circ f^{n}(v) = -\infty$;
           \vspace*{0.1cm}
    \item $\exists N>0$ such that $f^n(v) \in T$ for every $n \geq N$.
\end{enumerate}
\end{thm}

We now turn to the Lozi map attractor. We begin with a lemma that identifies the parameters for which the trapping region $T$ is forward-invariant.

\begin{lemma}
\label{lem:T-invariance}
We have $f(T \cap \{x \le 0\}) \subset T$. Moreover, we have the following equivalence 
$$f(T) \subset T \ \iff \ u_\infty \leq r_\infty \ \iff \  (\lambda-1)\Bigl(\lambda-1+\frac{2b}{\lambda}\Bigr) \le 1-b .$$
\end{lemma}

\begin{proof}
On $\{x \le 0\}$ the map $f$ coincides with $\La_-$, whose eigenvalues $\lambda$ and $\frac{b}{\lambda}$ are positive; hence $\La_-$ preserves both $\ell_{\textup{left}}$ and $\ell_{\textup{bot}}$, and each of the closed half planes they bound. Therefore $f(T \cap \{x \le 0\})$ is contained in the region lying on the right of $\ell_{\textup{left}}$ and above $\ell_{\textup{bot}}$, and it is contained in $\{y \le 0\}$ because $\pi_2 \circ \La_- = \pi_1$. Such points satisfy $x \le \lambda(y+1)-1 \le u_\infty$, so they lie on the left of $\ell_{\textup{top}}$, and hence in $T$.

The set $T \cap \{x \ge 0\}$ is the triangle with vertices $(u_\infty,0)$, $(0,h_-(0))$ and $(0,k)$, where $h_-(0) = \pi_2\bigl(\ell_{\textup{bot}} \cap \{x=0\}\bigr)$ and $k = \pi_2\bigl(\ell_{\textup{top}} \cap \{x=0\}\bigr)$. Since $\La_+$ is an affine bijection, $f(T \cap \{x \ge 0\})$ is the triangle with vertices $\La_+(u_\infty,0)$, $(u_\infty,0)$ and $(a-b-1-bk,0)$, and it is contained in $T$ if and only if these three vertices lie on the right of $\ell_{\textup{left}}$. The last two of them do. For the first, we compute
\begin{align*}
    \pi_1 \circ \La_+(u_\infty,0)
    = -(\lambda-1)\Bigl(\lambda-1+\frac{2b}{\lambda}\Bigr)
    \qquad \textup{ and } \qquad
    v_-(u_\infty) = \frac{b}{\lambda}(u_\infty+1) - 1 = b-1 .
\end{align*}
Thus the condition $\pi_1 \circ \La_+(u_\infty,0) \ge v_-(u_\infty)$ is exactly the inequality $ (\lambda-1)\Bigl(\lambda-1+\frac{2b}{\lambda}\Bigr) \le 1-b $.
\end{proof}
We restrict our attention to the parameters for which the inequalities of Lemma \ref{lem:T-invariance} are strict
\begin{align*}
    P_{\mathrm{att}} := \Bigl\{(a,b) \in P_{\mathrm{het}} \;\Big|\;
    (\lambda-1)\Bigl(\lambda-1+\frac{2b}{\lambda}\Bigr) < 1-b \Bigr\}.
\end{align*}
The same inequality appears in \cite{GS21}; see Remark~\ref{rmk:GS21} for a comparison of the two constructions. Let $(a,b) \in P_{\mathrm{att}}$. Since $r_m \nearrow r_\infty$ and $u_\infty < r_\infty$, there exists $m \ge 2$ with $u_\infty < r_m$. We may define
\[
    M := \min\bigl\{ m \ge 2 \;\big|\; u_\infty < r_m \bigr\} < \infty .
\]
By construction, the trapping region satisfies
\begin{align*}
    T \cap \hat{C} \subset C_2 \cup \cdots \cup C_M \qquad \textup{and} \qquad C_n \cap T = \varnothing, \ \forall n > M.
\end{align*}
Since $C_n$ is the set of points of $C$ whose first return time to $C$ equals $n$, the integer $M$ is the maximal first return time of the renormalization model on $T$, and it is the least index for which the above inclusion holds. Outside $P_{\mathrm{att}}$ no such integer exists. On the boundary $u_\infty = r_\infty$ every piece $C_n$ meets $T$, so the first return times are unbounded; and when $u_\infty > r_\infty$ part of $U_m$ lies strictly on the right of $\gamma_\infty$ for $m$ large, so the corresponding orbits leave the model and escape by Lemma \ref{lem:escape}. 

Accordingly, we define $D_M$ as the region of the renormalization model in between $\beta_M$ and $\gamma_M$, i.e.
\begin{align*}
    D_M := \bigcup_{m=1}^{M-1} \overline{A_m} \ \cup \bigcup_{n=2}^{M} \overline{C_n}.
\end{align*}
Note that $D_M$ is a non-separating continuum set, which is forward invariant, since $u_\infty<r_M$. Moreover, $z_- \notin D_M$, since the fixed-point $z_-$ lies on $\beta_\infty$, which is strictly on the left of $\beta_M$. The same argument shows more, namely that $W^u(z_-)$ meets $D_M$ only beyond its intersection point with $\beta_M$.

\begin{definition}
\label{def:lozi-attractor}
    Let $(a,b) \in P_{\mathrm{att}}$. We define the \emph{maximal attractor} $\mathcal M$ and  \emph{spinning attractor} $\mathcal X$ as
    \begin{align*}
        \mathcal{M} := \bigcap_{n \ge 0} f^{n}(T) \qquad \textup{and} \qquad \mathcal{X} := \bigcap_{n \ge 0} f^{n}(D_M).
    \end{align*}
Moreover, we refer to $\mathcal H := W^u(z_-)\cap T$ as the \emph{hair} of the maximal attractor $\mathcal M$.
\end{definition}

Both definitions are meaningful. By Lemma \ref{lem:T-invariance} the sets $f^n(T)$ form a nested sequence of nonempty non-separating continua, and by the inequality $u_\infty<r_M$ so do the sets $f^n(D_M)$, hence $\mathcal{M}$ and $\mathcal{X}$ are nonempty non-separating continua $f$-invariant sets. In particular, $\mathcal{M}$ and $\mathcal{X}$ are the largest $f$-invariant subsets of $T$ and of $D_M$ respectively. On the other hand, the hair $\mathcal H$ consists of the right side branch of the unstable manifold $W^u(z_-)$. Recall that the $W^u_0(z_-)$ is exactly the edge of $T$ joining $z_-$ to $(u_\infty,0)$. Hence, the hair can be obtained by the increasing union of iterates $ \mathcal H =\bigcup_{k\ge0} f^k(W^u_0(z_-))$.

It remains to record the last property of $\SX$ needed for the prime end construction, and later on Corollary~\ref{cor:hausdorff-discontinuity}.

\begin{lemma}\label{lem:nondegenerate}
If $(a,b)\in P_{\textup{att}}$, then $W^u(z_+)\subset\SX$. In particular, $\SX$ is a nondegenerate non-separating continuum and its prime end rotation number $\rho(\SX)$ is well defined.
\end{lemma}

\begin{proof}
Note that $z_+\in\textup{int}(D_M)$ for every $M\ge2$. Let $\al\subset W^u_0(z_+)$ be an arc around $z_+$ contained in $D_M$, so that $\al\subset f(\al)$ and $\bigcup_{n\ge0}f^n(\al)=W^u(z_+)$. The forward invariance of $D_M$ then gives $W^u(z_+)\subset\bigcap_{n\ge0}f^n(D_M)=\SX$.
\end{proof}

The following theorem shows that $\mathcal M$ decomposes as the disjoint union of $\mathcal X$ and $\mathcal H$. This result allows us to show that, although $\mathcal M$ is the largest attractor of $f$, all the relevant dynamics that stays away from $z_-$ is captured by the spinning attractor $\mathcal X$. In particular, the theorem strengthens the global dichotomy of Ou (see Theorem \ref{thm:original_dicothomy}) for parameters in $P_{\textup{att}}$.

\begin{thm}\label{thm:decomposition}
Let $(a,b)\in P_{\mathrm{att}}$. Then, we have the decomposition $\mathcal M=\mathcal X\sqcup\mathcal H$. Moreover, 
\begin{enumerate}
  \item[(1)] If $v\in\mathbb R^2$ has bounded forward orbit, then $\omega(v)\subset\mathcal M$. Moreover, if we assume $v \notin W^s(z_-)$, then in fact  $\omega(v)\subset\mathcal X$.
  \item[(2)] If $K$ is a bounded $f$-invariant set, then $K\subset\mathcal M$. Moreover, assuming $z_-\notin\overline K$, then $K\subset\mathcal X$.
\end{enumerate}
\end{thm}

\begin{figure}[h!]
    \centering
    \includegraphics[width=0.75\textwidth]{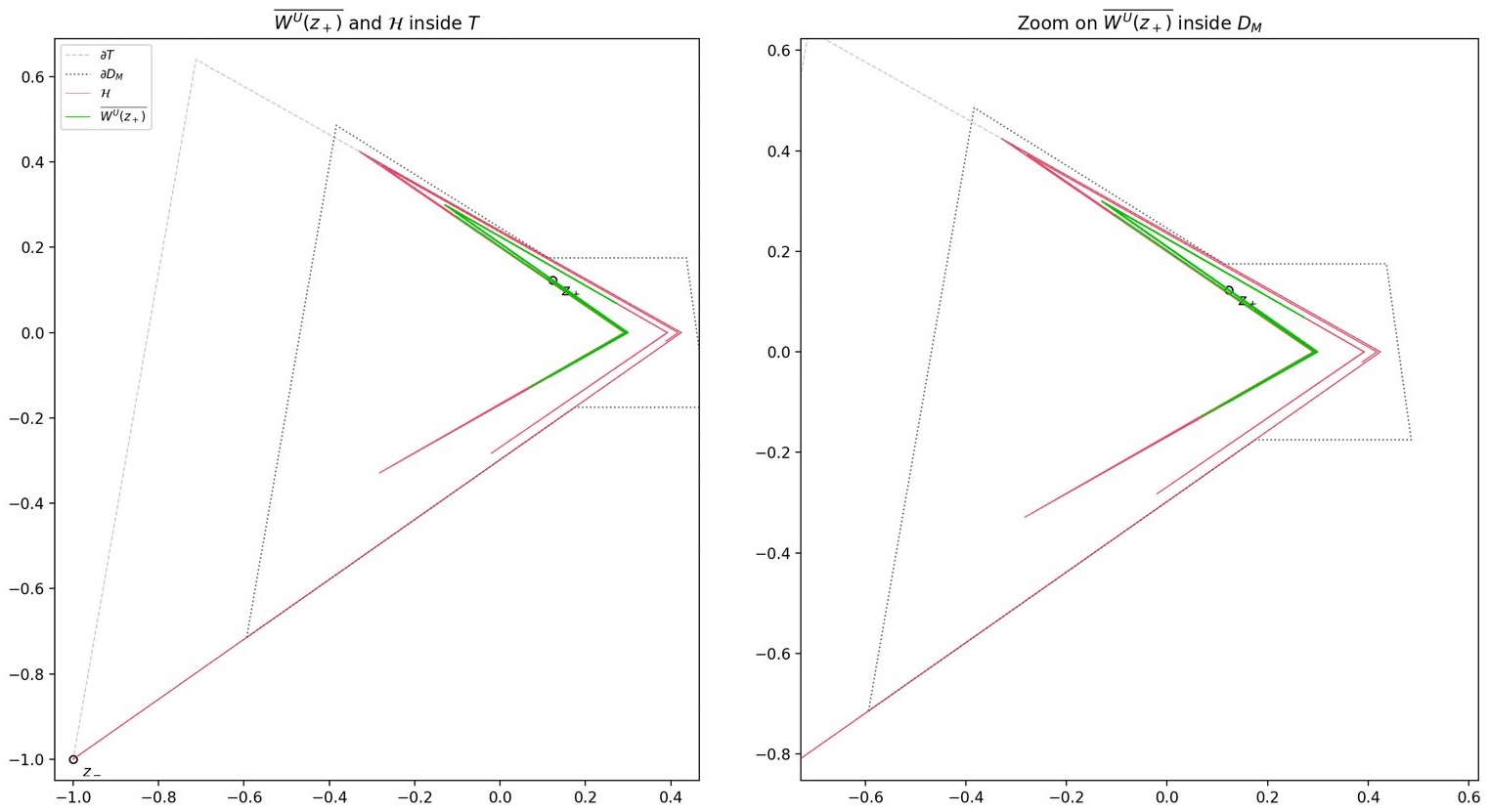}
    \caption{Plot of the attractor $\mathcal M$, with $\mathcal X$ and $\mathcal H$ distinguished by colors, for parameters a=1.6,b=0.25}\label{imag6}
\end{figure}

In order to prove Theorem \ref{thm:decomposition}, we will need the following auxiliary lemmas.

\begin{lemma}
\label{lem:climbing}
Let $(a,b) \in P_{\textup{het}}$ and let $z \in A_{m_0}$, with $m_0 \ge 2$. If
$f^{-i}(z) \in A_{m_0+i}$ for every $i \ge 0$, then $z \in FW^u_-$.
\end{lemma}

\begin{proof}
For $j \ge 2$ we have $A_j \subset \{x \le 0\}$, so $f$ coincides with $\La_-$ on every $A_j$ with $j \ge 2$, and therefore $f^{-i}(z) = \La_-^{-i}(z)$ for every $i \ge 0$.

The eigenvalues of $\La_-$ are $\lambda > 1$ and $\frac{b}{\lambda} < 1$, with eigenvectors $e^u = (\lambda,1)$ and $e^s = \bigl(\frac{b}{\lambda},1\bigr)$ spanning $FW^u_-$ and $FW^s_-$ respectively. Writing $z - z_- = \alpha\,e^u + \sigma\,e^s$, we obtain
\begin{align*}
    \La_-^{-i}(z) - z_- = \lambda^{-i}\alpha\,e^u
    + \Bigl(\frac{\lambda}{b}\Bigr)^{i}\sigma\,e^s
    \qquad \textup{ for every } i \ge 0 .
\end{align*}
All these points lie in the quadrilateral $A$, which is bounded, so the left hand side is bounded uniformly in $i$. Since $\frac{\lambda}{b} > 1$, this forces $\sigma = 0$, that is, $z \in z_- + \R\,e^u = FW^u_-$.
\end{proof}

\begin{lemma}
\label{lem:fall-into-DM}
Let $(a,b) \in P_{\mathrm{att}}$. Then every $w \in \mathcal M \setminus \{z_-\}$ has a forward iterate inside $\operatorname{int}(D_M)$.
\end{lemma}

\begin{proof}
In particular, $w \in T \subset A \cup C_2 \cup ... \cup C_M$. According to the dynamics of the renormalization model (see Section \ref{subsec:model-dynamics}), there are only two possibilities:
\begin{itemize}
    \item Either $f^{n}(w) \in C_2 \cup ... \cup C_M$ for some $n \ge 0$;
    \vspace*{0.1cm}
    \item Or $w\in \beta_\infty$, which implies $f^{n}(w) \in \beta_\infty$ for every $n \ge 0$.
\end{itemize}
This is because every point in $A$, whose entire forward orbit is contained in $A$, must lie on $\beta_\infty$.

However, the second case is also not possible. Indeed, for any point $y \in \beta_\infty \setminus \{z_-\}$, there exists $N>0$ such that $y \notin f^N(T)$. Since $\mathcal M\subset f^N(T)$, we conclude that $\mathcal M\setminus \{z_-\}$ is disjoint from $\beta_\infty$.

Therefore, we know that $f^{n}(w) \in C_2 \cup ... \cup C_M \subset D_M$ for some $n \ge 0$. Note that $T \cap (C_2 \cup ... \cup C_M)$ meets $\partial D_M$ only at the points $p$ and $f(p)$. If $f^{n}(w) \notin \{p, f(p)\}$ we are done. Otherwise $f^{n+2}(w) \in \{f^{2}(p), f^{3}(p)\}$, and both of these points lie on $\gamma_1$ with ordinates $\nu_1, \nu_2 \in (0,\nu)$, hence in $\operatorname{int}(D_M)$.
\end{proof}

\begin{proof}[Proof of Theorem \ref{thm:decomposition}]
We prove the decomposition $\mathcal{M} = \mathcal{X} \sqcup  \mathcal H$ in 4 steps.

\vspace*{0.1cm}
\textit{Step 1: $\mathcal H \subset \mathcal{M}$.} Since $W^u_0(z_-)$ is the edge of $T$ joining $z_-$ to $(u_\infty,0)$, we have that $W^u_0(z_-) \subset T$. Next, observe that $ \mathcal H =\bigcup_{k\ge0} f^k(W^u_0(z_-))$.  Since $T$ is forward-invariant, this implies that $\mathcal H \subset T$. Since $\mathcal H$ is forward-invariant, we conclude that $\mathcal H \subset \mathcal M$.

\vspace*{0.1cm}
\textit{Step 2: $\mathcal{X} \cap \mathcal H = \varnothing$.} If $z \in \mathcal{X} \cap \mathcal H$,
then $f^{-n}(z) \in \mathcal{X}$ for every $n\geq 0$ and $f^{-n}(z) \rightarrow z_-$ as $n\rightarrow \infty$. Since $\mathcal{X}$ is compact
this gives $z_- \in \mathcal{X} \subset D_M$, contradicting $z_- \notin D_M$.

\vspace*{0.1cm}
\textit{Step 3: $\mathcal{X} \subset \mathcal{M}$.} Let $z \in \mathcal{X}$. In particular, the whole orbit of $z$ lies in $D_M$. Since $D_M$ is compact and disjoint from the lower branch of $W^s(z_-)$, the first two alternatives in Theorem \ref{thm:original_dicothomy} are excluded. Suppose by contradiction that $z \notin T$. Thus, there exists a smallest integer $N> 0$ such that $f^N(z) \in T$. Consequently, if we define $I(n) := N+n$, we know that $f^{I(n)}(f^{-n}(z))$ is the first forward iterate of the point $f^{-n}(z)$ which lies inside the trapping region $T$.

Let $x \in \SX$ be the limit of a subsequence $f^{-n_k}(z) \in \SX$. By Theorem \ref{thm:original_dicothomy} and the forward invariance of $T$ one has $f^m(x) \in T$ for every sufficiently large $m$, and we claim that $f^m(x) \notin \textup{int}(T)$ for every $m>0$. Indeed, $f^m(x) \in \textup{int}(T)$ would give $f^m(f^{-n_k}(z)) \in T$ for all sufficiently large $k \gg 0$, that is, $I(n_k) \le m$, which is impossible since $I(n)\to \infty$ as $n\to \infty$. Therefore, $f^m(x) \in \partial T$ for every sufficiently large $m$. Among the three edges of $T$, the only that allows this is the stable edge in $\ell_{\textup{left}}$. In particular, $f^n(x)$ must lie on $\beta_\infty\subset \ell_{\textup{left}}$ for large $n\gg0$. However, $f^n(x)$ lies in $D_M$, which is at positive distance of $\beta_\infty$. This is a contradiction, which proves $\mathcal X \subset T$. Since $\mathcal X$ is $f$-invariant, we conclude that $\mathcal{X} \subset \mathcal{M}$.

\vspace*{0.1cm}
\textit{Step 4: $\mathcal{M} \setminus W^u(z_-) \subset \mathcal{X}$.} Let $z \in \mathcal{M}$ with $z \notin W^u(z_-)$. By invariance of the unstable manifold, the orbit of $z$ is disjoint from $W^u(z_-)$. In fact, the orbit of $z$ lies in $T$, hence in $A \cup C_2 \cup ... \cup C_M$. To prove Step 4, it suffices to show that each point in the orbit of $z$ lies in $D_M$. Let us fix an iterate $w = f^{k}(z)$.

If $w \in C_2 \cup ... \cup C_M$, then $w \in D_M$. Moreover, Lemma \ref{lem:fall-into-DM} implies that $w \notin \beta_\infty$.

Hence we may assume that $w \in A_m$ for some $m \ge 1$, and it suffices to prove that $m \le M-1$. Suppose, by contradiction, that $m \ge M$. Since $f^{-1}(w) \in \mathcal M \subset T$, we have four possibilities:
\begin{itemize}
    \item If $f^{-1}(w) \in A_1$, then $w \in f(A_1) \subset \hat{C} \subset \{x > 0\}$, which is
          disjoint from $A_m$. \lightning

          \vspace*{0.1cm}
    \item If $f^{-1}(w) \in \beta_\infty$, then $w \in f(\beta_\infty) \subset \beta_\infty$ by
          Lemma \ref{lem:model-transitions}, which is disjoint from $A_m$. \lightning

          \vspace*{0.1cm}
    \item If $f^{-1}(w) \in C_n$ with $2 \le n \le M$, then $w \in f(C_n) \subset A_{n-1}$ by Lemma
          \ref{lem:model-transitions}. Since the pieces $A_j$ are pairwise disjoint, this forces
          $n = m+1 \ge M+1$, contradicting $n \le M$. \lightning

          \vspace*{0.1cm}
    \item If $f^{-1}(w) \in A_i$ with $i \ge 2$, then $w \in f(A_i) \subset A_{i-1}$ by Lemma
          \ref{lem:model-transitions}. This implies 
          $i = m+1$.
\end{itemize}
Only the last case survives, that is, $f^{-1}(w) \in A_{m+1}$. Iterating the same argument, $f^{-i}(w) \in A_{m+i}$ for every $i \ge 0$, and Lemma \ref{lem:climbing} gives $w \in FW^u_-$. Since $w \in T$, we get $w \in FW^u_- \cap T = W^u_0(z_-) \cap T \subset \mathcal H$, contradicting the fact that the orbit of $z$ is disjoint from $\mathcal H$. Therefore $m \le M-1$ and $w \in D_M$.

\vspace*{0.1cm}
Putting together Steps 1, 2, 3 and 4, we conclude the proof of the decomposition $\mathcal M = \mathcal X \cup \mathcal H$.

\vspace*{0.1cm}
We now prove the two remaining assertions.

\vspace*{0.05cm}
\textit{Item (1).} Since the forward orbit of $v$ is bounded, alternative (1) of Theorem~\ref{thm:original_dicothomy} is excluded, so $\omega(v) \subset T$. The set $\omega(v)$ is nonempty and $f$-invariant, hence $\omega(v) = f^{n}(\omega(v)) \subset f^{n}(T)$ for every $n \ge 0$, that is, $\omega(v) \subset \mathcal M$.

Assume now that $v \notin W^s(z_-)$. Then $\omega(v) \ne \{z_-\}$, so we may choose $w \in \omega(v) \setminus \{z_-\}$, and by Lemma \ref{lem:fall-into-DM} there is $N \ge 0$ with $f^{N}(w) \in \operatorname{int}(D_M)$. By continuity there is a neighborhood $U$ of $w$ with $f^{N}(U) \subset D_M$, and since $w \in \omega(v)$ there is $n \ge 0$ with $f^{n}(v) \in U$. Hence $f^{n+N}(v) \in D_M$, and $D_M$ being forward invariant, $f^{k}(v) \in D_M$ for every $k \ge n+N$. Therefore $\omega(v) \subset D_M$, and being $f$-invariant, $\omega(v) \subset \mathcal X$.

\vspace*{0.05cm}
\textit{Item (2).} Let $K$ be a bounded $f$-invariant set. Every $x \in K$ has its full orbit in $K$, hence a bounded forward orbit, so $\omega(x) \subset T$ by item (1). Since $K$ is invariant, $K = f^{n}(K) \subset f^{n}(T)$ for every $n \ge 0$ once $K \subset T$; and $K \subset T$ follows from $\overline{K}$ being a compact invariant set, hence $\overline{K} \subset T$ by the argument of Step 3 applied to $\overline{K}$ in place of $\mathcal X$. Therefore $K \subset \mathcal M$.

Assume moreover that $z_- \notin \overline{K}$ and suppose that $K \cap \mathcal H \ne \varnothing$. As in item (1), $K$ then contains a point $y \in W^u_0(z_-)$, whose backward orbit converges to $z_-$; since $K$ is invariant, this backward orbit lies in $K$, whence $z_- \in \overline{K}$, a contradiction. Therefore $K \cap \mathcal H = \varnothing$ and, by the decomposition of the maximal attractor, we conclude that $K \subset \mathcal X$.
\end{proof}

We now show that the spinning attractor is an attractor in the sense of Conley.

\begin{definition}\label{def:conley}
Following Conley \cite{Conley78}, a compact $f$-invariant set $A$ is an \emph{attractor} if it has a neighborhood $N$ such that $\omega(N)=A$, where $\omega(N)=\bigcap_{n\ge0}\overline{\bigcup_{k\ge n}f^k(N)}$.
\end{definition}

\begin{prop}\label{prop:conley}
Let $(a,b)\in P_{\mathrm{att}}$. Then $\mathcal X\subset\operatorname{int}(D_M)$ and $\omega(D_M)=\mathcal X$. In particular, $\mathcal X$ is an attractor in the sense of Definition~\ref{def:conley}.
\end{prop}

\begin{proof}
Since $f$ is a homeomorphism and $f(D_M)\subset D_M$, the set $\operatorname{int}(D_M)$ is forward invariant. By Theorem~\ref{thm:decomposition} and Lemma~\ref{lem:fall-into-DM}, every point of $\mathcal X$ has a forward iterate in $\operatorname{int}(D_M)$. Hence, by compactness, $f^m(\mathcal X)\subset\operatorname{int}(D_M)$ for some $m\ge0$, and $\mathcal X=f^m(\mathcal X)$. Therefore $D_M$ is a neighborhood of $\mathcal X$. Finally, the sets $f^k(D_M)$ are compact and decreasing, so $\omega(D_M)=\bigcap_{n\ge0}f^n(D_M)=\mathcal X$.
\end{proof}

\begin{remark}\label{rmk:GS21}
The linear map $(x,y)\mapsto\frac{1}{a-b-1}(x,-by)$ conjugates $f_{a,b}$ to
the border-collision normal form $(x,y)\mapsto(\tau x+y+1,-\delta x)$ studied
by Glendinning and Simpson \cite{GS21}, with $\tau=a$ on $\{x\le0\}$,
$\tau=-a$ on $\{x\ge0\}$ and $\delta=b$. Their fixed points $Y$ and $X$
correspond to $z_-$ and $z_+$, and the function denoted by $\phi$ in
\cite{GS21}, which should not be confused with the polynomial $\phi$ of
Section~\ref{sec:C2}, becomes
\[
  -\bigl(\lambda^3-2\lambda^2+3b\lambda-2b\bigr)
  \;=\;\lambda\Bigl((1-b)-(\lambda-1)\Bigl(\lambda-1+\frac{2b}{\lambda}\Bigr)\Bigr).
\]
Hence $P_{\mathrm{att}}$ is the set of parameters in $P_{\mathrm{het}}$ at which this function is positive. Their region is larger for $b>\frac12$, since they do not need the condition $a>2b+\frac12$. Their forward invariant triangle $\Omega$ corresponds to the part of $T$ lying on the right of the line through $f(u_\infty,0)$ parallel to $\ell_{\textup{left}}$.

Note that $\mathcal{X}=\bigcap_{n\ge0}f^n(\Omega)$. Indeed, write $z=z_-+u\,e^u_-+s\,e^s_-$, and let $u_\Omega$ be the $u$-coordinate of $f(u_\infty,0)$. Then $\Omega=T\cap\{u\ge u_\Omega\}$, and $u_\Omega>0$ by the strict inequality defining $P_{\mathrm{att}}$. The vertices $f(u_\infty,0)$ and $(u_\infty,0)$ of $f(T\cap\{x\ge0\})$ found in the proof of Lemma~\ref{lem:T-invariance} satisfy $u\ge u_\Omega$, and so does its third vertex $(a-b-1-bk,0)$, because $bk<(a+\mu)u_\infty$. Hence $f(T\cap\{x\ge0\})\subset\Omega$. Since moreover $\Lambda_-$ multiplies $u$ by $\lambda$, we get $f(\Omega)\subset\Omega$. Now let $z\in\mathcal{M}\setminus\Omega$. Since $f^{-1}(z)\in\mathcal{M}\subset T$ and $z\notin f(T\cap\{x\ge0\})$, we have $f^{-1}(z)\in T\cap\{x<0\}$ and $u(f^{-1}(z))=u(z)/\lambda$, so that $f^{-1}(z)\in\mathcal{M}\setminus\Omega$. By induction, $s(f^{-n}(z))=(\lambda/b)^n s(z)$ for every $n\ge0$. As $T$ is bounded, $s(z)=0$, that is, $z\in FW^u_-\cap T\subset\mathcal{H}$. Therefore $\mathcal{X}\subset\Omega$ by Theorem~\ref{thm:decomposition}, and since $\mathcal{X}$ is invariant, $\mathcal{X}\subset\bigcap_{n\ge0}f^n(\Omega)$. Conversely, $\bigcap_{n\ge0}f^n(\Omega)$ is a compact invariant set that does not contain $z_-$, so it is contained in $\mathcal{X}$ by item (2) of Theorem~\ref{thm:decomposition}.

In consequence, the invariant expanding cone of \cite{GS21}, which goes back to Misiurewicz \cite{Mis80}, shows that every point of $\mathcal{X}$ whose forward orbit avoids $\{x=0\}$ has a positive Lyapunov exponent in the direction $(1,0)$, whenever this exponent exists. Their description of an attractor as the closure of $W^u(z_+)$ requires moreover $\lambda>\sqrt2$, which fails on $P_{2,\mathrm{re}}$ by Theorem~\ref{thm:C2-renormalizable}.
\end{remark}

\section{The dynamics on \texorpdfstring{$C_2 \cup C_3$}{C2 and C3}: period-doubling renormalizable maps and \texorpdfstring{$3$}{3}-trapping condition}\label{sec:C2}\label{sec:C3}

Throughout this section we assume that $(a,b)\in P_{\mathrm{het}}$, so that each of the objects constructed in Section~\ref{subsec:renormalization-model} exist: the quadrilaterals $A$ and $\hat C$, the stable segments $\beta_n$ and $\gamma_n$, the partition $\{C_n\}_{n\geq2}$ of $C$, and the trapezoids $B_n=f^{n-1}(C_n)$ and $U_n=f(B_n)=f^n(C_n)$.

\subsection{Period-doubling renormalizable maps}\label{sec:c2_criteria}\label{sec:C2-param}

By Section~\ref{subsec:renormalization-model}, the renormalization model is the first return map to $C$, and that $C_n$ is precisely the set of points of $C$ whose first return time is $n$. The first piece of the partition $C_2$ carries the fastest returning orbits. If $U_2\subset C_2$, then every point of $C_2$ is trapped in $C_2\cup B_2$. This is the two-piece cycle responsible for period doubling, and it is also part of the mechanism behind the value $\tfrac12$ of the prime end rotation number found in Section~\ref{sec:att_c2}.

\begin{definition}
\textbf{(Period-doubling renormalizable maps)} The Lozi map $f_{a,b}$ is period-doubling renormalizable if $C_2$ is forward-invariant under $f^2$, that is, $f^2(C_2) = U_2\subset C_2$.
\end{definition}

Recall from Section~\ref{subsec:renormalization-model} that $r_m=\gamma_m(0)$ for $1\leq m\leq\infty$, that $(u^L_2,0)$ and $(u^R_2,0)$ are the endpoints of the leg of $U_2$ contained in $\{y=0\}$, and that these numbers obey $r_1<u^L_2<u^R_2< u_\infty$. With this notation, we note that $f_{a,b}$ is period-doubling renormalizable if and only if $u^R_2<r_2$.

It is convenient to parameterize the Lozi family by $(\la,b)$ rather than by $(a,b)$. Consider the set
\begin{align*}
    P_{\textup{het}}^\la=\left\{(\la,b)\ \mid\ \la>\max\{1,2b\},\ 0\leq b\leq1\right\}.
\end{align*}
According to the proof of Lemma~\ref{lem:khet},  $(\la,b)\mapsto\left(\la+\tfrac b\la,\,b\right)$ is a bijection from $P_{\textup{het}}^\la\cap\{b>0\}$ onto $P_{\mathrm{het}}$. We shall abuse notation and write $f_{\la,b}$ for the map $f_{a,b}$ with $a=\la+\tfrac b\la$. 

By direct computation, we observe that for every $(\la,b)\in P_{\textup{het}}^\la$ the following equalities hold
\begin{align*}
    u^R_2=\frac{(\la-1)\left(\la^4+(1-2b)\la^3+(2b^2-b)\la^2+b\la-b^2\right)}
    {\la(\la+1)(\la^2+b)}
\end{align*}
and
\begin{align*}
    r_2=\frac{(\la-1)(\la-b)\left(\la^3+2\la^2+2b\la+2b\right)}
    {(\la+1)\left(\la^4+4b\la^2+2b^2\right)}.
\end{align*}
Consequently,
\begin{align*}
    u^R_2-r_2=\frac{(\la-1)\,\phi(\la,b)}
    {\la(\la+1)(\la^2+b)\left(\la^4+4b\la^2+2b^2\right)},
\end{align*}
where $\phi$ is the polynomial
\begin{align*}
    \phi(\la,b)=\la^8&-2b\la^7-(2-4b-2b^2)\la^6+(4b-8b^2)\la^5-(4b-8b^3)\la^4\\
    &+(8b^2-4b^3)\la^3-(2b^2+4b^3-4b^4)\la^2+4b^3\la-2b^4.
\end{align*}

Since $\la>1$ and $0\leq b\leq1$, both $\la-1$ and $\la(\la+1)(\la^2+b)(\la^4+4b\la^2+2b^2)$ are positive on $P_{\textup{het}}^\la$. Therefore, for  $(\la,b) \in P_{\textup{het}}^\la$, the map $f_{\la,b}$ is period-doubling renormalizable if and only if $\phi(\la,b)<0$.

An explicit expression for the relevant root of the eighth-degree polynomial $\phi$ is not available. We shall instead describe the region $\{\phi<0\}$ by combining explicit estimates for $\phi$. These estimates are elementary but long, and they do not involve the dynamics, so we carry them out in Appendix~\ref{app:signs} (Section~\ref{sec:estimatephi}). They give the following theorem, which is the main result of this subsection.

Let $b_{2,\mathrm{re}}\approx0.374881\ldots$ be the only root in $(0,1)$ of the polynomial $2b^4+4b^3+2b-1$ (Lemma \ref{lem:f-lambda1}).

\begin{thm}\label{thm:C2-renormalizable}
 There exists a decreasing analytic bijection
$\la_{2,\mathrm{re}}\colon\left[0,b_{2,\mathrm{re}}\right)\longrightarrow\left(1,\sqrt2\right]$, whose graph   $\mathrm{graph}(\la_{2,\mathrm{re}}) = \{(\la_{2,\mathrm{re}}(b),b) \mid 0< b < b_{2,\mathrm{re}} \}$ is contained in $P_{\textup{het}}^\la$, such that the following holds
\begin{align*}
    f_{\la,b}\ \text{is period-doubling renormalizable}
    \iff  0< b < b_{2,\mathrm{re}} \quad \textup{and}\quad 1<\la<\la_{2,\mathrm{re}}(b).
\end{align*}
\end{thm}
We now transport the results of Theorem~\ref{thm:C2-renormalizable} back to the original coordinates via the bijection $\la\mapsto a=\la+\tfrac b\la$.

\begin{definition}
For $b\in\left[0,b_{2,\mathrm{re}}\right)$,
let $
    k_{2,\mathrm{re}}(b)=\la_{2,\mathrm{re}}(b)+\frac{b}{\la_{2,\mathrm{re}}(b)}
$, 
and define the set
\begin{align*}
    P_{2,\mathrm{re}}=\left\{(a,b)\in P_{\mathrm{hyp}} \mid b<b_{2,\mathrm{re}}
    \ \text{ and }\ a<k_{2,\mathrm{re}}(b)\right\}.
\end{align*}
\end{definition}

The function $k_{2,\mathrm{re}}$ is analytic on $\left[0,b_{2,\mathrm{re}}\right)$, and
\begin{align*}
    k_{2,\mathrm{re}}(0)=\sqrt2\qquad\text{and}\qquad
    k_{2,\mathrm{re}}(b)\to1+b_{2,\mathrm{re}}=1.374881\ldots\quad\text{as } b\to b_{2,\mathrm{re}}.
\end{align*}

\begin{cor}
    One has $P_{2,\mathrm{re}}= \{(a,b) \in P_\textup{het} \mid f_{a,b} \textup{ is period-doubling renormalizable}\}$.
\end{cor}
\begin{proof}
    Follows from Theorem~\ref{thm:C2-renormalizable} and the monotonicity of $a\mapsto\la(a,b)$.
\end{proof}

The next lemma shows that the attractors of Section~\ref{sec:lozi_att} are defined for every period-doubling renormalizable map.

\begin{lemma}\label{lem:P2re-att}
One has $P_{2,\mathrm{re}}\subset P_{\mathrm{att}}\subset P_{\mathrm{het}}$.
\end{lemma}

\begin{proof}
Let $(a,b)\in P_{2,\mathrm{re}}$ and let $\la=\la(a,b)$. By Theorem~\ref{thm:C2-renormalizable}, we get $(\lambda, b) \in P_\textup{het}^\la$. It remains to check the inequality defining $P_{\mathrm{att}}$. Since $\la\leq\sqrt2$ and $\la>1$, we obtain the crude bounds $\la-1\leq\sqrt2-1$ and
\begin{align*}
    \la-1+\frac{2b}{\la}\leq\left(\sqrt2-1\right)+2b\leq\left(\sqrt2-1\right)+\frac45 ,
\end{align*}
whence
\begin{align*}
    (\la-1)\left(\la-1+\frac{2b}{\la}\right)
    \leq\left(\sqrt2-1\right)\left(\sqrt2-\frac15\right)
    =\frac{11-6\sqrt2}{5}<\frac35\leq1-b ,
\end{align*}
the last inequality because $b<\tfrac25$ (again Theorem~\ref{thm:C2-renormalizable}). This is precisely the inequality defining $P_{\mathrm{att}}$, so $(a,b)\in P_{\mathrm{att}}$. The inclusion $P_{\mathrm{att}}\subset P_{\mathrm{het}}$ holds by definition.
\end{proof}

\subsection{Orbits trapped in \texorpdfstring{$C_2 \cup C_3$}{C2 and C3}}\label{sec:3trapped}

In this subsection, we study the parameters within $P_{\mathrm{het}}$ such that every orbit of $C$ eventually gets trapped inside $C_2 \cup C_3$ and the distinct behaviors that may occur in this case. As in Section~\ref{sec:c2_criteria}, we prove the results in $P_{\textup{het}}^\la$ and then change the coordinates back to $P_{\mathrm{het}}$. We will also consider $P_{\mathrm{att}}^\la$ as the set obtained from $P_{\mathrm{att}}$ by changing coordinates from $(a,b)$ to $(\la,b)$. Throughout this subsection, we consider $(\la,b) \in P^\la_{\mathrm{het}}$, unless otherwise stated.

\begin{remark}\label{rmk_trappingCn}
    Note that, when $u_\infty <r_n$, one has $U_m \subset C_2 \cup \dots \cup C_n$ for all $m \geq 2$, that is, the first return of  every point in $C$ lands in $C_2 \cup \dots \cup C_n$. Since $C_2 \cup \dots \cup C_n \subset C$, the same applies to every subsequent return. In other words, the orbit of every point in $C$ eventually gets trapped in $C_2 \cup \dots \cup C_n$.
\end{remark}

\begin{definition}
    Let $n\ge2$. We say that $f_{\la,b}$ satisfies the \emph{$n$-trapping condition} if $u_\infty < r_n$. We denote by $P_{3,\mathrm{trap}}^\la$ the set of parameters for which $f_{\la,b}$ satisfies the $3$-trapping condition.
\end{definition}

\begin{remark}
    By definition, $(\la,b) \in P_{3,\mathrm{trap}}^\la$ implies $u_\infty<r_3<r_\infty$. Hence, $P_{3,\mathrm{trap}}^\la \subset P_{\mathrm{att}}^\la \subset P_{\mathrm{het}}^\la$.
\end{remark}

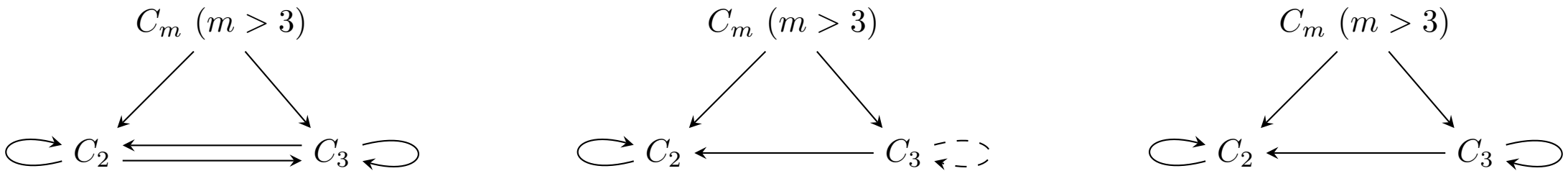
\begin{figure}[ht]
\centering
\begin{subfigure}[b]{.32\textwidth}\centering
\begin{tikzpicture}[scale=.85,>=stealth,every node/.style={transform shape},
                    every loop/.style={min distance=7mm,looseness=12}]
  \node (Cm) at (1.4,1.4) {$C_m\ (m>3)$};
  \node (C2) at (0,0) {$C_2$};  \node (C3) at (2.6,0) {$C_3$};
  \draw[->] (Cm) -- (C2);  \draw[->] (Cm) -- (C3);
  \draw[->,transform canvas={yshift=2pt}] (C3) -- (C2);
  \draw[->,transform canvas={yshift=-2pt}] (C2) -- (C3);
  \path (C2) edge[->,loop left] (C2);
  \path (C3) edge[->,loop right] (C3);
\end{tikzpicture}
\caption{$P^\la_{3,\mathrm{trap}}$}\label{fig:case_a}
\end{subfigure}\hfill
\begin{subfigure}[b]{.32\textwidth}\centering
\begin{tikzpicture}[scale=.85,>=stealth,every node/.style={transform shape},
                    every loop/.style={min distance=7mm,looseness=12}]
  \node (Cm) at (1.4,1.4) {$C_m\ (m>3)$};
  \node (C2) at (0,0) {$C_2$};  \node (C3) at (2.6,0) {$C_3$};
  \draw[->] (Cm) -- (C2);  \draw[->] (Cm) -- (C3);
  \draw[->] (C3) -- (C2);
  \path (C2) edge[->,loop left] (C2);
  \path (C3) edge[->,dashed,loop right] (C3);
\end{tikzpicture}
\caption{$P^\la_{3,\mathrm{trap}}\cap P^\la_{2,\mathrm{re}}$
with $C_{3\infty}=\varnothing$}\label{fig:case_b}
\end{subfigure}\hfill
\begin{subfigure}[b]{.32\textwidth}\centering
\begin{tikzpicture}[scale=.85,>=stealth,every node/.style={transform shape},
                    every loop/.style={min distance=7mm,looseness=12}]
  \node (Cm) at (1.4,1.4) {$C_m\ (m>3)$};
  \node (C2) at (0,0) {$C_2$};  \node (C3) at (2.6,0) {$C_3$};
  \draw[->] (Cm) -- (C2);  \draw[->] (Cm) -- (C3);
  \draw[->] (C3) -- (C2);
  \path (C2) edge[->,loop left] (C2);
  \path (C3) edge[->,loop right] (C3);
\end{tikzpicture}
\caption{$P^\la_{3,\mathrm{trap}}\cap P^\la_{2,\mathrm{re}}$
with $C_{3\infty}\neq\varnothing$}\label{fig:case_c}
\end{subfigure}
\caption{The first return dynamics. Each arrow is a possible destination of the first return to $C$ and the dashed arrow cannot be followed indefinitely by an orbit.}
\label{fig:diag_cases}
\end{figure}

By Remark \ref{rmk_trappingCn}, for $(\la,b) \in P_{3,\mathrm{trap}}^\la$ without further assumptions, the first return of every point of $C$ lands in $C_2 \cup C_3$, and all subsequent returns stay there. However, nothing prevents points from $C_2$ from going to $C_3$ and vice versa or to return infinitely many times to $C_2$ and $C_3$ and all the transitions of Figure~\ref{fig:case_a} are possible a priori. For $(\la,b) \in P_{3,\mathrm{trap}}^\la \cap P_{2,\mathrm{re}}^\la$, the points in $C_2$ remain trapped in $C_2$ forever. On the other hand, a point in $C_3$ may either escape to $C_2$ and stay trapped there, or return indefinitely to $C_3$. The latter case corresponds to $C_{3\infty} = \{z \in C_3 \mid f^{3m}(z) \in C_3 \text{ for all } m\geq1\}$ being a non-empty set, which is equivalent to the existence of a period-$3$ point in $C_3$. This equivalence follows from the fixed point theorem \cite[Theorem 1.1]{Boronski_fixedpoint}. See Figure~\ref{fig:case_b} when $C_{3\infty}=\varnothing$, so that every orbit of $C$ ends up in $C_2$, and Figure~\ref{fig:case_c} otherwise.

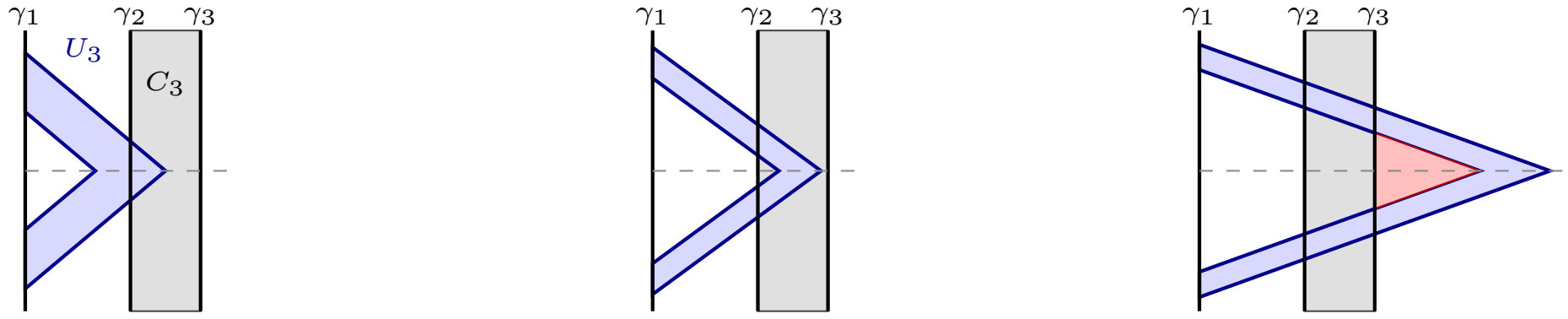
\begin{figure}[ht]
\centering
\tikzset{
  Ustyle/.style={fill=blue!15,draw=blue!55!black,thick},
  Cstyle/.style={fill=black!12,draw=black!70},
}
\newcommand{\casepic}[6]{%
\begin{tikzpicture}[scale=1.1]
  \def\gone{0.2} \def\rtwo{0.95} \def\rthree{1.45} \def\hh{1.0}
  \def\uL{#1} \def\uR{#2} \def\ci{#3}
  \pgfmathsetmacro{\co}{\ci*(\uR-\gone)/(\uL-\gone)}   
  \fill[Cstyle] (\rtwo,-\hh) rectangle (\rthree,\hh);
  \fill[Ustyle] (\gone,\co) -- (\uR,0) -- (\gone,-\co) -- (\gone,-\ci)
                -- (\uL,0) -- (\gone,\ci) -- cycle;
  \ifnum#5=1
    \pgfmathsetmacro{\hy}{\ci*(\uL-\rthree)/(\uL-\gone)}
    \fill[red!25,draw=red!70!black] (\rthree,\hy) -- (\uL,0) -- (\rthree,-\hy) -- cycle;
  \fi
  \draw[thick] (\gone,-\hh) -- (\gone,\hh) node[above,inner sep=1pt] {\tiny$\gamma_1$};
  \draw[thick] (\rtwo,-\hh) -- (\rtwo,\hh) node[above,inner sep=1pt] {\tiny$\gamma_2$};
  \draw[thick] (\rthree,-\hh) -- (\rthree,\hh) node[above,inner sep=1pt] {\tiny$\gamma_3$};
  \draw[dashed,black!45] (\gone,0) -- (#4,0);
  \ifnum#6=1
    \node[font=\tiny] at (1.2,0.62) {$C_3$};
    \node[font=\tiny,blue!55!black] at (0.62,0.86) {$U_3$};
  \fi
  \path (#4,0);
\end{tikzpicture}}

\begin{subfigure}{0.31\textwidth}\centering
\casepic{0.70}{1.20}{0.42}{1.7}{0}{1}
\caption{\small$u_3^L<r_2<u_3^R<r_3$}
\end{subfigure}
\begin{subfigure}{0.31\textwidth}\centering
\casepic{1.10}{1.40}{0.66}{1.7}{0}{0}
\caption{\small$r_2<u_3^L<u_3^R<r_3$}
\end{subfigure}
\begin{subfigure}{0.31\textwidth}\centering
\casepic{2.20}{2.70}{0.72}{2.85}{1}{0}
\caption{\small$r_3<u_3^L$}
\end{subfigure}
\caption{The possible positions of the $V$-shaped strip $U_3$ with respect to $C_3$, when
$U_3 \cap C_3 \neq \varnothing$. In (a) and (b) the union $\ov{U_3} \cup \ov{C_3}$ is acyclic;
in (c) both branches of the strip cross $\ga_3$ and enclose a hole (in red).}
\label{fig:acyclic}
\end{figure}

\begin{prop}
    Let $(\la,b) \in P_{3,\mathrm{trap}}^\la$. Then $C_{3\infty} \neq \varnothing$ if and only if $C_3$ contains a period-$3$ point.
\end{prop}
\begin{proof}
    One implication is immediate, a period-$3$ point of $C_3$ belongs to $C_{3\infty}$. Conversely,
    let $h=f^{-3}$ and let $z \in C_{3\infty}$. Then $h^{-i}(z) \in C_3$ for every $i \in \N$. Since   $f$ is an orientation-preserving homeomorphism, so is $h$. Moreover, $h^{-1}(\ov{C_3}) \cup \ov{C_3} = \ov{U_3} \cup \ov{C_3}$ is an acyclic continuum. Indeed, $C_{3\infty} \neq \varnothing$ implies $U_3 \cap C_3 \neq \varnothing$, and only the three configurations of Figure~\ref{fig:acyclic} may occur. Only in case (c) the union would not be acyclic, but (c) requires $r_3 < u_3^L$, which is impossible because $u_3^L \leq u_3^R \le u_\infty < r_3$ for $(\la,b) \in P_{3,\mathrm{trap}}^\la$. Therefore, by \cite[Theorem 1.1]{Boronski_fixedpoint}, there exists $z\in \ov{C_3}$ such that $h(z)=z$, that is, $f^3(z)=z$.

    Since $\ov{C_3} \setminus C_3 \subset W^s(z_+)$, it cannot contain a periodic point, and thus $z \in C_3$. Lastly, since the only fixed points of $f$ are $z_-$ and $z_+$, and neither belongs to $C_3$, we conclude that $z$ is not a fixed point for $f$, and therefore, $z$ must be a period-$3$ point for $f$.
\end{proof}

The rest of this subsection is devoted to determining the parameters that satisfy the $3$-trapping condition. The bifurcation curve $\kappa_{3,\mathrm{bif}}$ along which period-$3$ orbits are created is identified in Section~\ref{sec:bif}.

 By direct computations, one has
$$
r_3=-\dfrac{(b-\la)(\la-1)(2b^2\la+2b^2+2b\la^3+4b\la^2+2b\la+\la^5+2\la^4+2\la^3)}{(\la+1)(2b^3+6b^2\la^2+4b\la^4+\la^6)}.
$$
Recalling that $u_\infty = \la -1$, using the expression for $r_3$ above, we obtain 
\begin{equation*}
r_3 - u_\infty = r_3-(\la-1)=
-\dfrac{(b+\la^2)(\la-1)\psi(\lambda,b)}{(\la+1)(2b^3+6b^2\la^2+4b\la^4+\la^6)},
\end{equation*}
where 
$\psi(\la,b)=4b^2\la+4b^2+4b\la^3+4b\la^2+\la^5-2\la^3-2\la^2$.

Note that the sign of $\psi$ provides a sufficient condition for the orbits to end up trapped in $C_2 \cup C_3$. More precisely, one has
\begin{equation}\label{eq_r3_uinf}
    r_3 - u_\infty >0 \iff \psi(\lambda,b)<0.
\end{equation}
Let $b_{3,\mathrm{trap}}=\frac{\sqrt{10}-2}{4}$ be the unique root in $(0,1)$ of $\psi(1,b)=8b^{2}+8b-3$ and let $\la_3$ be the unique real root of $\la^3-2\la-2$. Our goal is to prove the following theorem.

\begin{thm}\label{thm_3trapcurve}
        There exists a decreasing analytic bijection $\la_{3,\mathrm{trap}} \colon \left[0,b_{3,\mathrm{trap}}\right) \to\left(1,\la_3\right]$, whose graph $\mathrm{graph}(\la_{3,\mathrm{trap}}) = \{ (\la_{3,\mathrm{trap}}(b),b) \mid 0 < b < b_{3,\mathrm{trap}} \}$ is contained in $P_{\textup{het}}^\la$, such that the following holds
    \begin{align*}
    f_{\la,b}\ \text{satisfies the $3$-trapping condition}
    \iff  0< b < b_{3,\mathrm{trap}} \quad \textup{and}\quad 1<\la<\la_{3,\mathrm{trap}}(b).
\end{align*}
\end{thm}

The proof of Theorem~\ref{thm_3trapcurve} follows the same scheme as the proof of Theorem~\ref{thm:C2-renormalizable}: we study the sign of $\psi$ on distinguished subsets of $P_{\textup{het}}^\la$, and the monotonicity of $\psi$ and $\la^{-2}\psi$. It is given in Appendix~\ref{app:signs} (Section~\ref{sec:estimatepsi}).

As in Section~\ref{sec:c2_criteria}, we transport the results of Theorem~\ref{thm_3trapcurve} back to the original coordinates via the bijection $\la\mapsto a=\la+ \tfrac b\la$.

\begin{definition}\label{def_P3trap}
For $b\in\left[0,b_{3,\mathrm{trap}}\right)$, let $k_{3,\mathrm{trap}}(b)=\la_{3,\mathrm{trap}}(b)+\frac{b}{\la_{3,\mathrm{trap}}(b)}$, and define the set
$$P_{3,\mathrm{trap}}=\left\{(a,b)\in P_{\mathrm{het}}\ \mid b<b_{3,\mathrm{trap}}  \text{ and } a<k_{3,\mathrm{trap}}(b)\right\}.$$
\end{definition}

\begin{cor}\label{cor:P3trap-char}
One has $P_{3,\mathrm{trap}}=\{(a,b)\in P_{\mathrm{het}}\mid f_{a,b}$ satisfies the $3$-trapping condition$\}$.
\end{cor}
\begin{proof}
Follows from Theorem~\ref{thm_3trapcurve} and the monotonicity of $a\mapsto\lambda(a,b)$.
\end{proof}

\subsection{The border collision bifurcation of period 3 orbits}\label{sec:bif}
This subsection studies the creation of period-$3$ orbits. As we will prove, it takes place along the curve $\ka_{3,\mathrm{bif}}= \{(a,b) \mid a=k_{3,\mathrm{bif}}(b)\}$, where 
$$k_{3,\operatorname{bif}}(b) = \frac{(1-b)+ \sqrt{(1-b)^2+4(1-b+b^2)}}{2}.$$
Unlike the previous subsections, the computations here are made in the original coordinates $(a,b)$. We begin by describing the structure of the period-$3$ points of $f$.

\begin{lemma}\label{lemma_signs_period3}
Let $(a,b)\in P_{\mathrm{hyp}}$. If $O$ is a period-3 orbit of $f$, then there exist $p_1>0, p_2<0,$ and $ p_3\in\mathbb{R}$ such that
\[O=\{(p_1,p_3),(p_2,p_1),(p_3,p_2)\}.\]
\end{lemma}

\begin{proof}
Let $O=\{(x_1,y_1), (x_2,y_2), (x_3,y_3)\}$ be a period-3 orbit. By the definition of $f_{a,b}$ we have 
\[y_{2}=x_1,  y_3=x_2, \text{ and } y_1 = x_3.\]
Hence, setting $p_1=x_1$, $p_2=x_2$, $p_3=x_3$, we obtain
\[(x_1,y_1)=(p_1,p_3),\qquad (x_2,y_2)=(p_2,p_1),\qquad (x_3,y_3)=(p_3,p_2).\]

It remains to prove that the sequence $\{p_1,p_2,p_3\}$ must contain both positive and negative values. Suppose that all three have the same sign. Then throughout the orbit $O$ we have $f =\Lambda_+$ or $f=\La_-$, which are affine hyperbolic transformations, and therefore, they cannot have periodic points aside from the fixed one, which is a contradiction.

Therefore, since the signs of all the $p_i$'s cannot be the same, up to relabeling them, we may assume that $p_1>0$ and $p_2<0$, with $p_3\in\R$.\end{proof}

Now that the structure of a period-3 orbit is known, we can determine when such an orbit exists.

\begin{thm}\label{thm_trichotomy}
Let $(a,b)\in P_{\mathrm{hyp}}$. Then
\begin{enumerate}
  \item $f_{a,b}$ has no period-$3$ orbit if and only if $a<k_{3,\mathrm{bif}}(b)$;
  \item $f_{a,b}$ has exactly one period-$3$ orbit if and only if $a=k_{3,\mathrm{bif}}(b)$;
  \item $f_{a,b}$ has exactly two period-$3$ orbits if and only if $a>k_{3,\mathrm{bif}}(b)$.
\end{enumerate}
Moreover, if $(a,b)\in P_{\mathrm{att}} \cap \ka_{3,\mathrm{bif}}$, then exactly one point of the unique period-$3$ orbit lies in $C_3$.
\end{thm}

\begin{proof}
Let $O_3$ be a period-3 orbit of $f_{a,b}$. By Lemma \ref{lemma_signs_period3} there exist $p_1>0$, $p_2 <0$, and $p_3 \in \R$ such that
\[O_3=\{(p_1,p_3),(p_2,p_1),(p_3,p_2)\}.\]

We need to consider the case where $p_3 \geq0$ and $p_3<0$.

\noindent\textbf{Case 1 ($p_3\geq0$):}
It follows from the definition of $f_{a,b}$ that
\begin{align}
p_1&=-ap_3-bp_2+(a-b-1), \label{case1_eq1}\\
p_2&=-ap_1-bp_3+(a-b-1),\label{case1_eq2}\\
p_3&=ap_2-bp_1+(a-b-1). \label{case1_eq3}
\end{align}
From \eqref{case1_eq1}--\eqref{case1_eq3} we obtain
\begin{align*}
    p_1 &=\frac{(a-b-1)(a^2-ab+a-b^2+b-1)}{a^3+ab-b^3-1},\\
p_2&=-\frac{(a-b-1)(a^2-ab-a+b^2-b+1)}{a^3+ab-b^3-1}, \\
p_3&=\frac{(a-b-1)(a^2+ab-a-b^2+b-1)}{a^3+ab-b^3-1}.
\end{align*}

We observe that, for every $(a,b) \in P_{\mathrm{hyp}}$ we have $$\frac{a-b-1}{a^3+ab-b^3-1}>0.$$
Therefore, one has $p_1>0$, $p_2<0$, and $p_3\geq0$ if and only if
\begin{equation}\label{eq1_condition_case1}
    a^2-(1-b)a-(1-b+b^2)\geq 0.
\end{equation}
Additionally, $p_3 = 0$ if and only if
\begin{equation}\label{eq2_condition_case1}
    a^2-(1-b)a-(1-b+b^2)= 0.
\end{equation}

\noindent\textbf{Case 2 ($p_3<0$):}
From the definition of $f_{a,b}$ one has
\begin{align*}
p_1=ap_3-bp_2+(a-b-1), \qquad
p_2=-ap_1-bp_3+(a-b-1),\qquad
p_3=ap_2-bp_1+(a-b-1). 
\end{align*}
From this, we obtain
\begin{align*}
p_1&=\frac{(a-b-1)(a^2+ab+a+b^2-b+1)}{a^3+ab+b^3+1},\\
p_2&=-\frac{(a-b-1)(a^2-ab+a-b^2+b-1)}{a^3+ab+b^3+1},\\
p_3&=-\frac{(a-b-1)(a^2+ab-a-b^2+b-1)}{a^3+ab+b^3+1}.
\end{align*}

We observe that for $(a,b) \in P_{\mathrm{hyp}}$ one has $p_1>0$, $p_2<0$, and $p_3<0$ if and only if 
\begin{equation}\label{eq_condition_case2}
    a^2-(1-b)a-(1-b+b^2) > 0.
\end{equation}

Hence, the boundary to satisfy \eqref{eq1_condition_case1} or \eqref{eq_condition_case2} is
\[a=\frac{(1-b)\pm\sqrt{(1-b)^2+4(1-b+b^2)}}{2}.\] In our case, since we assume $a>0$ the only relevant bifurcation parameter for us is
\[k_{3,\operatorname{bif}}(b) =a=\frac{(1-b)+\sqrt{(1-b)^2+4(1-b+b^2)}}{2}.\]

Moreover, for $(a,b) \in P_{\operatorname{hyp}}$ one has
\begin{enumerate}[(i)]
    \item $a < k_{3,\operatorname{bif}}(b) \iff a^2-(1-b)a-(1-b+b^2)< 0;$

    \item $a \geq k_{3,\operatorname{bif}}(b) \iff a^2-(1-b)a-(1-b+b^2) \geq0.$
\end{enumerate}

Therefore, it follows from \eqref{eq1_condition_case1} and \eqref{eq_condition_case2} that $f_{a,b}$ has a period-3 orbit if and only if $a \geq k_{3,\operatorname{bif}}(b)$. Additionally, every period-3 orbit of $f_{a,b}$ falls into one of the two cases above, and each case produces at most one orbit. For $a> k_{3,\mathrm{bif}}(b)$ each case yields a period-3 orbit, and the two are distinct because $p_3>0$ in Case 1 and $p_3<0$ in Case 2, while for $a= k_{3,\mathrm{bif}}(b)$ only Case 1 is possible. 

It remains to prove that for $(a,b)\in P_{\mathrm{att}} \cap \ka_{3,\mathrm{bif}}$ exactly one point of the unique period-$3$ orbit $O_3$ lies in $C_3$. Since $O_3=\om(O_3)$ is bounded, by Theorem \ref{thm:original_dicothomy} it is contained in $T \subset A \cup \hat{C}$. Because $O_3$ is periodic, we have $O_3 \subset A \cup \hat{C} \setminus (\beta_\infty \cup \gamma_\infty)$, since $\beta_\infty \cup \gamma_\infty \subset W^s(z_-)$. Hence, by the dynamics of the renormalization model, $O_3$ must therefore intersect $C$. Since $O_3$ has period $3$, it must actually intersect $C_3$ which is the only $C_n$ that returns to $C$ after 3 iterates. Finally, $p_3 = 0$ and $C_3 \subset \{x>0\}$ leave $(p_1,p_3)$ as the only candidate for $O_3 \cap C_3$. 

Let $\kappa_B:= B_3 \cap \{x=0\}$ and $\kappa_C:= f^{-2}(\kappa_B)$. Since $(p_1,p_3)\in C_3$ is a period-$3$ point, we have $f^{-1}(p_1,p_3)=f^{2}(p_1,p_3)\in f^{2}(C_3)=B_3$. Additionally, using $\pi_2\circ f=\pi_1$, we obtain $$p_3 = 0 \iff \pi_1\circ f^{-1}(p_1,p_3)=0 \iff f^{-1}(p_1,p_3)\in \kappa_B \iff f^{-3}(p_1,p_3)=(p_1,p_3)\in \kappa_C.$$ 
Therefore, $(p_1,p_3)\in\kappa_C\cap\{y=0\}$. Since $\kappa_C$ is a regular vertical curve, this intersection is a single point, and $\{(p_1,p_3)\}=\kappa_C\cap\{y=0\}$.
\end{proof}

We conclude this section by relating the bifurcation curve $\ka_{3,\mathrm{bif}}$ to the regions $P_{2,\mathrm{re}}$ and $P_{3,\mathrm{trap}}$ of the previous subsections.

\begin{thm}\label{thm_b_quarter}
The bifurcation curve $\kappa_{3,\mathrm{bif}}$ intersects $P_{2,\mathrm{re}}\cap P_{3,\mathrm{trap}}$. 
More precisely, for every $b\in\left[\tfrac15,\tfrac14\right]$ we have $$\left(k_{3,\mathrm{bif}}(b),b\right) \in P_{2,\mathrm{re}}\cap P_{3,\mathrm{trap}}.$$
\end{thm}

The proof of Theorem~\ref{thm_b_quarter} relies on the monotonicity of $\phi$ and $\psi$ established in Appendix~\ref{app:signs}, and it is given in Section~\ref{sec:proof_b_quarter}.

\section{The prime end rotation number of the spinning attractor}\label{sec:att_c2}
In this section we compute the prime end rotation number of the spinning attractor $\mathcal X$ on $P_{\mathcal X,1/2}$ and on $P_{\mathcal X,1/3}$. In both cases we exhibit a periodic point of $\mathcal X$ that is accessible along an arc which is mapped into itself by an iterate of $f$, and we describe $\mathcal X$ near that point. On $P_{\mathcal X,1/2}$ it is the fixed point $z_+$ (Section~\ref{sec:struct_half}). On $P_{\mathcal X,1/3}$ it is the $3$-periodic point $z_3$ created at the border collision: its local stable and unstable manifolds are described in Section~\ref{sec:struct_third}, and the rotation number is computed in Section~\ref{sec:rot_third}. In Section~\ref{sec:discontinuity} we combine the two computations.

\subsection{Rotation number \texorpdfstring{$1/2$}{1/2}}\label{sec:struct_half}

In this subsection, we study the local structure of the spinning attractor $\mathcal X$ for parameters in the region 
\[
    P_{\mathcal{X},1/2} := P_{2,\mathrm{re}} \cap P_{3,\mathrm{trap}} \cap
    \bigl\{ (a,b) \mid a < k_{3,\mathrm{bif}}(b) \bigr\}.
\]
According to Lemma \ref{lem:P2re-att}, we have that $P_{2,\mathrm{re}} \subset P_{\mathrm{att}}$. Therefore, the maximal Lozi attractor $\mathcal{M}$ and the spinning attractor component $\mathcal{X} \subset \mathcal M$ are defined, and the results of Subsection~\ref{sec:lozi_att} apply. 

The three conditions defining $P_{\mathcal{X},1/2}$ are used as follows: $P_{3,\mathrm{trap}}$ confines the returns to $C_2 \cup C_3$; the inequality $a < k_{3,\mathrm{bif}}(b)$ guarantees that $C_3$ has no infinitely recurrent orbits, in particular, $f$ has no 3-periodic orbits; and $P_{2,\mathrm{re}}$ traps the remaining dynamics in a two-piece cycle between $B_2$ and $C_2$.

\begin{thm}\label{thm:local-structure-half}
If $(a,b) \in P_{\mathcal{X},1/2}$, then there exists an open neighborhood $\mathcal{U}\subset D_M$ of the segment $\gamma_1$, relative to the subset topology of $D_M$, where $\mathcal X$ coincides with $W^u_0(z_+)$, i.e., 
\[
    \mathcal{X} \cap \mathcal{U} = W^u_0(z_+) \cap \mathcal{U}.
\]
In particular, the prime end rotation number of the spinning attractor $\mathcal X$ is exactly \( \rho(\mathcal{X}) = \tfrac12 .\)
\end{thm}

In order to prove Theorem \ref{thm:local-structure-half}, we need the two auxiliary results below.

\begin{lemma}\label{lem:X-in-B2C2}
If $(a,b) \in P_{\mathcal X, 1/2}$, then $\mathcal{X} \subset \textup{int}(B_2 \cup C_2)$.
\end{lemma}

\begin{proof} 
Since $P_{\mathcal X, 1/2} \subset P_{2,\mathrm{re}}$, the region $B_2 \cup C_2$ is forward-invariant. Note that $f^2(U_2)$ and $f^3(U_2)$ are contained in $\mathrm{int}(B_2 \cup C_2)$. Consequently, $B_2 \cup C_2$ is eventually strictly forward-invariant, meaning that $f^4(B_2 \cup C_2) = f^3(U_2) \cup f^2(U_2) \subset \mathrm{int}(B_2 \cup C_2)$. 

Since $P_{\mathcal X, 1/2} \subset P_{3,\mathrm{trap}}$, we have $D_M \subseteq D_3$, and consequently, we have $$\mathcal X \subset C_2 \cup B_2 \cup C_3 \cup f(C_3) \cup B_3 \subset D_3.$$ Additionally, $a < k_{3,\mathrm{bif}}(b)$ implies that every point in $D_3$ has a forward iterate inside $B_2\cup C_2$ (see Figure~\ref{fig:case_b}), and eventually inside $\mathrm{int}(B_2 \cup C_2)$, as discussed above. This means that the sets 
$$\mathcal{U}_m := \{ z \in \mathcal{X} \mid f^m(z) \in \mathrm{int}(B_2 \cup C_2)  \}, \qquad \textup{ with }\  m\geq 0, $$
cover the set $\mathcal{X}$, and each of them is open in $\mathcal{X}$ because $f^m(\mathcal{X}) \subset D_3$ and $\mathrm{int}(B_2 \cup C_2)$ is open in $D_3$. Since $\mathcal{X}$ is compact, finitely many of them suffice; let $N$ be the largest of the corresponding indices. By forward invariance we obtain $f^N(w) \in B_2 \cup C_2$ for every $w \in \mathcal{X}$. In other words, $\mathcal{X} = f^N(\mathcal{X}) \subset B_2 \cup C_2$. Using the strictly forward invariance of $B_2\cup C_2$, we conclude that $\mathcal X\subset \mathrm{int}(B_2 \cup C_2).$
\end{proof}

The next lemma shows that a compact invariant set contained in $\textup{int}(B_2\cup C_2)$ is, near $\gamma_1$, contained in the unstable manifold of $z_+$.

\begin{lemma}
    \label{lem:local-upper-bound}
Let $(a,b) \in P_{\textup{het}}$. If $K \subset \textup{int}(B_2 \cup C_2)$ is a compact $f$-invariant set, then there exists an open neighborhood $\mathcal{U}$ of $\gamma_1$ relative to the subset topology of $D_2$ that satisfies $ \mathcal{U} \cap K \subset W^u_0(z_+)$.
\end{lemma}

\begin{proof}
    Let $\mathcal U$ be a neighborhood of $\gamma_1$ bounded by two regular verticals $\om_1$ and $\om_2$ parallel to $\ga_1$, positioned respectively to the left and right of $\gamma_1$, both sufficiently close to $\ga_1$ in order to intersect the unstable manifold segment $W^u_0(z_+)$, and such that $K\cap \overline{\mathcal U}$ lies on the first quadrant (Figure \ref{fig:lemma78}). This last requirement can indeed be met. Since $\hat{C}\subset\{x>0\}$ and $\pi_2\circ f(x,y)=x$, we have that $B_2=f(C_2)\subset\{y>0\}$. Consequently no point of $\ga_1\cap\{y\le0\}$ lies in $\textup{int}(B_2\cup C_2)$: on the left of $\ga_1$ and below $\{y=0\}$ there is neither $C_2$, which lies on the right of $\ga_1$, nor $B_2$. As $K\subset\textup{int}(B_2\cup C_2)$ is compact, it is therefore at positive distance from the compact set $\ga_1\cap\{y\le0\}$, so that $\om_1$ and $\om_2$ may be taken close enough to $\ga_1$ that $K\cap\ov{\SU}$ lies in the first quadrant.

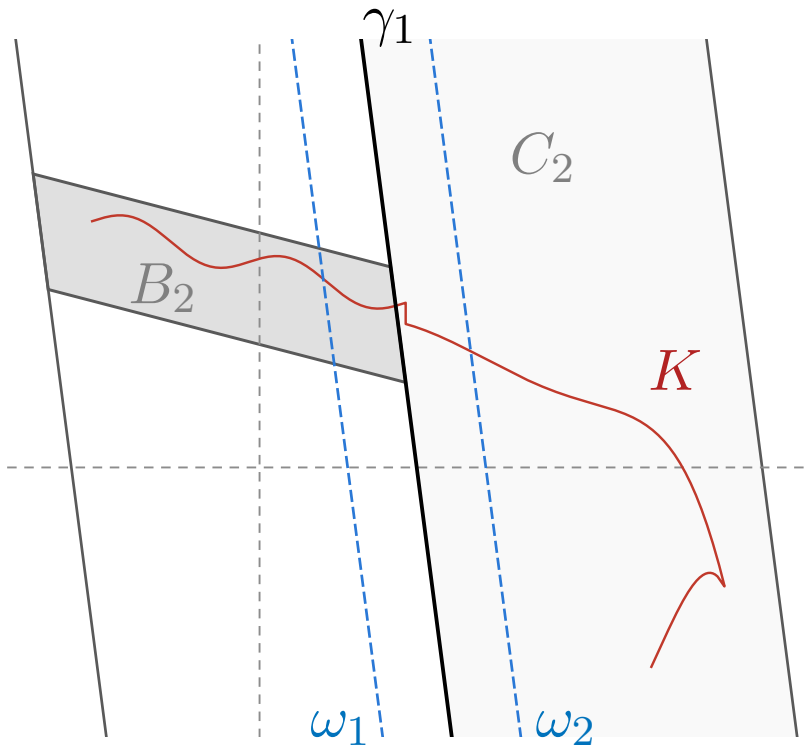
\begin{figure}[h!]
    \centering
    \vspace*{.2cm}
    \begin{overpic}[width=0.37\textwidth,tics=10]{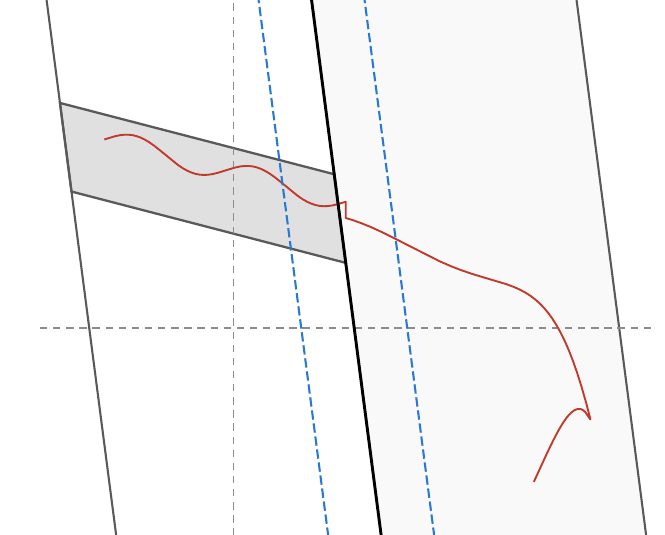}
    \put (80,40) {{\color{FireBrick}\large$\displaystyle K$}}
    \put (41,0){{\color{RoyalBlue}\large$\displaystyle \om_1$}}
    \put (67,0){{\color{RoyalBlue}\large$\displaystyle \om_2$}}
    \put (47,81){{\color{black}\large$\displaystyle \ga_1$}}
    \put (20,50){{\color{gray}\large$\displaystyle B_2$}}
    \put (64,65){{\color{gray}\large$\displaystyle C_2$}}
    \end{overpic}
    \hspace*{0.5cm}
    \caption{Illustrations of the neighborhood around $\ga_1$.}\label{fig:lemma78}
\end{figure}

Now, we foliate $\overline{\mathcal U}$ with regular horizontals $\{\eta_t\}_{t\in \mathbb R}$ that are parallel to the unstable direction $FW^u_+$ of the branch $\La_+$, parametrized by the coordinate $t$ along $FW^s_+$, so that $\eta_0=FW^u_+\cap \ov{\SU}$, and we observe that $\La^{-1}_+(\eta_t) \subset \eta_{-t /\mu}$. Let $Q\subset \overline{\mathcal U}$ be the regular quadrilateral given as the saturated set of the smallest interval of $\{\eta_t\}_{t\in \mathbb R}$ that covers $K \cap \overline{\mathcal U}$. Write $[t_1,t_2]$ for such interval that satisfies $Q=\cup_{t \in [t_1,t_2]}\eta_t$. The invariance of $K$ together with the sign flip of $\La^{-1}_+$ guarantees that $0\in[t_1,t_2]$.

\begin{figure}[h!]
    \vspace*{.2cm}
    \centering
    \begin{overpic}[width=0.39\textwidth,tics=10]{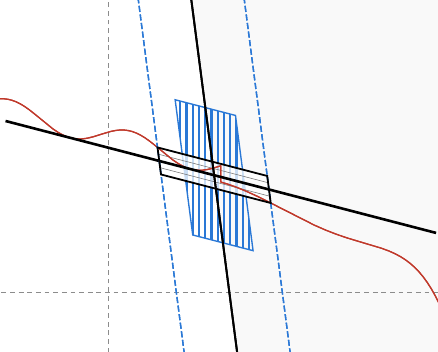}
    \put (35,0){{\color{RoyalBlue}\large$\displaystyle \om_1$}}
    \put (68,0){{\color{RoyalBlue}\large$\displaystyle \om_2$}}
    \put (44,81){{\color{black}\large$\displaystyle \ga_1$}}
    \put (78,34){{\color{black}\large$\displaystyle W^u_0(z_+)$}}
    \put (80,20) {{\color{FireBrick}\large$\displaystyle K$}}
    \put(35,37){\makebox(0,0)[rb]{$Q$}}
    \put(63.0,63.0){\color{RoyalBlue}$\Lambda_+^{-1}(Q)$}
 \leaderline[RoyalBlue]{62.5}{63.5}{54.0}{54.0}
 \put(70.0,45.5){\color{black!55}$\{\eta_t\}$}
 \leaderline[black!55]{69.5}{46.2}{58.2}{39.6}
    \end{overpic}
    \caption{Illustration of the contradiction via pre-image of the quadrilateral $Q$.}
    \label{fig:preimage_box}
\end{figure}
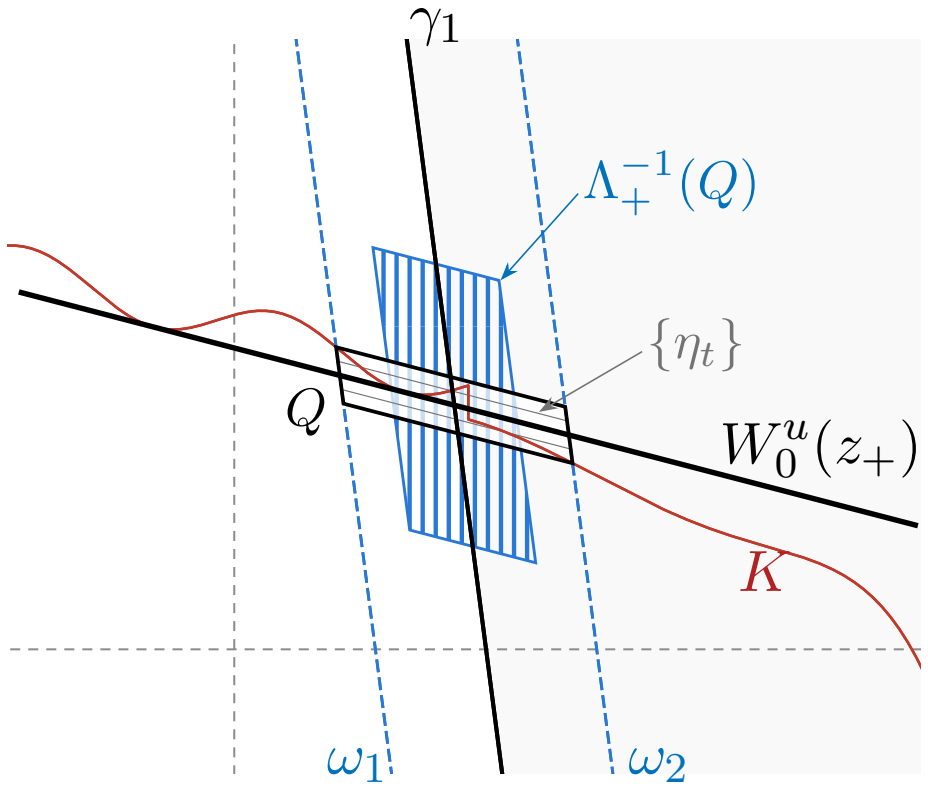

Suppose that $K \cap \SU \not\subset W^u_0(z_+)$, that is, $\max \{|t_1|,|t_2|\} >0$.  Since $K\cap\ov{\SU}$ is compact, the extremes of $[t_1,t_2]$ are attained, that is, there are points $x_1\in\eta_{t_1}\cap K\cap\ov{\SU}$ and $x_2\in\eta_{t_2}\cap K\cap\ov{\SU}$. Since $\La^{-1}_+$ is affine and contracts in the direction of the leaves $\{\eta_t\}_{t\in\R}$, we have $f^{-1}(Q)\subset\SU$ (see Figure \ref{fig:preimage_box}). As $K$ is $f$-invariant, it follows that $f^{-1}(x_1)$ and $f^{-1}(x_2)$ belong to $K\cap\SU$, and $\La^{-1}_+(\eta_t)\subset\eta_{-t/\mu}$ places them on $\eta_{-t_1/\mu}$ and $\eta_{-t_2/\mu}$, respectively. Since $K\cap\ov{\SU}\subset Q$, this would imply $[-\tfrac{t_2}{\mu},-\tfrac{t_1}{\mu}] \subseteq [t_1,t_2]$ which is an absurd since $0<\mu<1$.
\end{proof}

Now we have all the necessary ingredients to prove Theorem \ref{thm:local-structure-half}.

\begin{proof}[Proof of Theorem \ref{thm:local-structure-half}]
Let $(a,b)\in P_{\mathcal X,1/2}$. We separate the proof in two steps.

\medskip
\textit{Step 1: the local structure.}
By Lemma \ref{lem:nondegenerate}, the attractor $\mathcal X$ is a compact $f$ invariant set containing $W^u(z_+)$, and by Lemma \ref{lem:X-in-B2C2}, it satisfies $\mathcal X\subset \operatorname{int}(B_2\cup C_2)$. Hence, Lemma \ref{lem:local-upper-bound} applied to $K=\mathcal X$, provides an open neighborhood $\mathcal U$ of $\gamma_1$ within $D_2$ that satisfies $\mathcal X\cap\mathcal U \subset W^u_0(z_+)$. On the other hand, one has $W^u_0(z_+)\subset W^u(z_+)\subset\SX$, and therefore, $$\SX\cap\SU=W^u_0(z_+)\cap\SU.$$

\medskip
\textit{Step 2: the prime end rotation number.}
Consider $\varepsilon>0$ such that $B_\varepsilon(z_+)\subset\mathcal U$ and $FW^u_+\cap B_\varepsilon(z_+)\subset W^u_0(z_+)$. By Step 1, $\mathcal X\cap B_\varepsilon(z_+)=FW^u_+\cap B_\varepsilon(z_+)$ is a diameter of the disc $B_\varepsilon(z_+)$. Hence $B_\varepsilon(z_+)\setminus\mathcal X$ consists of exactly two open half-discs $H^+$ and $H^-$, and both are contained in $U:=\R^2\setminus\mathcal X$.

Let $\alpha^+$ and $\alpha^-$ be the two closed subsegments into which $z_+$ divides $\gamma_1\cap\overline{B_{\varepsilon/2}(z_+)}$, labeled so that $\alpha^\sigma\setminus\{z_+\}\subset H^\sigma$ for each $\sigma \in \{+,-\}$; this is possible because $\gamma_1\subset FW^s_+$ and $FW^s_+\cap FW^u_+=\{z_+\}$. Each $\alpha^\sigma$ is therefore an arc contained in $U\cup\{z_+\}$ landing at $z_+$, that is, an access to $z_+$, and it determines a prime end $\mathfrak p^\sigma:=\mathfrak p_{[\alpha^\sigma]} \in \mathbb P(U)$ with principal set $\{z_+\}$. For an illustration, see Figure \ref{imag12}.

\begin{figure}[h!]
    \center
    \begin{overpic}[width=0.4\textwidth, tics=10]{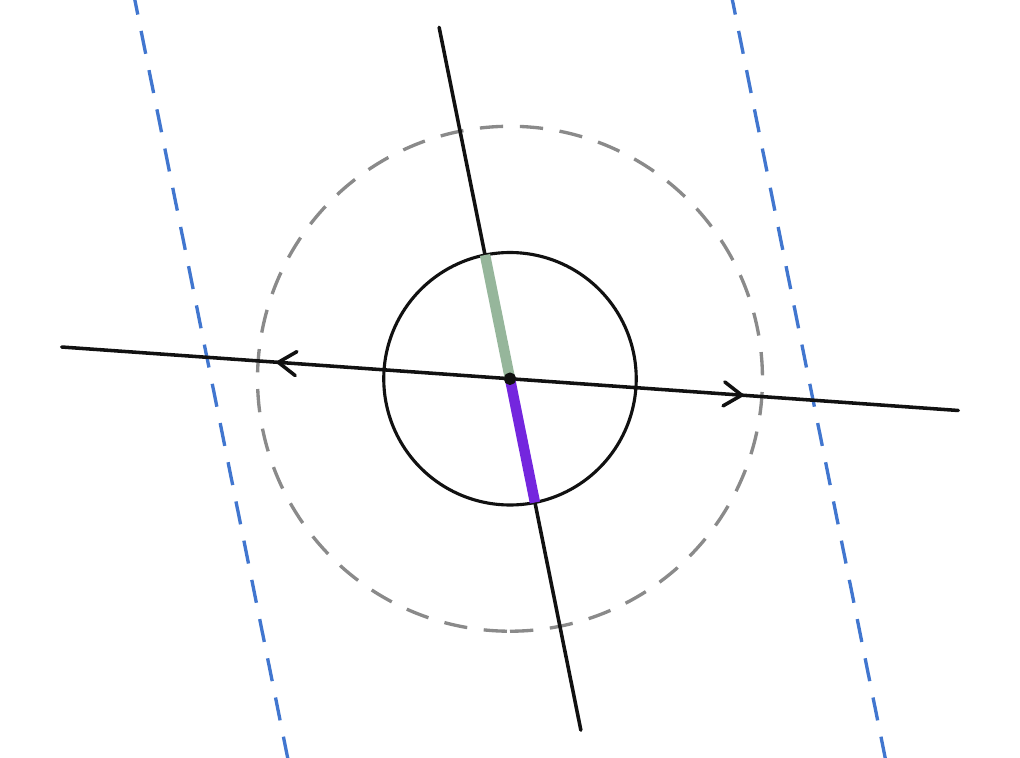}
        \put (52,33.5) {{\color{black}\large$\displaystyle z_+$}}
        \put (35,70) {{\color{black}\large$\displaystyle \ga_1$}}
        \put (82,37.5)  {{\color{black}\large$\displaystyle W^u(z_+)$}}
        \put (44,28) {{\color{RoyalPurple}\large$\displaystyle \al^-$}}
        \put (50,42) {{\color{DarkSeaGreen}\large$\displaystyle \al^+$}}      
        \put (21,2){{\color{RoyalBlue}\large$\displaystyle \om_1$}}
        \put (89,2){{\color{RoyalBlue}\large$\displaystyle \om_2$}}
    \end{overpic}
    \caption{Accessibility of $z_+$ in the proof of Theorem \ref{thm:local-structure-half}}\label{imag12}
\end{figure}
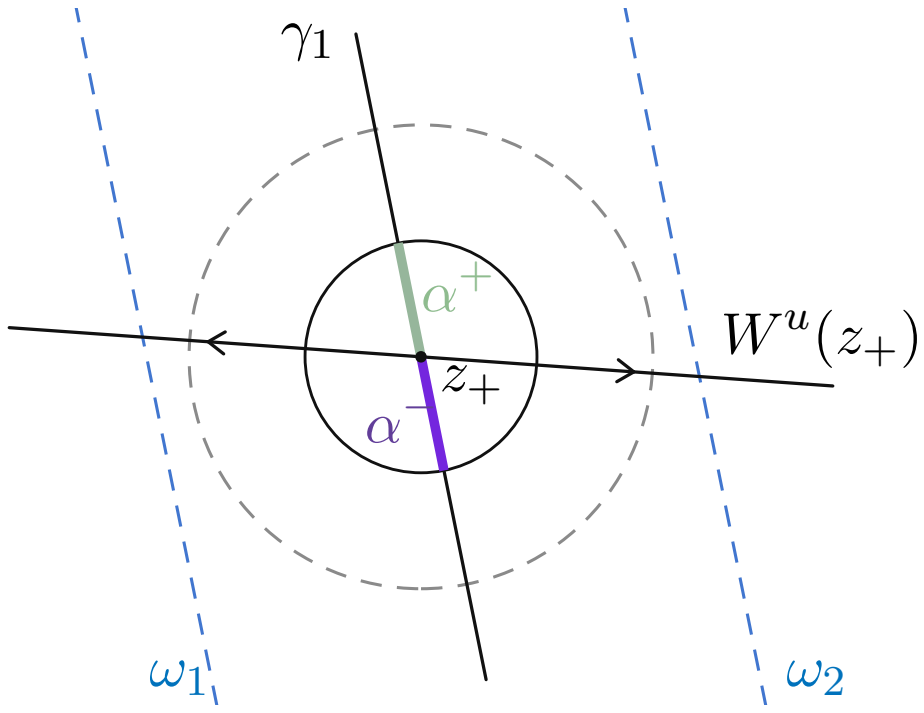

The two prime ends $\mathfrak p^+$ and $\mathfrak p^-$ are distinct. Indeed, the diameter $\mathcal X\cap B_\varepsilon(z_+)$ separates $B_\varepsilon(z_+)$, so no arc contained in $U\cap B_\varepsilon(z_+)$ joins $\alpha^+\setminus\{z_+\}$ to $\alpha^-\setminus\{z_+\}$, while two equivalent accesses to the same point can be joined inside $U$ within arbitrarily small neighborhoods of that point.

Finally, we prove that $\hat{f}(\mathfrak p^+) = \mathfrak p^-$. Indeed, on $B_\varepsilon(z_+)$ we have $f=\Lambda_+$, which fixes $z_+$ and acts on $FW^s_+$ by the multiplier $-\mu$ with $0<\mu=\frac b\lambda<1$. This implies that
\(
  f(\alpha^+)\subset\alpha^- \ \text{and}\  f(\alpha^-)\subset\alpha^+ 
\),
 and consequently $\hat f(\mathfrak p^+)=\mathfrak p^-$ and $\hat f(\mathfrak p^-)=\mathfrak p^+$. 

Therefore, we conclude that $\mathfrak p^+$ is a periodic point of $\hat f$ of period exactly $2$, so $\rho(\hat f)$ is a rational number whose denominator in lowest terms is $2$. Thus, we proved that $\rho(\mathcal X)=\tfrac12$.
\end{proof}

\subsection{The degenerate \texorpdfstring{$3$}{3}-periodic saddle} \label{sec:struct_third}

In this subsection, we study the local structure of the spinning attractor $\mathcal X$ for parameters in the curve 
\[
    P_{\mathcal{X},1/3} := P_{2,\mathrm{re}} \cap P_{3,\mathrm{trap}} \cap
    \bigl\{ (a,b) \mid a = k_{3,\mathrm{bif}}(b) \bigr\}.
\]
By Theorem~\ref{thm_b_quarter}, the curve $P_{\mathcal X,1/3}$ is non-empty, since it contains the points $\bigl(k_{3,\mathrm{bif}}(b),b\bigr)$ with $b\in\left[\tfrac15,\tfrac14\right]$.

As in Section \ref{sec:struct_half}, the maximal attractor $\mathcal{M}$ and the spinning attractor $\mathcal{X} \subset \mathcal M$ are defined, and the results of Subsection \ref{sec:lozi_att} apply. Unlike $P_{\mathcal{X},1/2}$ in Section \ref{sec:struct_half}, $P_{\mathcal{X},1/3}$ has the condition $a = k_{3,\mathrm{bif}}(b)$, which according to Theorem \ref{thm_trichotomy}, guarantees that the map $f$ admits a unique 3-periodic orbit $O(z_3)$, where $z_3 \in C_3 \cap \{y=0\}$. Throughout this subsection, we may assume that $(a,b) \in P_{\mathcal X, 1/3}$.

\begin{figure}[h!]
    \center
    \begin{overpic}[width=8cm, height=6cm, tics=10]{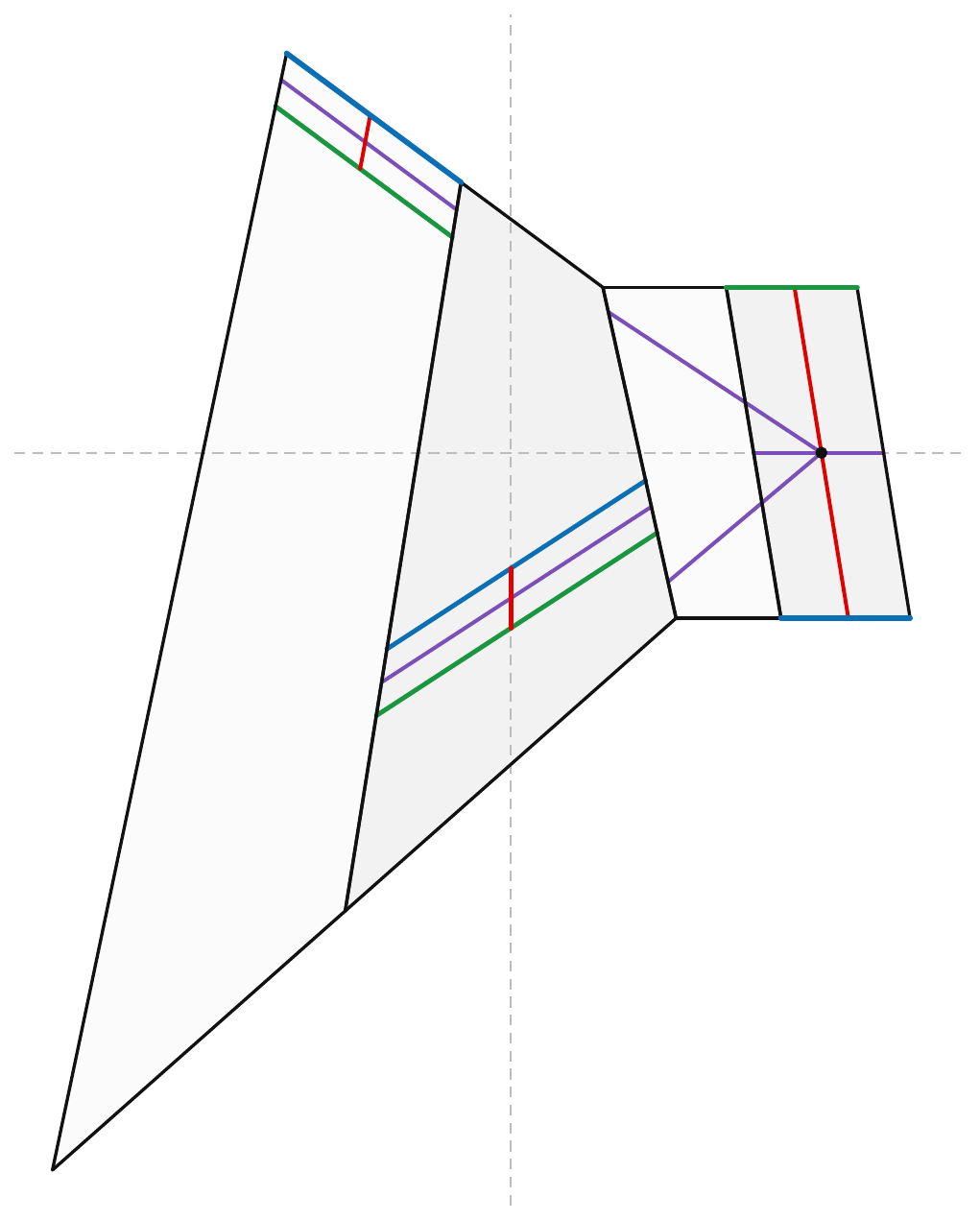}
        \put (83,51) {{\color{gray}\large$\displaystyle C_3$}}
        \put (86.0,59) {{\color{black}\large$\displaystyle \ga_3$}}
        \put (70.8,59) {{\color{black}\large$\displaystyle \ga_2$}}
        \put (59.5,59) {{\color{black}\large$\displaystyle \ga_1$}}
        \put (52,33.5) {{\color{red}\large$\displaystyle \ka_B$}}
        \put (77.6,59) {{\color{red}\large$\displaystyle \ka_C$}}
        \put (36.5,70) {{\color{red}\large$\displaystyle f(\ka_C)$}}
        \put (92,44) {{\color{RoyalPurple}\large$\displaystyle \eta_C$}}
        \put (64.5,50.5) {{\color{RoyalPurple}\large$\displaystyle \eta_U$}}
        \put (16,69) {{\color{RoyalPurple}\large$\displaystyle f(\eta_C)$}}
        \put (24,32) {{\color{RoyalPurple}\large$\displaystyle f^2(\eta_C)$}}
    \end{overpic}
    \vspace*{-0.2cm}
    \caption{The topological setup of the border-collision bifurcation.}\label{fig:curves_period3}
\end{figure}
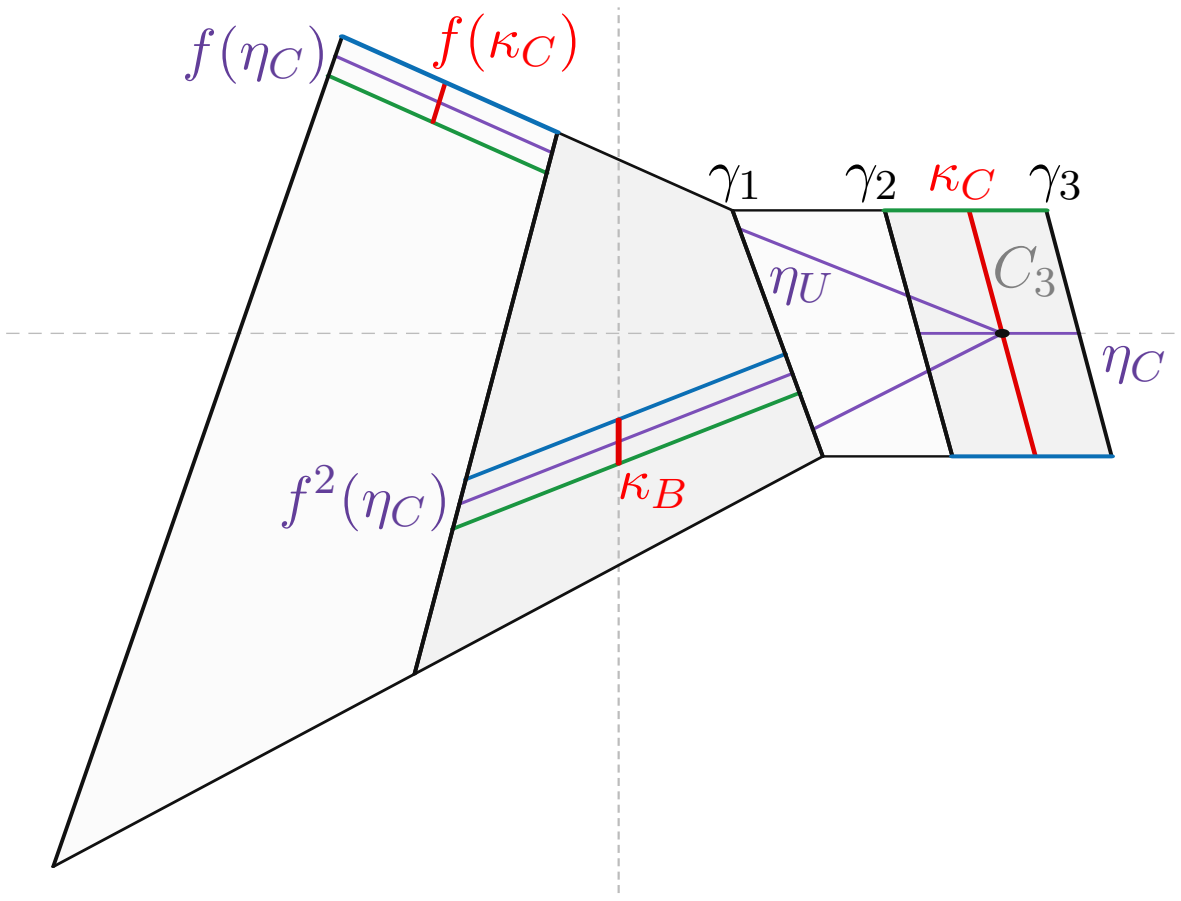

Before we state our structural theorem in $P_{\mathcal X,1/3}$, we need to describe the local behavior of the stable and unstable manifolds of $z_3$. For that, we define 
\[
  \kappa_B:= B_3 \cap \{x=0\}, \qquad
  \kappa_C:= f^{-2}(\kappa_B), \qquad
  \kappa_U:=f^3(\kappa_C), \qquad
  \eta_C   = \{y = 0\} \cap C_3, \qquad
  \eta_U   = f^3(\eta_C).
\]
By definition, $\kappa_C$ is a regular vertical curve between $\gamma_2$ and $\gamma_3$, and $\eta_U$ is the union of two regular horizontal curves with one endpoint in $\{y=0\}$ and the other on $\gamma_1$. Observe that $\kappa_U = U_3 \cap \{y=0\}$.  By Theorem \ref{thm_trichotomy}, since $a = k_{3,\mathrm{bif}}(b)$, the 3-periodic point $z_3$ is the unique intersection point between $\kappa_C$ and $\eta_C$ and, simultaneously, the unique intersection point between $\eta_C$ and $\eta_U$ (see Figure \ref{fig:curves_period3}).

Let $C_3^+$ be the closed subset of $C_3$ bounded by $\gamma_2$ and $\kappa_C$,
and $C_3^-$ the one bounded by $\kappa_C$ and $\gamma_3$. By denoting the maps $\Lambda_{(+,-,+)} := \Lambda_+ \circ \Lambda_- \circ \Lambda_+$ and
$\Lambda_{(-,-,+)} := \Lambda_- \circ \Lambda_- \circ \Lambda_+$, we have 
$$
f^3\vert_{C_3^+} = \Lambda_{(+,-,+)}
\qquad\textup{and}\qquad
f^3\vert_{C_3^-} = \Lambda_{(-,-,+)}.
$$

\begin{lemma}\label{lemma:z_3_notdiff}
    The point $z_3$ is a hyperbolic saddle fixed point of both $\Lambda_{(+,-,+)}$ and $\Lambda_{(-,-,+)}$. Moreover, the map $\Lambda_{(+,-,+)}$ fixes the branches of its stable and unstable directions $E^s_{(+,-,+)}$ and $E^u_{(+,-,+)}$, while $\Lambda_{(-,-,+)}$ swaps the branches of its stable and unstable directions $E^s_{(-,-,+)}$ and $E^u_{(-,-,+)}$. At last, 
$$
\operatorname{slope}(E^s_{(-,-,+)}) < \operatorname{slope}(\kappa_C)
< \operatorname{slope}(E^s_{(+,-,+)}) < \operatorname{slope}(E^u_{(+,-,+)})
< 0 < \operatorname{slope}(E^u_{(-,-,+)}).
$$

\end{lemma}

\begin{proof}
The Jacobian matrices of $\Lambda_{(+,-,+)} $ and $\Lambda_{(-,-,+)} $ are given respectively by
\begin{align*}
J_+ 
  = \begin{bmatrix} a^3 + 2ab & a^2b+b^2 \\ -(a^2 +b) & -ab \end{bmatrix} \qquad \textup{and} \qquad
J_- 
  = \begin{bmatrix} -a^3 & b^2-a^2b \\ -(a^2+b) & -ab \end{bmatrix}.
\end{align*}
Hence, $\operatorname{tr}(J_\pm) = \pm\, a(a^2+b)$ and $\det(J_\pm) = b^3 > 0$, so $J_+$ and $J_-$ have characteristic polynomials $ \mu^2 \mp a(a^2+b)\,\mu + b^3$, respectively. Hence $J_+$ has two positive eigenvalues $\mu_s$ and $\mu_u$, while the eigenvalues of $J_-$ correspond to $-\mu_s$ and $-\mu_u$. Since $(a,b) \in P_{\mathrm{hyp}}$, we have $0 < \mu_s < 1 < \mu_u$. 

Finally, using $\operatorname{slope}(\kappa_C) = -\dfrac{a^2+b}{ab}$, one can verify the inequalities of the statement by a direct computation of the stable and unstable directions of $J_+$ and $J_-$. We leave the details to the reader.
\end{proof}

By Lemma \ref{lemma:z_3_notdiff}, we conclude that $f^3$ is not differentiable at $z_3 \in C_3^+ \cap C_3^-$; its differential equals $J_+$ on $C_3^+$ (the left-hand side of $\kappa_C$) and $J_-$ on $C_3^-$ (the right-hand side of $\kappa_C$), while $J_+ \neq J_-$. Therefore, the local structure of the stable and unstable manifolds of $z_3$, namely $W^s(z_3)$ and $W^u(z_3)$, are not described by the Hartman--Grobman theorem. On the other hand, we know they must satisfy
$$ W^s(z_3) \cap C_3^\pm \subset E^s_{(\pm,-,+)} \qquad \textup{and} \qquad  W^u(z_3) \cap C_3^\pm \subset E^u_{(\pm,-,+)}.$$

Let $W^s_\mathrm{loc}(z_3):= W^s(z_3) \cap C_3$ and $W^u_\mathrm{loc}(z_3):=W^u(z_3) \cap C_3$ be the local  manifolds of $z_3 \in \textup{int}(C_3)$.

\begin{prop}\label{prop:single-branch}
The local manifolds $W^s_\mathrm{loc}(z_3)$ and $W^u_\mathrm{loc}(z_3)$ of the 3-periodic point $z_3$ have a unique branch each, which is inherited by $\Lambda_{(+,-,+)}$ within the region $C_3^+$. In other words, we have the equalities
$$
W^s_{\mathrm{loc}}(z_3)=E^s(\Lambda_{(+,-,+)})\cap C_3^+ \qquad \textup{and}
\qquad
W^u_{\mathrm{loc}}(z_3)=E^u(\Lambda_{(+,-,+)})\cap C_3^+.
$$
\end{prop}

\begin{proof}

\emph{Rays in $C_3^+$.} There $f^3$ acts as $J_+$, so a ray $R\subseteq C_3^+$
is $f^3$-invariant if and only if it is spanned by a positive-eigenvalue eigenvector of $J_+$. The eigenvalues $\mu_s\in(0,1)$ and $\mu_u>1$ of $J_+$ are positive, and by Lemma~\ref{lemma:z_3_notdiff} their eigendirections $E^s(J_+)$ and $E^u(J_+)$ are transverse to $\kappa_C$ (their slopes are strictly distinct from $\operatorname{slope}(\kappa_C)$). Hence each of these two lines meets $C_3^+$ in exactly one ray; call them $R^s$ and $R^u$. Both are $f^3$-invariant, with $f^3|_{R^s}$ a contraction by $\mu_s$ and $f^3|_{R^u}$ an expansion by $\mu_u$; thus $R^s\subseteq W^s_{\mathrm{loc}}(z_3)$ and $R^u\subseteq W^u_{\mathrm{loc}}(z_3)$.

\emph{Rays in $C_3^-$.} There $f^3$ acts as $J_-$, whose eigenvalues $-\mu_s,-\mu_u$ are both negative. Thus, a point started along $E^s(J_-)$ or $E^u(J_-)$ is mapped by $J_-$ onto the opposite ray, which lies on the $C_3^+$ side of $\kappa_C$; there $J_+$ governs the dynamics, so the orbit leaves the eigendirection and the branch is never realized. Hence \emph{no} ray contained in $C_3^-$ is $f^3$-invariant. This is the reason why $z_3$ behaves as a degenerate saddle: each of $W^s_\mathrm{loc}(z_3)$ and $W^u_\mathrm{loc}(z_3)$ is a single ray with $z_3$ as its endpoint.

\emph{Conclusion.} Finally, we showed that $W^s_\mathrm{loc}(z_3) = R^s \subset C_3^+$ and $W^u_\mathrm{loc}(z_3) = R^u \subset C_3^+$.
\end{proof}

\begin{figure}[h!]
    \center
    \begin{overpic}[width=.36\linewidth, tics=10]{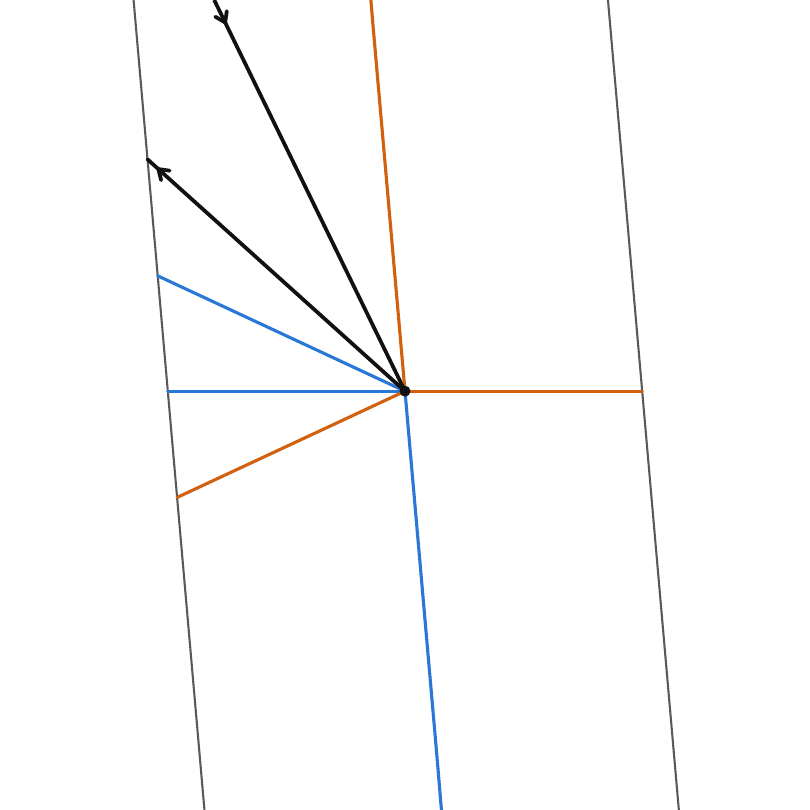}
        \put (21,101) {{\color{black}\large$\displaystyle W^s_{\mathrm{loc}}(z_3)$}}
        \put (9,95) {{\color{black}\large$\displaystyle \ga_2$}}
        \put (-8,79)
        {{\color{black}\large$\displaystyle W^u_{\mathrm{loc}}(z_3)$}}
        \put (53,47) {{\color{black}\large$\displaystyle z_3$}}
       \put (77,95) {{\color{black}\large$\displaystyle \ga_3$}}
        \mk{47.61}{79.12}{a}   
        \mk{73.12}{51.70}{b}   
        \mk{28}{41}{c}
        \mk[figblue]{53.11}{16.26}{1}
         \mk[figblue]{26.88}{51.70}{2}
        \mk[figblue]{26.05}{62.89}{3}
    \end{overpic}
    \caption{The configuration of $W^s_\mathrm{loc}(z_3)$ and $W^u_\mathrm{loc}(z_3)$ with respect to the arcs $\kappa_C,\eta_C$ and $\eta_U$ in $C_3$.}\label{fig:unstble_manif_3}
\end{figure}
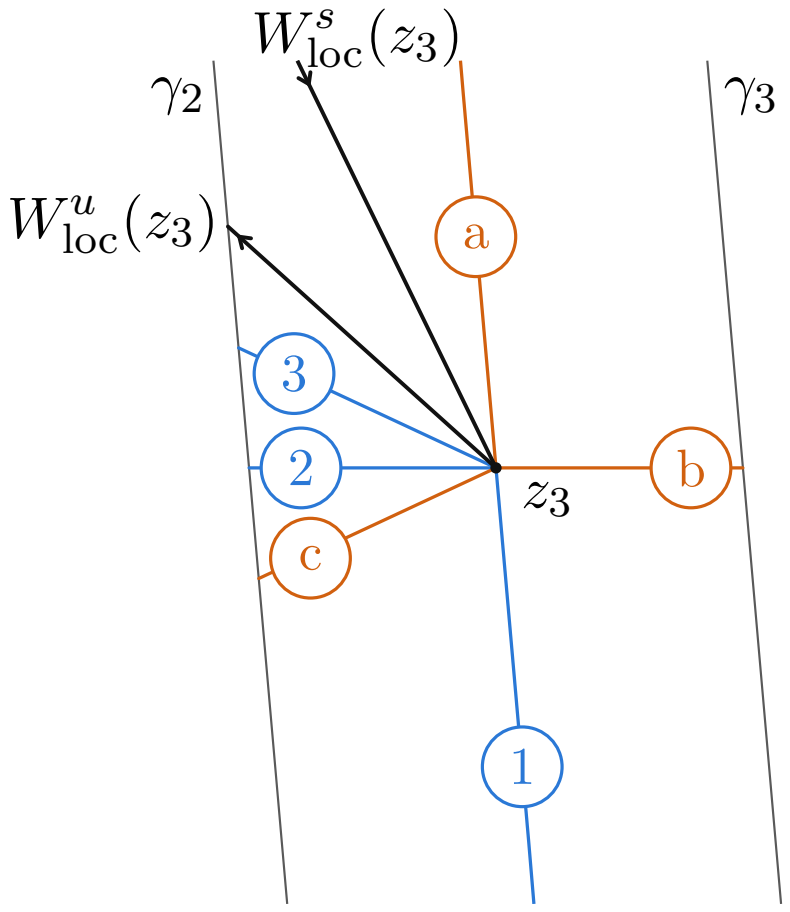

Next, the point $z_3$ divides $\kappa_C$, $\eta_C$ and $\eta_U$ into arcs labeled as follows:
\begin{itemize}
  \item for $\kappa_C$, the upper component is $\cirr{a}$ and the lower component is $\cirr{1}$;
  \item for $\eta_C$, the right component is $\cirr{b}$ and the left component is $\cirr{2}$;
  \item for $\eta_U$, the lower component is $\cirr{c}$ and the upper component is $\cirr{3}$.
\end{itemize}
Moreover, by Lemma \ref{lemma:z_3_notdiff} and Proposition \ref{prop:single-branch}, both $W^s_\mathrm{loc}(z_3)$ and $W^u_\mathrm{loc}(z_3)$ have a single $f$-invariant branch contained in $C_3^+$ issuing from $z_3$, arranged as in Figure \ref{fig:unstble_manif_3}. By construction, these rays satisfy
\[
  f^3\,(\cirr{a}) \subset \cirr{b}, \qquad
  f^3(\cirr{b}) \subset \cirr{c}, \qquad
  f^3\,(\cirr{1}) \subset \cirr{2}, \qquad
  f^3(\cirr{2}) \subset \cirr{3}.
\]
 
\begin{figure}[h!]
    \center
    \vspace*{.4cm}
    \begin{subfigure}[t]{0.48\textwidth}
        \begin{overpic}[width=\linewidth, tics=10]{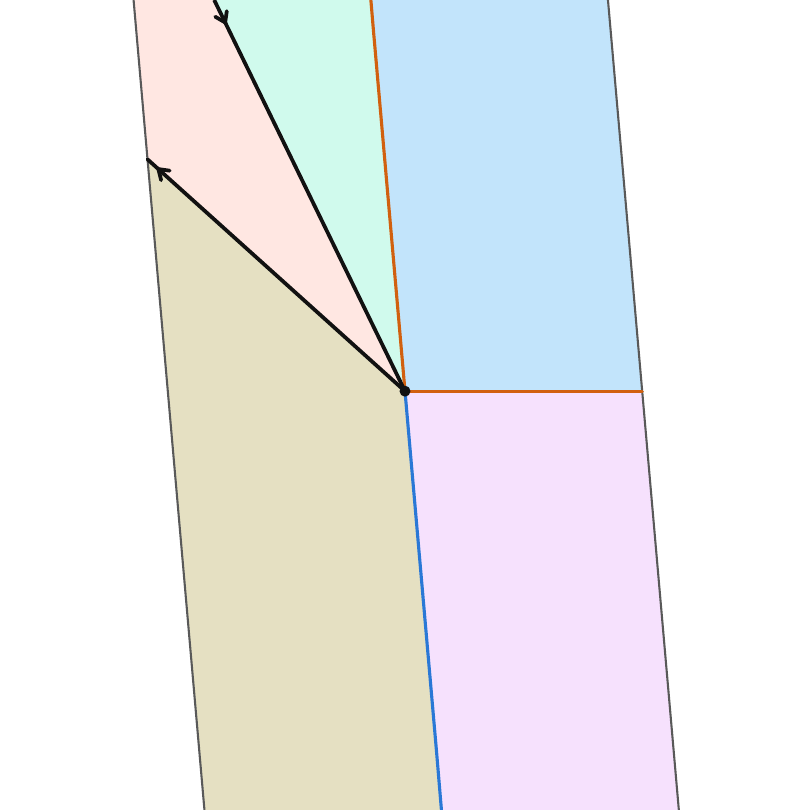}
        \put (22,103) {{\color{black}\large$\displaystyle W^s_{\mathrm{loc}}(z_3)$}}
        \put (10,95) {{\color{black}\large$\displaystyle \ga_2$}}
        \put (-2,79) {{\color{black}\large$\displaystyle W^u_{\mathrm{loc}}(z_3)$}}
        \put (53,47) {{\color{black}\large$\displaystyle z_3$}}
       \put (77,95) {{\color{black}\large$\displaystyle \ga_3$}}
       \put (60,79.12){{\color{gray}\large$\displaystyle P_1$}}
       \put (63,30.12){{\color{gray}\large$\displaystyle P_2$}}
       \put (33,35.12){{\color{gray}\large$\displaystyle Q_1$}}
       \put (23,82.12){{\color{gray}\large$\displaystyle Q_2$}}
       \put (36,90.12){{\color{gray}\large$\displaystyle Q_3$}}
    \end{overpic}
    \caption{The partition of $C_3$.}\label{fig:regions_a}
\end{subfigure}
\hfill
\begin{subfigure}[t]{0.48\textwidth}
\begin{overpic}[height=\linewidth, tics=10]{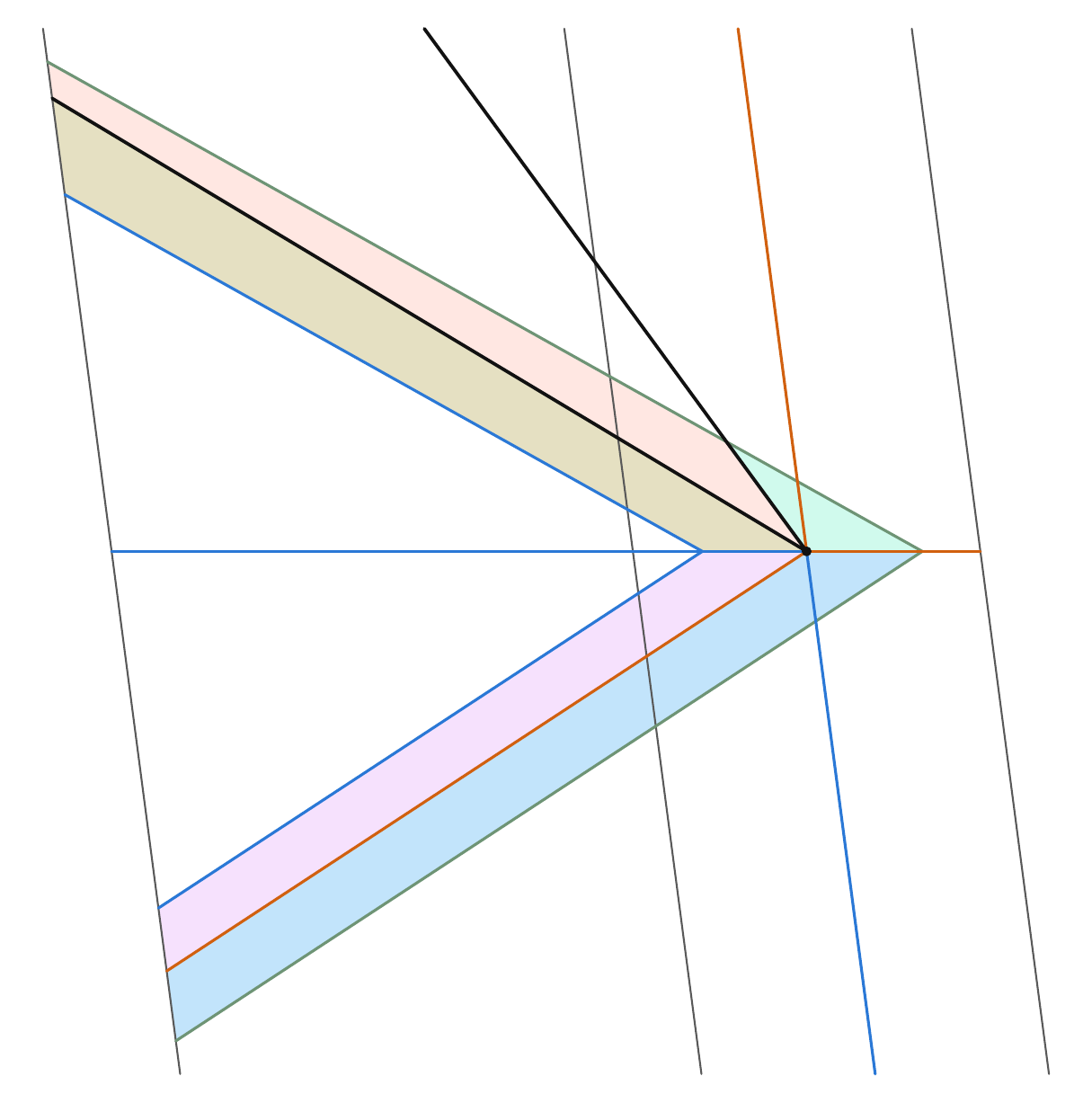}
\put (32.8,55.1) {{\color{gray}\small$\displaystyle f^3(Q_1)$}}
    \leaderline[gray]{43.8}{59.3}{44.5}{64.0}
    \put (25.5,84.5) {{\color{gray}\small$\displaystyle f^3(Q_2)$}}
    \leaderline[gray]{28.2}{83.2}{28.5}{78.8}
    \put (73.1,58.3) {{\color{gray}\small$\displaystyle f^3(Q_3)$}}
    \leaderline[gray]{74.6}{57.0}{74.2}{53.8}
    \put (39.9,16.6) {{\color{gray}\small$\displaystyle f^3(P_1)$}}
    \leaderline[gray]{42.3}{20.6}{42.8}{26.6}
    \put (29.4,38.2) {{\color{gray}\small$\displaystyle f^3(P_2)$}}
    \leaderline[gray]{40.4}{37.0}{41.1}{32.1}
\put (85,97) {{\color{black}\large$\displaystyle \ga_3$}}
\put (45,97) {{\color{black}\large$\displaystyle \ga_2$}}
\put (-2,97) {{\color{black}\large$\displaystyle \ga_1$}}
\put (-13.5,90) {{\color{black}\large$\displaystyle W^u(z_3)$}}
\put (25,100) 
{{\color{black}\large$\displaystyle W^s(z_3)$}}
\end{overpic}
\caption{The partition of $U_3=f^3(C_3)$.}\label{fig:image_regions_b}
\end{subfigure}
\caption{}
    \label{fig:regions-images}
\end{figure}

Let $P_1$ be the region between $\cirr{a}$ and $\cirr{b}$, excluding $\cirr{b}$; let $P_2$ be the region between $\cirr{b}$ and $\cirr{1}$, excluding $\cirr{1}$; let $Q_1$ be the region between $\cirr{1}$ and $W^u_\mathrm{loc}(z_3)$; let $Q_2$ be the region between $W^u_\mathrm{loc}(z_3)$ and $W^s_\mathrm{loc}(z_3)$, excluding $W^u_\mathrm{loc}(z_3)$ and $W^s_\mathrm{loc}(z_3)$; and let $Q_3$ be the region between $W^s_\mathrm{loc}(z_3)$ and $\cirr{a}$, excluding $W^s_\mathrm{loc}(z_3)$ and $\cirr{a}$. Note that $Q_1$ is a closed set containing $z_3$, $W^u_\mathrm{loc}(z_3) \cap C_3$, and $\cirr{1}$; see Figure~\ref{fig:regions_a}. The sets $P_1$, $P_2$, $Q_1$, $Q_2$, $Q_3$, and $W^s_\mathrm{loc}(z_3) \cap C_3$ form a partition of $C_3$ which satisfies 
\[
  f^3(P_1) \subset P_2 \cup Q_1 \cup C_2, \qquad
  f^3(P_2) \subset Q_1 \cup C_2, \qquad
  f^3(Q_1) \subset Q_1 \cup C_2,
\]
\[
  f^3(Q_2) \subset Q_2 \cup C_2, \qquad
  f^3(Q_3) \subset Q_3 \cup P_1.
\]

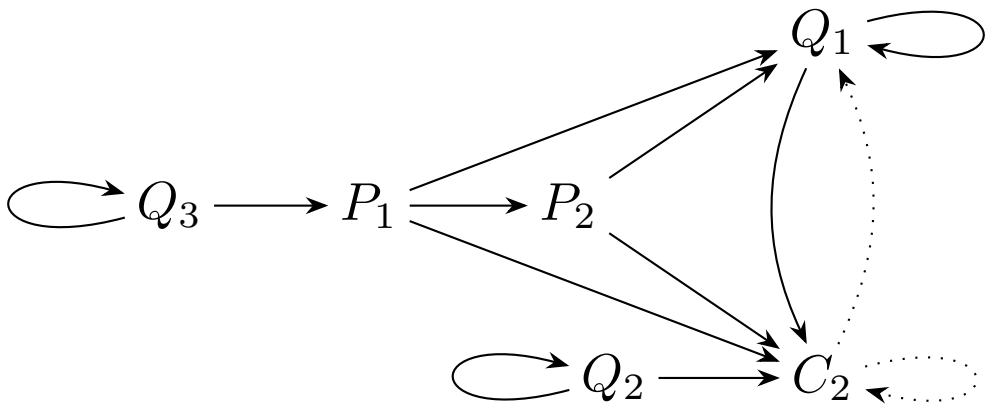
\begin{figure}[ht]
\centering
\begin{tikzpicture}[
x=0.6cm, y=0.6cm,
    >={Stealth[length=1.5mm]},
    every loop/.style={->, looseness=17},
    vtx/.style={inner sep=2pt}
  ]
 
  \node[vtx] (Q3) at (0,0)      {$Q_3$};
  \node[vtx] (P1) at (2.2,0)    {$P_1$};
  \node[vtx] (P2) at (4.4,0)    {$P_2$};
  \node[vtx] (Q1) at (7.2,1.9)  {$Q_1$};
  \node[vtx] (Q2) at (4.9,-1.9) {$Q_2$};
  \node[vtx] (C2) at (7.2,-1.9) {$C_2$};
 
  \draw[->] (Q3) -- (P1);
  \draw[->] (P1) -- (P2);
  \draw[->] (P1) -- (Q1);
  \draw[->] (P1) -- (C2);
  \draw[->] (P2) -- (Q1);
  \draw[->] (P2) -- (C2);
  \draw[->] (Q2) -- (C2);
  \draw[->] (Q1) to[bend right=25] (C2);
  \draw[->, dotted] (C2) to[bend right=25] (Q1);
 
  \draw (Q3) edge[loop left]  (Q3);
  \draw (Q2) edge[loop left]  (Q2);
  \draw (Q1) edge[loop right] (Q1);
  \draw[dotted] (C2) edge[loop right] (C2);
 
\end{tikzpicture}
\caption{The diagram of possible trajectories for points contained in $C_2$ or $C_3$. Full arrows represent an iteration by $f^3$, while dotted arrows represent one by $f^2$.}
\label{fig:transition-graph}
\end{figure}

By the forcing relation, $U_2$ lies to the left of $U_3$, and hence $f^2(C_2) \subset Q_1 \cup C_2$. Therefore the trajectory of a point in $C_2 \cup C_3$ follows the diagram in Figure~\ref{fig:transition-graph}. Moreover, an orbit starting in $Q_2$ or $Q_3$ must leave that set after finitely many iterations, since $Q_2$ and $Q_3$ are in the complement of the stable direction $E^s_{(+,-,+)}$ of the linear map $\Lambda_{(+,-,+)}$, which coincides with $f$ on $C^+_3$.

\subsection{Rotation number \texorpdfstring{$1/3$}{1/3}}\label{sec:rot_third}

Now, we can finally present the theorem that describes the local structure of $\mathcal X$ near the periodic point $z_3$, for parameters in $P_{\mathcal{X},1/3}$.

\begin{thm}\label{thm:local-structure-third}
If $(a,b) \in P_{\mathcal{X},1/3}$, then the spinning attractor $\mathcal X$ satisfies
\[
  W^u(z_3)  \subset \mathcal X\qquad   \textup{and}\qquad \mathcal X\cap C_3 \subset Q_1.
\]
In particular, the prime end rotation number of the spinning attractor $\mathcal X$ is exactly \( \rho(\mathcal{X}) = \tfrac13 .\)
\end{thm}

\begin{proof}
Let $(a,b)\in P_{\mathcal X,1/3}$. We separate the proof in 5 steps.

\medskip
\textit{Step 1: the inclusion $W^u(z_3)  \subset \mathcal X$.}
It suffices to note that $M=3$ and $z_3 \in \textup{int}(D_M)$. Consequently, there exists $\varepsilon>0$ such that $W^u_\textup{loc}(z_3) \cap B_\varepsilon(z_3) \subset D_M$. Since $D_M$ is forward-invariant, $W^u(z_3) \subset \mathcal X$.

\medskip
\textit{Step 2: the inclusion $\mathcal X\cap C_3\subset Q_1$.} Suppose, by contradiction, there exists $w \in \mathcal X \cap (C_3\setminus Q_1)$. Since $P_{\mathcal X,1/3}\subset P_{2,\mathrm{re}}$, we have that $w_n:=f^{-3n}(w)$ lies in $\mathcal X\cap C_3$ for every $n\geq 0$. According to the trajectories diagram in Figure \ref{fig:transition-graph}, we observe that
\[
  w_n\in Q_2\cup Q_3\cup\bigl(W^s_\textup{loc}(z_3)\setminus\{z_3\}\bigr)\subset C_3^+
  \qquad\text{for every } n\ge 2 .
\]
Since $w_n\in C_3^+$ for $n\ge2$ and $f^3|_{C_3^+}=\Lambda_{(+,-,+)}$, we have that $w_{n+1}=\Lambda_{(+,-,+)}^{-1}(w_n)$ for every $n\ge 2$. However, since $z_3$ is a hyperbolic fixed point of the affine branch $\Lambda_{(+,-,+)}$ and $(w_n)_{n\ge 2}$ is a backward-orbit of $\Lambda_{(+,-,+)}$ bounded inside  $C_3^+$, we conclude that $w_n$ must lie on the unstable direction of the affine map $\Lambda_{(+,-,+)}$. In other words, $w_n \in E^u_{(+,-,+)} \cap C^+_3 = W^u_\textup{loc}(z_3)$ for any $n\geq 2$. This is a contradiction, since $W^u_\textup{loc}(z_3) \subset Q_1$.

\medskip
\textit{Step 3: $z_3$ is accessible and its access is fixed by $\hat f^3$.}
Since $z_3\in\operatorname{int}(C_3)$ and $W^s_\textup{loc}(z_3)$ is a straight ray issuing from $z_3$ into $C_3^+$, we may choose $\varepsilon>0$ so small that $\overline{B_\varepsilon(z_3)}\subset\operatorname{int}(C_3)$ and that 
$$\alpha:=W^s_\textup{loc}(z_3)\cap\overline{B_\varepsilon(z_3)}$$
is an arc with endpoint $z_3$. The ray $W^s_\textup{loc}(z_3)$ meets $Q_1$ only at $z_3$, so Step~2 gives $\alpha\cap\mathcal X=\{z_3\}$. Since $\mathcal X$ is a non-separating continuum, $U=\mathbb R^2\setminus\mathcal X$ is connected, hence $\alpha\setminus\{z_3\}\subset U$ and $\alpha$ is an access to $z_3$; let $\mathfrak p_3:=\mathfrak p_{[\alpha]}\in\mathbb P(U)$ be the prime end it determines, whose principal set is $\{z_3\}$. Finally $f^3|_{C_3^+}=\Lambda_{(+,-,+)}$ contracts $W^s_\textup{loc}(z_3)$ towards $z_3$ by the factor $\mu_s<1$, so $f^3(\alpha)\subset\alpha$; two accesses one of which contains the other are equivalent, whence
\[
  \hat f^3(\mathfrak p_3)=\mathfrak p_{[f^3(\alpha)]}=\mathfrak p_{[\alpha]}=\mathfrak p_3 .
\]

\medskip
\textit{Step 4: the period of $\mathfrak p_3$ is exactly $3$.}
By Step~3 the $\hat f$-period of $\mathfrak p_3$ divides $3$, so it is $1$ or $3$. The prime end extension of $f$ carries principal sets to principal sets, so the principal set of $\hat f(\mathfrak p_3)$ is $\{f(z_3)\}$. If $\hat f(\mathfrak p_3)=\mathfrak p_3$ we would get $f(z_3)=z_3$, contradicting the fact that $z_3$ has period $3$. Hence $\mathfrak p_3$ is a periodic point of $\hat f$ of period exactly $3$, and therefore $\rho(\hat f)\in\Bigl\{-\tfrac{1}{3},\ \tfrac13\Bigr\}$. 

\medskip
\textit{Step 5: the cyclic order.}
 To determine whether $\rho(\hat f)$ is equal to $-\tfrac{1}{3}$ or $\tfrac{1}{3}$, we need to determine the cyclic order of the prime ends $\mathfrak p_3$, $\hat f(\mathfrak p_3)$ and ${\hat f}^2(\mathfrak p_3)$ within $\mathbb P(U)$.
 
According to Lemma \ref{lemma_signs_period3}, since $a=k_{3,\mathrm{bif}}(b)$, the unique 3-periodic orbit $O(z_3)$ satisfies
 \begin{align*}
     z_3=(p_1,0), \quad f(z_3)=(p_2,p_1), \quad f^2(z_3)=(0,p_2), \quad \textup{with } p_1>0>p_2.
 \end{align*}
Now, we consider a family of straight rays to infinity given by
\[
  \Gamma_0:=\{(x,0)\mid x\ge p_1\},\qquad \Gamma_1:=f(\Gamma_0),\qquad \Gamma_2:=f^2(\Gamma_0).
\]
By direct computation, we determine
\begin{align*}
    \Gamma_1&=\bigl\{\bigl(-at+(a-b-1),\,t\bigr)\ \bigm|\ t\ge p_1\bigr\},\\
  \Gamma_2&=\bigl\{\bigl(-(a^2+b)t+(a+1)(a-b-1),\,-at+(a-b-1)\bigr)\ \bigm|\ t\ge p_1\bigr\},
\end{align*}
and conclude that $\Gamma_0,\Gamma_1,\Gamma_2$ are pairwise disjoint. From Step 2, we observe that $\Gamma_0$ only intersects $\mathcal X$ at the point $z_3$. Therefore, since $\mathcal X$ is forward-invariant, we get that $\Gamma_j\cap\mathcal X=\{f^j(z_3)\}$. In particular,
$$ \mathfrak p_{[\Gamma_0]}=\mathfrak p_3, \qquad  \mathfrak p_{[\Gamma_1]}=\hat f(\mathfrak p_3), \qquad  \mathfrak p_{[\Gamma_2]}={\hat f}^2(\mathfrak p_3).$$

The directions at infinity of the rays $\Gamma_0$, $\Gamma_1$ and $\Gamma_2$ are $(1,0)$, $(-a,1)$ and $(-(a^2+b),-a)$, with slopes at angles $\theta_0=0$, $\theta_1\in(\tfrac\pi2,\pi)$, $\theta_2\in(\pi,\tfrac{3\pi}2)$. Therefore, the prime ends $\mathfrak p_3 $, $\hat f(\mathfrak p_3)$, $\hat f^2(\mathfrak p_3)$ are cyclically ordered in the counterclockwise direction. This corresponds to the positive orientation of the circle of prime ends $\mathbb P(U)$, and thus we conclude that $\rho(\mathcal X) := \rho(\hat f)= \tfrac13$. 
\end{proof}

\subsection{Discontinuity of the rotation number and of the attractor }\label{sec:discontinuity}
We now combine Theorems~\ref{thm:local-structure-half} and~\ref{thm:local-structure-third}.

\begin{cor}\label{cor:hausdorff-discontinuity}
    The prime end rotation number $(a,b)\mapsto\rho\bigl(\mathcal X_{a,b}\bigr)$ is discontinuous at every point of $P_{\mathcal X,1/3}$. In particular, so is the map $(a,b)\mapsto\mathcal X_{a,b}$ with respect to the Hausdorff metric.
\end{cor}
\begin{proof}
    Let $(a_*,b_*) \in P_{\mathcal X,1/3}$. In particular, one has $a_*= k_{3,\mathrm{bif}}(b_*)$. Now, we argue that 
    $$ (a,b_*)\in P_{\mathcal X,1/2}, \qquad \forall\, b_*+1<a<a_*.$$ Indeed, since $b_*<b_{3,\mathrm{trap}}<\tfrac12$, we have $2b_*+\tfrac12<b_*+1<a$, so $(a,b_*)\in P_{\mathrm{het}}$. Moreover, $(a_*,b_*)\in P_{\mathcal X,1/3}$ implies $a_*< \min \{k_{2,\mathrm{re}}(b_*),k_{3,\mathrm{trap}}(b_*)\}$. Therefore, every $a\in(b_*+1,a_*)$ satisfies $a < \min \{k_{2,\mathrm{re}}(b_*),k_{3,\mathrm{trap}}(b_*), k_{3,\mathrm{bif}}(b_*)\}$, which implies that $(a,b_*) \in P_{\SX, 1/2}$.

    Now, observe that Theorem \ref{thm:local-structure-half} implies $\rho(\mathcal{X}_{a,b_*})= \tfrac12$, while $\rho\bigl(\mathcal X_{a_*,b_*}\bigr)=\tfrac13$ by Theorem~\ref{thm:local-structure-third}. Since $(a,b_*)\to(a_*,b_*)$ as $a\nearrow a_*$, the discontinuity with respect to the prime end rotation number follows. The discontinuity of the spinning attractor with respect to the Hausdorff metric follows from \cite[Proposition 2.2]{Barge93}. By Lemma~\ref{lem:nondegenerate} each $\mathcal X_{a,b_*}$ is a nondegenerate non-separating plane continuum, and the family $a\mapsto f_{a,b_*}$ is continuous, therefore  \cite[Proposition 2.2]{Barge93} would make the map $a\mapsto\rho\bigl(\mathcal X_{a,b_*}\bigr)$ continuous at $a_*$ if $a\mapsto\mathcal X_{a,b_*}$ were continuous in the Hausdorff metric.
\end{proof}

\section{Infinitely many conjugacy classes on $P_{\SX,1/3}$}\label{sec:conj}
The goal of this section is to prove Theorem \ref{thm_inf_classes} showing that although the prime end rotation number of the spinning attractor equals $\tfrac13$ along $P_{\SX,1/3}$ the dynamics changes along this curve containing infinitely many conjugacy classes. Unless stated otherwise, throughout the section we assume that the parameters belong to $P_{\SX,1/3}$. Since $P_{\SX,1/3}$ lies on $\ka_{3,\mathrm{bif}}$, throughout this section we abuse the notation and write $f_b=f_{a,b}$ with $a=k_{3,\mathrm{bif}}(b)$, and $\SX_b$ for its spinning attractor.

\subsection{Periodic orbits and sign sequences}\label{sec:signseq}
For $(a,b) \in P_{\mathrm{hyp}}$ the map $f$ has a unique 2-periodic hyperbolic orbit $\{z_2, f(z_2)\}$ of saddle type, with $z_2=(\xi_1,\xi_2)$ where
$$ \xi_1=\frac{(a-b-1)(a+b+1)}{a^2+(1+b)^2}>0,\qquad \text{and} \qquad \xi_2=-\frac{(a-b-1)^2}{a^2+(1+b)^2}<0 .$$

We will be interested in periodic points with a specific topological structure constructed using homoclinic points of $z_2$. Given a periodic point $z$ and $\vep>0$ we write
$$W^u_\vep(z)=\left\{v \in \R^2 \mid \|f^{-n}(v)-f^{-n}(z)\| < \vep \text{ for every } n \in \N \text{, and }\|f^{-n}(v)-f^{-n}(z)\| \to 0 \right\}.$$

\begin{definition}
	A periodic point $z$ is called \emph{two-sided} if every $W^u_\varepsilon(z)$ contains an arc with $z$ in its interior, and \emph{one-sided} otherwise.
\end{definition}

\begin{prop}\label{prop:onesided}
	A periodic point $z$ is one-sided if and only if its orbit $O(z)$ meets $\{x=0\}$.
\end{prop}

\begin{proof}
	Let $n$ be the period of $z$. If $O(z)$ misses $\{x=0\}$, then $f^n$ restricted to a sufficiently small neighborhood of $z$ is a hyperbolic affine map, and consequently $z$ is two-sided.
	
	Otherwise, using a similar argument as in Proposition~\ref{prop:single-branch}, we conclude that for sufficiently small $\vep>0$ it holds that $W^u_\vep(z)$ is a single ray issuing from $z$, so $z$ is one-sided.
\end{proof}

To locate periodic orbits we encode them by their sign sequences, following \cite{Ou22}. We observe that $P_{\mathrm{hyp}}=P_{\mathrm{full}}\cap\{b>0\}$ in the notation of \cite{Ou22}. Recall that $S=\{+,-\}$. For a periodic $J\in S^\Z$, the \emph{formal orbit} $\theta_J=(x_i)_{i\in\Z}$ is the unique periodic solution of
\begin{equation}\label{eq:formal}
	x_{i+1}+aJ_ix_i+bx_{i-1}=a-b-1 .
\end{equation}

It exists and is unique by \cite[Theorem 3.2]{Ou22}, as $(x_0,x_{-1})$ is the fixed point of $\La_{J_{n-1}}\circ\dots\circ\La_{J_0}$, where $n$ is a period of $J$. The points $(x_i,x_{i-1})$ of any solution of \eqref{eq:formal} satisfy $(x_{i+1},x_i)=\Lambda_{J_i}(x_i,x_{i-1})$, so they form an orbit of $f$ if and only if $J_ix_i\ge0$ for all $i$, in this case the solution (and $J$, if it is $\theta_J$) is \emph{admissible}. Conversely, every periodic orbit is the formal orbit of its sign sequence (with either sign where $x_i=0$). For instance, $J\equiv\pm$ gives $z_\pm$, and $J=(+,-)^\infty$ gives the orbit of $z_2$.

Using the sign sequence, we can prove that along $P_{\SX,1/3}$ a periodic orbit with minimal period at least $4$ is contained in $C_2 \cup B_2$.

\begin{prop}\label{prop:per}
	If $z$ is a periodic point of $f_b$ with minimal period $n \geq 4$, then $O(z)\subset C_2\cup B_2$.
\end{prop}

\begin{proof}
	Since $f_b$ is period doubling renormalizable, it is enough to prove that $O(z) \cap C_2 \neq \varnothing$.
	
	Suppose that $O(z)\cap C_2=\varnothing$. By Theorem \ref{thm:decomposition}, $O(z)\subset\SX_b\subset D_3=A_1\cup A_2\cup C_2\cup C_3$, so by Lemma~\ref{lem:model-transitions} the orbit visits $C_3\subset\{x>0\}$, $A_2\subset\{x\le0\}$ and $A_1$ cyclically, in this order. If we consider the initial point in $C_3$ and $J$ as its sign sequence, then we have $J_{3k} =+$ and $J_{3k+1}=-$ for every $k \in \Z$ while $J_{3k+2}$ can be either $+$ or $-$. Note that the unique $3$-periodic point $z_3$ solves \eqref{eq:formal} for such a sign sequence, so the uniqueness of formal orbits implies $O(z)=O(z_3)$, contradicting $n\ge4$.
\end{proof}

By Proposition~\ref{prop:per}, it remains to study the periodic orbits contained in $C_2\cup B_2$. We do this through the map $f^2$ on $C_2$.
Since we are in the period doubling renormalizable case, every point in $C_2$ returns to $C_2$ after two iterates. Furthermore, the map $f^2$ in region $C_2$ is also piecewise affine with critical line $\Si = \La_+^{-1}(\{x=0\})=\{ax + by = a-b-1\}$. We then have two regions $C_2^+$ and $C_2^-$ and it holds that $$f^2|_{C_2^-}=G_-=\La_- \circ \La_+ \qquad \text{and} \qquad f^2|_{C_2^+}=G_+ = \La_+ \circ \La_+.$$ 
Moreover, in $P_{\SX,1/3}$ one has $f(C_2)=B_2$ and $f(B_2) \subset C_2$, therefore, by Proposition~\ref{prop:per}, a periodic orbit of minimal period $n\ge4$ visits $C_2$ every second iterate.  

For $\si\in S^\Z$ let $J^\si$ be the sign sequence satisfying $J^\si_{2k} =+$ and $J^\si_{2k+1}=\si_k$ for every $k \in \Z$. If $(x_i)_{i \in \Z}$ solves \eqref{eq:formal} for $J^\si$, then the points $w_k=(x_{2k},x_{2k-1})$ satisfy
\begin{equation}\label{eq:blocks}
	w_{k+1}=G_{\si_k}(w_k),\qquad x_{2k+1}=\pi_1\circ\La_+(w_k),
\end{equation}
and, conversely, every sequence $(w_k)_{k \in \Z}$ with $w_{k+1}=G_{\si_k}(w_k)$ arises in this way. So $J^\si$ is admissible if and only if $w_k\in C_2^{\si_k}$ for all $k$, and every periodic orbit of minimal period $n\ge4$ is, after a shift, $\theta_{J^\si}$ for a periodic $\si$.

By \eqref{eq:blocks}, whether a solution of \eqref{eq:formal} for $J^\si$ is admissible depends on the signs of both its even and its odd terms. The next lemma shows that the even terms are always positive, so that only the odd terms have to be checked.

\begin{lemma}\label{lem:formal}
	Let $\si\in S^\Z$ and let $(x_i)$ be a bounded solution of \eqref{eq:formal} for $J=J^\si$. Then $(x_i)$ is admissible if and only if $\si_k x_{2k+1} \ge 0$ for every $k \in \Z$.
\end{lemma}

\begin{proof}
	Since $J_{2k}=+$ and $J_{2k+1}=\si_k$, it suffices to show that $x_{2k}>0$ for every $k\in\Z$. Equation \eqref{eq:formal} for $i=2k$ gives
	\begin{equation}\label{eq:even}
		a\,x_{2k}=(a-b-1)-x_{2k+1}-b\,x_{2k-1}\qquad\text{for every }k\in\Z .
	\end{equation}
	
	Multiplying \eqref{eq:formal} for $i=2k+1$ by $a$, and using \eqref{eq:even} for $k$ and $k+1$, we obtain
	\begin{equation}\label{eq:odd}
		x_{2k+3}=(\si_ka^2-2b)\,x_{2k+1}-b^2x_{2k-1}-(a-b-1)^2\qquad\text{for every }k\in\Z .
	\end{equation}
	Let $N=\sup_k|x_{2k+1}|<\infty$. Since $|\si_ka^2-2b|\ge a^2-2b$, from \eqref{eq:odd} we have $(a^2-2b) N\le(1+b^2)N+(a-b-1)^2$, and since $a^2-2b-(1+b^2)=(a-b-1)(a+b+1)$, we obtain $N\le\zeta_+$. Thus, by \eqref{eq:even}, $a\,x_{2k}\ge(a-b-1)-(1+b)\zeta_+=a\zeta_+$, and consequently
	\begin{equation}\label{eq:bound}
		|x_{2k+1}|\le\zeta_+\qquad\text{and}\qquad x_{2k}\ge\zeta_+>0\qquad\text{for every }k\in\Z.
		\qedhere
	\end{equation}
\end{proof}

\subsection{The homoclinic orbit and nearby periodic orbits}\label{sec:homoclinic}
In this subsection we construct a formal homoclinic orbit of $z_2$ and, for every $m\ge1$, a formal periodic orbit $O_m$ that follows it. These are the orbits that become one-sided periodic orbits of $f_b$ at suitable parameters.

Recall that $z_2$ is the fixed point of $G_-$. The linear part of $G_-$ is
\[
D\La_-\,D\La_+=\begin{pmatrix}-(a^2+b)&-ab\\-a&-b\end{pmatrix},
\]
whose eigenvalues are $-\lambda_2$ and $-\mu_2$, where
\[
\lambda_2=\frac{a^2+2b+a\sqrt{a^2+4b}}2\qquad\text{and}\qquad\mu_2=\frac{b^2}{\lambda_2},
\]
with eigenvectors $e^u_2=\bigl(\frac{\lambda_2-b}a,1\bigr)$ and $e^s_2=\bigl(\frac{\mu_2-b}a,1\bigr)$, respectively. Note that $\lambda_2>a^2>1>\mu_2$ and $\lambda_2+\mu_2=a^2+2b$. As in Section~\ref{sec_Lozifamily}, we call the lines
\[
FW^u_2(t)=z_2+t\,e^u_2\qquad\text{and}\qquad FW^s_2(t)=z_2+t\,e^s_2,\qquad t\in\R,
\]
the \emph{formal unstable} and \emph{stable manifolds} of $z_2$. Since $e^u_2$ and $e^s_2$ are eigenvectors of $DG_-$ whose second coordinates are equal to $1$, we have
\begin{equation}\label{eq:lines}
	\begin{gathered}
		G_-\circ FW^u_2(t)=FW^u_2(-\lambda_2t),\qquad G_-\circ FW^s_2(t)=FW^s_2(-\mu_2t),\\
		\pi_2\circ FW^u_2(t)=\pi_2\circ FW^s_2(t)=\xi_2+t .
	\end{gathered}
\end{equation}

We will use a homoclinic orbit of $z_2$ to construct the desired one-sided periodic orbits. Let $\si^\infty\in S^\Z$ be given by $\si^\infty_k=+$ if and only if $k\in\{2,3,4\}$. Roughly speaking, an orbit with sign sequence $J^{\si^\infty}$ leaves $z_2$ along $FW^u_2$, applies $G_-$ twice and $G_+$ three times, and returns to $z_2$ along $FW^s_2$. Since $G_-^2$ maps $FW^u_2$ onto itself, the main step is to find the point of $FW^u_2$ that $G_+^3$ maps to $FW^s_2$.

\begin{lemma}\label{lem:hompoint}
	The line $G_+^3(FW^u_2)$ meets $FW^s_2$ at exactly one point $G_+^3(w^*_2)$, where $w^*_2=FW^u_2(\lambda_2^2h)$ with $h<0$.
\end{lemma}

\begin{proof}
	Since $\lambda_2-b>a\lambda$, the line $FW^u_2$ is a regular horizontal line along which the first coordinate increases with $t$. By the proof of Lemma~\ref{lem:regular-invariance}, $\La_+$ and $\La_-$ map regular horizontal lines to regular horizontal lines, reversing and preserving, respectively, the order of first coordinates. Since $G_+^3$ is a composition of six maps $\La_+$, the same holds for $G_+^3(FW^u_2)$. As $FW^s_2$ is a regular vertical line, since $0<b-\mu_2<b$, the line $G_+^3(FW^u_2)$ crosses it exactly once, from the left to the right. Hence, it remains to show that $G_+^3(z_2)=G_+^3\circ FW^u_2(0)$ lies on the right of $FW^s_2$.
	
	Since $\La_+(z_2)=f(z_2)=(\xi_2,\xi_1)$ and $\La_+(x,y)-\La_-(x,y)=(-2ax,0)$, we have $$G_+(z_2)=G_-(z_2)+(2a|\xi_2|,0)=z_2+(2a|\xi_2|,0).$$ As $G_+$ is affine with linear part
	\[
	DG_+=\begin{pmatrix}a^2-b&ab\\-a&-b\end{pmatrix},
	\]
	applying $G_+$ to $z_2$ three times, we obtain
	\[
	G_+^3(z_2)=z_2+2a|\xi_2|\,\bigl(a^4-3a^2b+b^2+a^2-b+1,\,-a(a^2-2b+1)\bigr).
	\]
	Since $a>1+b$ and $(1+b)^2-3b=1-b+b^2>0$, we have $a^2>3b$, and consequently
	\[
	\bigl(a^4-3a^2b+b^2+a^2-b+1\bigr)-\bigl(a^2-2b+1\bigr)=a^2(a^2-3b)+b^2+b>0 .
	\]
	
	Thus, the segment from $z_2$ to $G_+^3(z_2)$ goes downwards to the right with slope of absolute value smaller than $a$, while $FW^s_2$ goes downwards to the right from $z_2$ with slope of absolute value $a/(b-\mu_2)>a$. Therefore, $G_+^3(z_2)$ lies on the right of $FW^s_2$.
\end{proof}

\begin{figure}[ht]
	\centering
	\definecolor{figred}{HTML}{E00000}
	\begin{overpic}[width=0.35\textwidth,tics=10]{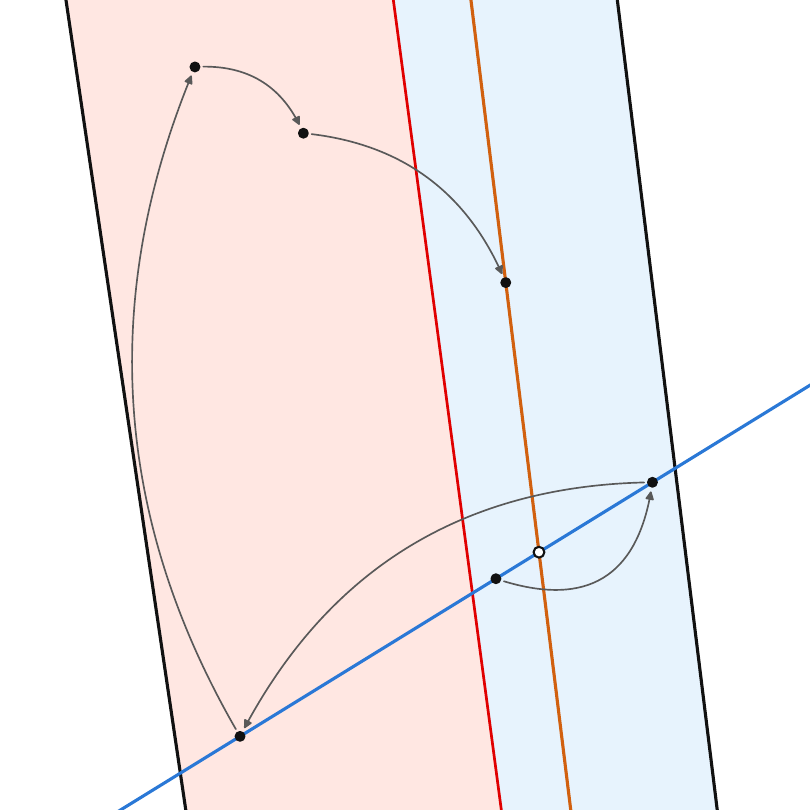}
		\put(68.4,32){\makebox(0,0)[lt]{\small$z_2$}}
		\put(61.5,27.0){\makebox(0,0)[t]{\small$w^*_{0}$}}
		\put(79.9,42.5){\makebox(0,0)[b]{\small$w^*_{1}$}}
		\put(31.0,7.5){\makebox(0,0)[lt]{\small$w^*_{2}$}}
		\put(22.9,93.3){\makebox(0,0)[rb]{\small$w^*_{3}$}}
		\put(38.9,85.2){\makebox(0,0)[lb]{\small$w^*_{4}$}}
		\put(64.2,66.5){\makebox(0,0)[lb]{\small$w^*_{5}$}}
		\put(9.9,98.5){\makebox(0,0)[lt]{\small$\gamma_1$}}
		\put(78.0,98.5){\makebox(0,0)[lt]{\small$\gamma_2$}}
		\put(47.0,98.5){\makebox(0,0)[rt]{\small\color{figred}$\Si$}}
		\put(59.7,98.5){\makebox(0,0)[lt]{\small\color{figorange}$FW^s_2$}}
		\put(99.6,53.4){\makebox(0,0)[rb]{\small\color{figblue}$FW^u_2$}}
		\put(45,2.2){\makebox(0,0)[b]{\small\color{gray}$C_2^+$}}
		\put(78.2,2.2){\makebox(0,0)[b]{\small\color{gray}$C_2^-$}}
	\end{overpic}
\caption{The formal homoclinic orbit of $z_2$ with respect to $FW^u_2$, $FW^s_2$ and the critical line $\Si$ in $C_2$.}
	\label{fig:homoclinic}
\end{figure}
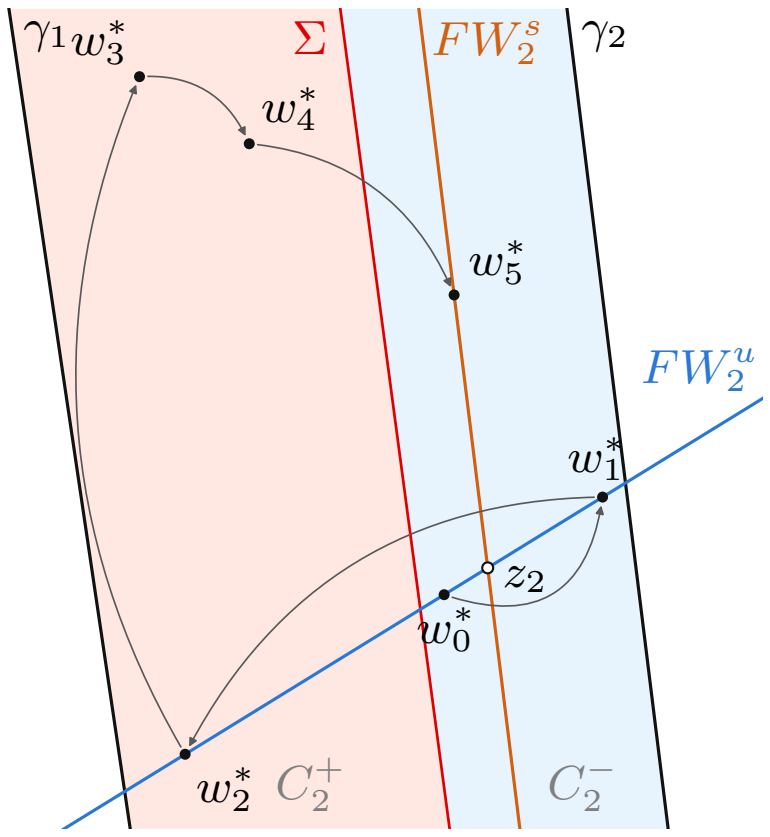

Write $G_+^3(w^*_2)=FW^s_2(\hat h)$, and let
\[
w^*_k=\begin{cases}
	FW^u_2\bigl((-\lambda_2)^kh\bigr), & k\le2,\\
	G_+(w^*_{k-1}), & k=3,4,5,\\
	FW^s_2\bigl((-\mu_2)^{k-5}\hat h\bigr), & k\ge6.
\end{cases}
\]
By \eqref{eq:lines}, we have $w^*_{k+1}=G_{\si^\infty_k}(w^*_k)$ for every $k\in\Z$, and $w^*_k\to z_2$ as $k\to\pm\infty$. By \eqref{eq:blocks}, the sequence $(w^*_k)_{k \in \Z}$ gives a bounded solution $(x^*_i)_{i \in \Z}$ of \eqref{eq:formal} for $J^{\si^\infty}$, with $w^*_k=(x^*_{2k},x^*_{2k-1})$, which we call the \emph{formal homoclinic orbit} (see Figure~\ref{fig:homoclinic}). 

We denote the odd terms of the formal homoclinic orbit by $y_k=x^*_{2k+1}$. Since $\pi_2\circ G_+=\pi_2\circ G_-=\pi_1\circ\La_+$, we have $y_k=\pi_2(w^*_{k+1})=\pi_1\circ\La_+(w^*_k)$, and \eqref{eq:lines} gives
\begin{equation}\label{eq:homcoords}
	y_k=\xi_2+(-\lambda_2)^{k+1}h\quad(k\le2)\qquad \text{and} \qquad
	y_k=\xi_2+(-\mu_2)^{k-4}\hat h\quad(k\ge4).
\end{equation}

Let $I=\{b\mid (k_{3,\mathrm{bif}}(b),b)\in P_{\SX,1/3}\}\subset(0,b_{3,\mathrm{trap}})$ and $I_0=[\frac15,\frac14]$. By Theorem \ref{thm_b_quarter}, we have $I_0 \subset I$. The next lemma shows that the sign of $y_0$ alone decides whether the formal homoclinic orbit is an orbit of $f_b$, and that this sign changes along $I_0$.

\begin{lemma}\label{lem:homorbit}
	Let $b\in I_0$. The formal homoclinic orbit is an orbit of $f_b$ if and only if $y_0\le0$. In this case $y_k\neq0$ for every $k\neq0$. Moreover, $y_0<0$ at $b=\frac15$, and $y_0>0$ at $b=\frac14$.
\end{lemma}

\begin{proof}
    By Lemma~\ref{lem:formal}, the formal homoclinic orbit is an orbit of $f_b$ if and only if $y_k\ge0$ for $k\in\{2,3,4\}$ and $y_k\le0$ otherwise. For the first assertion, it suffices to show that these inequalities are strict for $k\neq0$ whenever $y_0\le0$.

We first consider $k=2,3,4$. By \eqref{eq:homcoords}, we have $y_1-\xi_2=-(y_2-\xi_2)/\lambda_2$ and $y_5-\xi_2=-\mu_2(y_4-\xi_2)$. Since $\si^\infty_k=+$ for $k=2,3,4$, substituting this into \eqref{eq:odd}, and using $$\mu_2=\frac{b^2}{\lambda_2} \qquad \text{and} \qquad(a-b-1)^2=\bigl(a^2+(1+b)^2\bigr)|\xi_2|,$$ we obtain
\begin{equation}\label{eq:y234}
\begin{aligned}
  (a^2-2b+\mu_2)\,y_2-y_3&=(a^2+1+2b-\mu_2)\,|\xi_2|,\\
  (a^2-2b)\,y_3-b^2y_2-y_4&=\bigl(a^2+(1+b)^2\bigr)\,|\xi_2|,\\
  (a^2-2b+\mu_2)\,y_4-b^2y_3&=(a^2+2b+b^2-\mu_2)\,|\xi_2| .
\end{aligned}
\end{equation}
Since $\mu_2<1$, the right-hand sides are all positive. Let $y_j$ be the smallest of $y_2$, $y_3$, $y_4$. Replacing the other two terms by $y_j$ in the equation where $y_j$ has a positive coefficient, we get $c\,y_j>0$ with $c\ge a^2-2b-1-b^2=(a-b-1)(a+b+1)>0$. Hence, $y_2,y_3,y_4>0$.

Now we consider $k\le1$. By \eqref{eq:homcoords}, we have $y_k-\xi_2=(-\lambda_2)^k(y_0-\xi_2)$ for $k\le2$, where $y_0-\xi_2=-\lambda_2h>0$. Hence, $y_1<\xi_2<0$. If $y_0\le0$, then $0<y_0-\xi_2\le|\xi_2|$, so $$|y_k-\xi_2|\le|\xi_2|/\lambda_2<|\xi_2|,$$ that is, $y_k<0$ for every $k\le-1$.

Finally, we consider $k\ge5$. By \eqref{eq:homcoords} and \eqref{eq:bound}, and since $\zeta_+=\frac{a-b-1}{a+b+1}$, we have
\[
  0<\hat h=y_4-\xi_2\le\zeta_++|\xi_2|=\frac{2a^2}{a^2-(1+b)^2}\,|\xi_2| .
\]
Since $(a,b)\in\ka_{3,\mathrm{bif}}$, we have $a^2=(1-b)a+1-b+b^2$, and as $a>1+b$ and $b\le\frac14$, we get $a^2-(1+b)^2=(1-b)a-3b>1-3b-b^2>2b^2$. Since $\mu_2<b^2/a^2$, it follows from \eqref{eq:homcoords} that
\[
  y_k\le\xi_2+\mu_2\hat h<\xi_2+\frac{2b^2}{a^2-(1+b)^2}\,|\xi_2|<0\qquad\text{for every }k\ge5 ,
\]
which proves the first assertion.

It remains to determine the sign of $y_0$ at the endpoints of $I_0$. By \eqref{eq:homcoords}, we have

\begin{align*}
    y_1-\xi_2&=\lambda_2^2h\\
    y_2-\xi_2&=-\lambda_2^3h\\
    y_5-\xi_2&=-\mu_2(y_4-\xi_2).
\end{align*}Substituting these into \eqref{eq:odd} for $k=2,3,4$ and using $(a-b-1)^2=\bigl(a^2+(1+b)^2\bigr)|\xi_2|$, we obtain
\[
h=-\frac{2a^2|\xi_2|\,\bigl[\lambda_2(a^4-4a^2b+a^2+3b^2-2b+1)+b^2(a^2-2b+1)\bigr]}{\lambda_2^2\,\bigl(\lambda_2(a^2-2b)+b^2\bigr)\bigl(\lambda_2(a^4-4a^2b+2b^2)+b^2(a^2-2b)\bigr)},
\]
and therefore, since $y_0=\xi_2-\lambda_2h$,
\[
y_0=|\xi_2|\left(\frac{2a^2\bigl[\lambda_2(a^4-4a^2b+a^2+3b^2-2b+1)+b^2(a^2-2b+1)\bigr]}{\lambda_2\bigl(\lambda_2(a^2-2b)+b^2\bigr)\bigl(\lambda_2(a^4-4a^2b+2b^2)+b^2(a^2-2b)\bigr)}-1\right).
\]
At $b=\frac15$, we have $a=\frac75$ and $\lambda_2=\frac{59+7\sqrt{69}}{50}$, and a direct computation gives $y_0<0$, while at $b=\frac14$, we have $a=\frac{3+\sqrt{61}}8$ and $\lambda_2=\frac{51+3\sqrt{61}+\sqrt{2894+306\sqrt{61}}}{64}$, and a direct computation gives $y_0>0$.
\end{proof}

We now close the formal homoclinic orbit into formal periodic orbits. For $m\ge1$, let $\si^{(m)}\in S^\Z$ be the $(m+5)$-periodic sequence repeating the block
\[
  (-,-,+,+,+,\underbrace{-,\dots,-}_{m}),
\]
that is, $\si^{(m)}_k=+$ if and only if $k\equiv2,3,4\pmod{m+5}$. Thus $\si^{(m)}$ repeats the excursion of $\si^\infty$, with $m+2$ minus signs between two consecutive excursions, and
\begin{equation*}
\si^{(m)}_k=\si^\infty_k\qquad\text{for }-m\le k\le m+4 .
\end{equation*}

Let $O_m=(x^{(m)}_i)_{i\in\Z}$ be the formal orbit $\theta_{J(\si^{(m)})}$, that is, the unique periodic solution of \eqref{eq:formal} for $J=J(\si^{(m)})$, and let $y^{(m)}_k = x^{(m)}_{2k+1}$. By uniqueness of the solution, $O_m$ is $2(m+5)$-periodic, and its terms depend analytically on $b$ by \cite[Theorem 3.2]{Ou22}. By Lemma \ref{lem:formal}, the points $(x^{(m)}_i,x^{(m)}_{i-1})$ form a periodic orbit of $f_b$ if and only if
\begin{equation}\label{eq:Omadm}
\si^{(m)}_k\,y^{(m)}_k\ge0\qquad\text{for every }k\in\Z .
\end{equation}
In general, $O_m$ is only a formal periodic orbit, and whether \eqref{eq:Omadm} holds depends on $b$.

\begin{remark}\label{rem:period}
    Since the block $(-,-,+,+,+,-,\dots,-)$ of $\si^{(m)}$ contains a single group of signs $+$, if $O_m$ is a periodic orbit of $f_b$, then its minimal period is $2(m+5)$.
\end{remark}

The next lemma shows that the orbits $O_m$ approach the formal homoclinic orbit as $m$ goes to infinity.

\begin{lemma}\label{lem:Om}
    Let $b \in I_0$. Then $y^{(m)}_0 \to y_0$ as $m \to \infty$, and $y^{(m)}_0\neq y_0$ for every sufficiently large $m$. If moreover $y_0 \le 0$, then for every sufficiently large $m$ it holds that
    $$\si^{(m)}_ky^{(m)}_k >0 \qquad \text{for every } k \not\equiv 0 \pmod{m+5}.$$
\end{lemma}

\begin{proof}
    Set $q=m+5$. By \eqref{eq:blocks}, the points $w^{(m)}_k=(x^{(m)}_{2k},x^{(m)}_{2k-1})$ satisfy $w^{(m)}_{k+1} = G_{\si^{(m)}_k} (w^{(m)}_k)$ and $w^{(m)}_{k+q}=w^{(m)}_{k}$. We write the points $w^{(m)}_k$ and $w^*_k$ in terms of $z_2$ and its stable and unstable directions, that is, 
    $$w^{(m)}_k= z_2 + u^{(m)}_k e^u_2 + s^{(m)}_k e^s_2 \qquad \text{and} \qquad w^*_k= z_2 + u^*_k e^u_2 + s^*_k e^s_2.$$
    Thus, we have $u^*_k=(-\la_2)^k h$ and $s^*_k=0$ for every $k\le 2$, and $u^*_k=0$ and $s^*_k=(-\mu_2)^{k-5} \hat h$ for $k \ge 5$. As for the homoclinic orbit, for the periodic one we have $y^{(m)}_k= \pi_1 \circ \La_+(w^{(m)}_k)$, so \eqref{eq:lines} gives
    \begin{equation}\label{eq:second_coordinates_per_hom}
        y^{(m)}_k= \xi_2 - \la_2u^{(m)}_k-\mu_2 s^{(m)}_k \qquad \text{and} \qquad y_k= \xi_2 - \la_2u^*_k-\mu_2 s^*_k. 
    \end{equation}
    Since $\si^{(m)}_k= -$ for $5 \leq k \leq q+1$ and $w^{(m)}_{q+2}= w^{(m)}_2$, by \eqref{eq:lines} we have
    \begin{equation}\label{eq:uksk_finite}
        u^{(m)}_k=(-\la_2)^{k-q-2}u^{(m)}_2 \qquad \text{and} \qquad s^{(m)}_k=(-\mu_2)^{k-5}s^{(m)}_5 \qquad \text{for } 5\le k \le q+2.
    \end{equation}

    In particular, one has
    \begin{equation}\label{eq:u5s2}
        u^{(m)}_5 = (-\la_2)^{-m-2}u^{(m)}_2 \qquad \text{and} \qquad s^{(m)}_2 =(-\mu_2)^{m+2}s^{(m)}_5.
    \end{equation}

    Let $c_u$ and $c_s$ be the $u$-coordinates of $DG_+^3(e^u_2)$ and $DG_+^3(e^s_2)$ respectively. Note that $c_u \neq 0$ since by Lemma \ref{lem:hompoint} the line $G_+^3(FW^u_2)$ is transversal to $FW^s_2$. Since $u^*_5=0$, $w^*_5=G_+^3(w^*_2)$, and $w^{(m)}_5=G_+^3(w^{(m)}_2)$, using \eqref{eq:u5s2} we obtain
    $$u^{(m)}_2 -u^*_2 = \frac{(-\la_2)^{-m-2}u^{(m)}_2 - c_s(-\mu_2)^{m+2}s^{(m)}_5}{c_u}.$$

    Hence, $u^{(m)}_2 \to u^*_2$ as $m \to \infty$, since $u^{(m)}_2$ and $s^{(m)}_5$ are bounded by \eqref{eq:bound} and \eqref{eq:even}. In addition, since $s^{(m)}_2 \to 0=s^*_2$ as $m \to \infty$, we obtain $w^{(m)}_2 \to w^*_2$, and by the continuity of $G_+$, we conclude that 
    \begin{equation}\label{eq:wk_to_homk}
        w^{(m)}_k \to w^*_k \text{ as } m \to \infty, \qquad \text{for } k=2,3,4,5.
    \end{equation}

    On the other hand, since $y^{(m)}_0=y^{(m)}_q$ and $u^*_0 = u^*_2/\la_2^2$, it follows from \eqref{eq:second_coordinates_per_hom} and \eqref{eq:uksk_finite} that
    $$y^{(m)}_0 - y_0 = - \frac{u^{(m)}_2 - u^*_2}{\la_2} - \mu_2(-\mu_2)^m s^{(m)}_5.$$

    Since $u^{(m)}_2 \to u^*_2$ and $s^{(m)}_5$ is bounded, we conclude that $y^{(m)}_0 \to y_0$ as $m \to \infty$. Moreover, multiplying the expression above by $(-\la_2)^{m+2}$, substituting the expression of $u^{(m)}_2-u^*_2$, and using that $\la_2\mu_2=b^2$, we obtain
    $$(-\la_2)^{m+2}(y^{(m)}_0 - y_0) = -\frac{u^{(m)}_2}{\la_2 c_u} + \left(\frac{c_s \mu_2}{c_u} - \la_2\right) b^{2m+2}s^{(m)}_5.$$
    Since $u^{(m)}_2 \to u^*_2=\la_2^2h$ and $s^{(m)}_5$ is bounded, the right-hand side goes to $-\la_2h/c_u \neq 0$ as $m \to \infty$, so $y^{(m)}_0 \neq y_0$ for every sufficiently large $m$.
    
    It remains to prove the second assertion. Assume that $y_0 \leq 0$. By Lemma \ref{lem:homorbit} one has $\si^\infty_ky_k>0$ for every $k \neq0$. Since $y_k \to \xi_2 < 0$ as $k \to \pm \infty$, there exists $\de>0$ such that $\si^\infty_ky_k \geq \de$ for every $k \neq 0$. By the periodicity of $\si^{(m)}$, it suffices to show that for large enough $m$ it holds that
    $$\si^{(m)}_k y_k^{(m)} \geq \frac{\de}{2} \quad \text{for } 1\leq k\leq q-1.$$

    For $k=1,2,3,4$ we have $\si^{(m)}_k=\si^\infty_k$, and by \eqref{eq:wk_to_homk} we have
    $$y^{(m)}_1 = \pi_2(w^{(m)}_2) \to \pi_2(w^*_2)=y_1,$$
    and $y^{(m)}_k=\pi_1 \circ \La_+(w^{(m)}_k) \to y_k$ for $k = 2,3,4$. Hence, $\si^{(m)}_k y_k^{(m)}\geq \de/2$ for $k=1,2,3,4$. 

   Now let $5\leq k \leq q-1$. Then $k-q\leq -1$, so $\si^{(m)}_k=\si^\infty_{k-q}=\si^\infty_k=-$. Since $u^*_{k-q}= (-\la_2)^{k-q-2}u^*_2$, $s^*_{k-q}=0$, $u^*_k=0$, and $s^*_k=(-\mu_2)^{k-5} \hat h$, it follows from \eqref{eq:second_coordinates_per_hom} and \eqref{eq:uksk_finite} that
\begin{align}
  y^{(m)}_k-y_{k-q}&=-\la_2(-\la_2)^{k-q-2}\,(u_2^{(m)}-u^*_2)-\mu_2(-\mu_2)^{k-5}\,s_5^{(m)},\label{eq:distance_ykq}\\
  y^{(m)}_k-y_k&=-\la_2(-\la_2)^{k-q-2}\,u_2^{(m)}-\mu_2(-\mu_2)^{k-5}\,(s_5^{(m)}-\hat h).\label{eq:distance_ykk}
\end{align}

If $k>\frac q2$, then \eqref{eq:distance_ykq} gives $$|y^{(m)}_k-y_{k-q}|\leq|u_2^{(m)}-u^*_2|+\mu_2^{q/2-4}|s_5^{(m)}|.$$
If $k\leq\frac q2$, then \eqref{eq:distance_ykk} gives $$|y^{(m)}_k-y_k|\leq\la_2^{-q/2}|u_2^{(m)}|+|s_5^{(m)}-\hat h|.$$ 
Note that these bounds do not depend on $k$, and they tend to $0$ as $m\to\infty$ by \eqref{eq:wk_to_homk} since $u^{(m)}_2 \to u^*_2$ and $s^{(m)}_5 \to s^*_5 = \hat h$. Hence, for $m$ large enough, one has $|y^{(m)}_k-y_{k-q}| \leq \de/2$ or $|y^{(m)}_k-y_{k}| \leq \de/2$. Since $y_{k-q}\leq-\de$ and $y_k\leq-\de$, we conclude that $\si^{(m)}_ky^{(m)}_k=-y^{(m)}_k\geq\frac{\de}{2}$, which completes the proof.
\end{proof}

\subsection{Infinitely many conjugacy classes and Cantor sets of discontinuities}\label{sec:conjclasses}

We will use an invariant
$$Z(f) = \min \left\{ n \geq 4 \mid f \text{ has a one-sided periodic point of minimal period } n\right\}.$$ 
We write $Z(f)=\infty$ if there is none and $Z(b)=Z(f_b)$. We consider the period at least $4$ in $Z(f)$ because along $\ka_{3,\mathrm{bif}}$ every map has a one-sided $3$-periodic orbit.

\begin{remark}\label{rem:conj}
    It is easy to see that one-sided periodic orbits are preserved under topological conjugacy, and consequently, $Z$ is an invariant under topological conjugacy.
\end{remark}

\begin{lemma}\label{lem:finite}
For every $N\ge4$ the set $\{b\in I\mid Z(b)\le N\}$ is finite.
\end{lemma}
\begin{proof}
    Fix $N \geq 4$ and let $b \in I$ be such that $Z(b)\leq N$. Then $f_b$ has a one-sided periodic orbit of minimal period $n \in [4,N]$. Such orbit is the formal periodic orbit of some $(n/2)$-periodic sequence $\si \in S^{\Z}$. By Proposition \ref{prop:onesided} such orbit meets $\{x=0\}$. Since its even terms are positive by \eqref{eq:bound}, one of its odd terms $x_{2k+1}$ with $0\leq k< n/2$, vanishes at $b$. Since there are finitely many pairs $(\si,k)$, it suffices to show that each function $b \mapsto x_{2k+1}(b)$ has finitely many zeros in $I$.

    By \cite[Theorem 3.2 and Remark 3.3]{Ou22}, $x_{2k+1}$ is a rational function of $(a,b)$ whose denominator does not vanish on the open set $\{a>b+1\}$, which contains $P_{\SX,1/3}$. Hence, $b \mapsto x_{2k+1}(b)$ is analytic on an open interval containing $[0,b_{3,\mathrm{trap}}] \supset I$. Moreover, this function is not identically zero. Indeed, if $x_{2k+1}(b)=0$, then \eqref{eq:odd} and \eqref{eq:bound} give
    $$(a-b-1)^2=-x_{2k+3}-b^2x_{2k-1}\leq (1+b^2)\zeta_+,$$
    that is, $a^2\leq 2(1+b+b^2)$. This inequality fails at $b=0$, where $a=k_{3,\mathrm{bif}}(0)$ satisfies $a^2=a+1>2$, and hence it fails for every sufficiently small $b>0$. Since the zeros of an analytic function which is not identically zero are isolated, $x_{2k+1}$ has at most finitely many zeros in the compact interval $[0,b_{3,\mathrm{trap}}]$ that contains $I$.
\end{proof}

\begin{thm}\label{thm:infty_values_Z}
    The invariant $Z$ attains infinitely many values on $P_{\SX,1/3}$.
\end{thm}

\begin{proof}
        Since $I_0 \subset I$, by Lemma \ref{lem:finite} it suffices to find infinitely many $b \in I_0$ such that $Z(b)<\infty$. For $m\geq 1$ and $b \in I_0$, set
    $$\Theta_m(b)=\min_{0\leq k<m+5}\si^{(m)}_k\,y^{(m)}_k,$$
    which depends continuously on $b$, and let
    $$\Om_m=\{b \in I_0 \mid \Theta_m(b)=0\}.$$
    By \eqref{eq:Omadm}, \eqref{eq:bound} and Proposition \ref{prop:onesided}, $O_m$ is a one-sided periodic orbit of $f_b$ if and only if $b \in \Om_m$. Since its minimal period is $2(m+5)$ by Remark \ref{rem:period}, we have $Z(b)\leq 2(m+5)$ for every $b \in \Om_m$.

    First, we show that $\Om_m \neq \varnothing$ for every sufficiently large $m$. By Lemma \ref{lem:homorbit}, one has $y_0<0$ at $b=\frac15$ and $y_0>0$ at $b=\frac14$. Since $\si^{(m)}_0=-$, by Lemma \ref{lem:Om} there exists $m_0\geq 1$ such that for every $m \geq m_0$ the following hold:
    \begin{enumerate}
        \item at $b=\frac15$, one has $y^{(m)}_0<0$ and $\si^{(m)}_k\,y^{(m)}_k>0$ for every $k \not\equiv 0 \pmod{m+5}$, so $\Theta_m(\frac15)>0$;
        \item at $b=\frac14$, one has $y^{(m)}_0>0$, so $\Theta_m(\frac14)<0$.
    \end{enumerate}
    By the Intermediate Value Theorem, $\Theta_m$ vanishes at some point of $(\frac15,\frac14)$, that is, $\Om_m\neq\varnothing$ for every $m \geq m_0$.

    Next, we show that every $b \in I_0$ belongs to $\Om_m$ for at most finitely many $m$. Suppose, by contradiction, that $b \in \Om_m$ for infinitely many $m$. For these $m$, $O_m$ is a periodic orbit of $f_b$, so $y^{(m)}_0\leq 0$, and since $y^{(m)}_0\to y_0$, we get $y_0\leq 0$. Then, by Lemma \ref{lem:Om}, for $m$ large enough the only odd terms of $O_m$ that can vanish are the $y^{(m)}_k$ with $k \equiv 0 \pmod{m+5}$. Since $\Theta_m(b)=0$, we obtain $y^{(m)}_0=0$ for infinitely many $m$, and consequently $y_0=0$. This contradicts the fact that $y^{(m)}_0\neq y_0$ for every sufficiently large $m$.

   Since the nonempty sets $\Om_m$, with $m\geq m_0$, cover each $b \in I_0$ at most finitely many times, $Z$ is finite on an infinite subset of $I_0 \subset I$, and since by Lemma \ref{lem:finite} each value of $Z$ is attained at only finitely many parameters $b \in I$, it follows that $Z$ attains infinitely many values on $I$.
\end{proof}

As a consequence of Theorem \ref{thm:infty_values_Z} and Remark \ref{rem:conj} we obtain the following corollary.

\begin{cor}\label{cor:conjugacy}
    The maps $f_{a,b}$, with $(a,b) \in P_{\SX,1/3}$, belong to infinitely many topological conjugacy classes.
\end{cor}

Finally, we construct one-parameter families of Lozi maps whose prime end rotation number is discontinuous exactly on a Cantor set.

\begin{thm}\label{thm:cantor}
    For every $c\in[0,1)$ there exist a Cantor set $K\subset[0,1]$ of Lebesgue measure $c$ and a smooth one-parameter subfamily $(f_t)_{t\in[0,1]}$ of Lozi maps such that $\rho(\mathcal{X}_t)=\frac13$ for $t\in K$ and $\rho(\mathcal{X}_t)=\frac12$ for $t\notin K$, where $\mathcal{X}_t$ is the spinning attractor of $f_t$. Moreover, $K$ can be taken so that the maps $f_t$ with $t\in K$ belong to infinitely many topological conjugacy classes.
\end{thm}

\begin{proof}
By Theorem~\ref{thm_b_quarter}, the arc of $\kappa_{3,\mathrm{bif}}$ with $b\in I_0$ is contained in $P_{\mathcal X,1/3}$, and by the proof of Corollary~\ref{cor:hausdorff-discontinuity} the parameters $(a,b)$ with $b\in I_0$ and $b+1<a<k_{3,\mathrm{bif}}(b)$ belong to $P_{\mathcal X,1/2}$. Hence, given a Cantor set $K'\subset I_0$, one can construct a smooth curve $b\mapsto\bigl(a(b),b\bigr)$, $b\in I_0$, contained in $P_{\mathcal X,1/2}\cup P_{\mathcal X,1/3}$ that intersects $P_{\mathcal X,1/3}$ exactly for the parameters $b\in K'$. That is, this curve meets the arc for $b\in K'$ and is slightly pushed to the left of it into $P_{\mathcal X,1/2}$ otherwise. By Theorems~\ref{thm:local-structure-third} and~\ref{thm:local-structure-half}, along this curve the rotation number of the spinning attractor is $\tfrac13$ for $b\in K'$ and $\tfrac12$ for $b\notin K'$.

Given an arbitrary Cantor set $K\subset[0,1]$ one can easily transport it to $I_0$ by an affine bijection $h\colon [0,1] \to [\tfrac15,\tfrac14]$. Taking $K'=h(K)$ and letting $f_t$ be the map of the curve constructed above with $b=h(t)$, we get $\rho(\mathcal X_t)=\tfrac13$ for $t\in K$ and $\rho(\mathcal X_t)=\tfrac12$ for $t\notin K$. Since $K$ has empty interior, the discontinuities of $t\mapsto\rho(\mathcal X_t)$ are exactly the points of $K$.

It remains to see that $K$ can be taken with Lebesgue measure $c$ and so that the maps $f_t$ with $t\in K$ belong to infinitely many conjugacy classes. By the proof of Theorem~\ref{thm:infty_values_Z}, Lemma~\ref{lem:finite} and Remark~\ref{rem:conj}, there is a sequence $(b_n)_{n\in\N}$ in $I_0$ such that the maps $f_{b_n}$ are pairwise not topologically conjugate. Up to passing to a subsequence, we can assume that $(b_n)_{n\in\N}$ is monotone, and in particular, it converges to some $b_\infty\in I_0$. Let $t_n=h^{-1}(b_n)$ and $t_\infty=h^{-1}(b_\infty)$. Since $h$ is an affine bijection, the sequence $(t_n)_{n\in\N}$ is also monotone and converges to $t_\infty$. 

Let $K_0\subset[0,1]$ be a Cantor set of Lebesgue measure $c$. In the worst case scenario, neither $t_\infty$ nor any of the points $t_n$ belong to $K_0$. Since $\{t_n\}_{n\in\N}$ is discrete, we can take pairwise disjoint closed intervals $J_n\subset[0,1]$ with $t_n\in J_n$, and Cantor sets $K_n\subset J_n$ of Lebesgue measure zero with $t_n\in K_n$. By construction, we have that 
$\{t_\infty\}\cup\bigcup_{n\in\N}K_n$ is a compact set of zero Lebesgue measure with empty interior. Moreover, it has no isolated points, and therefore it is also a Cantor set. Therefore, the set
\[
  K=K_0\cup\{t_\infty\}\cup\bigcup_{n\in\N}K_n
\]
is a union of two Cantor sets with Lebesgue measure exactly $c$ that contains every $t_n$, which completes the proof.
\end{proof}

\appendix
\allowdisplaybreaks
\section{Computations for the renormalization model}\label{app:model}
In this appendix we prove Proposition~\ref{prop:WS-plus}, Lemma~\ref{lem:het-point}, Proposition~\ref{prop:het} and Lemma~\ref{lem:graph-transf-lines-A}, with the notation of Sections~\ref{sec_Lozifamily} and \ref{subsec:graph-transformations}.

\subsection{The stable and unstable manifolds and the heteroclinic point}\label{app:proof-WS}\label{app:proof-het-point}\label{app:proof-het}

\begin{proof}[Proof of Proposition~\ref{prop:WS-plus}]
\medskip
\textit{Step 1: the inclusions.} We only prove the inclusions $W^s_0(z_+) \subset FW^s_+$ and $W^u_0(z_+) \subset FW^u_+$; the proof at $z_-$ is the same, with the neighborhood below taken inside $\{x<0\}\cap\{y<0\}$.

Since $\zeta_+>0$, we may choose a small open parallelogram $V\subset\{x>0\}\cap\{y>0\}$ centred at $z_+$ and spanned by the two eigendirections of $\Lambda_+$. Restricted to $V$ we have $f=\Lambda_+$, and also $f^{-1}=\Lambda_+^{-1}$.\break For any $z \in \mathbb R^2$, there exists values $\alpha, \beta \in \R$ such that $z-z_+=\alpha\,(-\la,1)+\beta\,(-\mu,1)$. Thus, we obtain
\[
  \Lambda_+^{\,n}(z)-z_+=(-\la)^n\alpha\,(-\la,1)+(-\mu)^n\beta\,(-\mu,1)\;,
  \qquad\forall\;  n\in\Z.
\]
Since $\la>1>\mu>0$, any point $z \in V$ satisfies the following properties:
\begin{itemize}
    \item the forward orbit of $z$ stays in $V$ if and only if $\alpha=0$;
    \item the backward orbit of $z$ stays in $V$ if and only if $\beta=0$.
\end{itemize}
In both cases the orbit converges to $z_+$. Therefore $FW^s_+\cap V\subset W^s(z_+)$ and $FW^u_+\cap V\subset W^u(z_+)$. Both are nondegenerate line segments through $z_+$, so by maximality they are contained in $W^s_0(z_+)$ and $W^u_0(z_+)$, respectively. In particular $W^s_0(z_+)$ is a line segment containing two distinct points of the line $FW^s_+$, whence $W^s_0(z_+)\subset FW^s_+$; and likewise $W^u_0(z_+)\subset FW^u_+$.

\medskip
\textit{Step 2: characterization of $W^s_0(z_+)$.} Let $s_0=\frac{\zeta_+\la}{b}$ and $s_1=-\frac{\zeta_+\la^2}{b^2}$, and put $\Sigma=FW^s_+([s_1,s_0])$. 

Using
$v_\infty=\zeta_+\bigl(1+\frac\la b\bigr)$, a direct computation gives $FW^s_+(s_0)=(0,v_\infty)$ and $\pi_1\bigl(FW^s_+(s_1)\bigr)=v_\infty$. Since $\pi_1\circ FW^s_+$ is strictly decreasing and $s_1<0<s_0$, the segment $\Sigma$ is exactly the set of points of $FW^s_+$ whose first coordinate lies in $[0,v_\infty]$, and $z_+=FW^s_+(0)$ lies in its interior. As $\Sigma\subset\{x\ge0\}$, we have $f|_\Sigma=\Lambda_+|_\Sigma$; and $-\mu s_1=s_0$ gives $f\bigl(FW^s_+(s_1)\bigr)=(0,v_\infty)$, so the endpoints of $\Sigma$ are $(0,v_\infty)$ and $f^{-1}(0,v_\infty)$, as in the statement.

Since $-\mu s_0=-\zeta_+$ and
\(
  -\zeta_+-s_1=\frac{(\la-1)(\la-b)^2}{b^2(\la+1)}>0 ,
\)
we have $s_1<-\zeta_+<0<s_0$, so $$f(\Sigma)=FW^s_+([-\zeta_+,s_0])\subset\Sigma.$$ Consequently,  $f^n\bigl(FW^s_+(s)\bigr)=FW^s_+\bigl((-\mu)^n s\bigr)$ for every $s\in[s_1,s_0]$ and every $n\ge0$, and this converges to $z_+$, because $0<\mu<1$. Thus $\Sigma$ is a line segment of $W^s(z_+)$ containing $z_+$, so $\Sigma\subseteq W^s_0(z_+)$.

Consequently, by Step 1 we may write $W^s_0(z_+)=FW^s_+(I)$ for some interval $I\supseteq[s_1,s_0]$, and we suppose by contradiction that $I\neq[s_1,s_0]$. We claim first that $I$ contains some $s^*>s_0$. If it did not, then $FW^s_+(I)\subset\{x\ge0\}$, so $f\bigl(FW^s_+(I)\bigr)=FW^s_+(-\mu I)$ would be a  segment of $W^s(z_+)$ containing $z_+$, and maximality of $W^s_0(z_+)$ would then give us $-\mu I\subset I$. Choosing $s'\in I\setminus[s_1,s_0]$, necessarily $s'<s_1$,\break and then $-\mu s'>-\mu s_1=s_0$ would belong to $I$, a contradiction.

So let $s^*>s_0$ with $FW^s_+([0,s^*])\subset W^s_0(z_+)$. This arc meets the critical locus exactly at the interior point $FW^s_+(s_0)=(0,v_\infty)$, so
\[
  f\bigl(FW^s_+([0,s^*])\bigr)
  =\Lambda_+\bigl(FW^s_+([0,s_0])\bigr)\ \cup\ \Lambda_-\bigl(FW^s_+([s_0,s^*])\bigr)
\]
is a union of two segments meeting at $f(0,v_\infty)$, with directions $(-\mu,1)$ and $D\Lambda_-(-\mu,1)$. Since these directions are not parallel, no neighbourhood of $f(0,v_\infty)$ in $f\bigl(FW^s_+([0,s^*])\bigr)$ is contained in a line. Both $\Sigma$ and $f\bigl(FW^s_+([0,s^*])\bigr)$ are arcs of $W^s(z_+)$ containing $f(0,v_\infty)$ in their interior, so they coincide near that point. This contradicts the fact that $\Sigma$ is a straight segment. Therefore $W^s_0(z_+)=\Sigma$.

\medskip
\textit{Step 3: characterization of $W^u_0(z_-)$.} The argument is similar to the one in Step 2, and it is shorter. Let $R=FW^u_-\bigl((-\infty,1]\bigr)$. Since $\pi_2\circ FW^u_-(t)=-1+t$, the half-line $R$ is the set of points of $FW^u_-$ with nonpositive second coordinate, its endpoint is $FW^u_-(1)=(u_\infty,0)$, and $z_-=FW^u_-(0)$ lies in its interior. For $t\le1$ we have $\pi_1\circ FW^u_-\bigl(\frac t\la\bigr)=t-1\le0$, so we get
$$f\bigl(FW^u_-(t/\la)\bigr)=\Lambda_-\bigl(FW^u_-(t/\la)\bigr)=FW^u_-(t)$$ 
and therefore $f^{-1}\bigl(FW^u_-(t)\bigr)=FW^u_-\bigl(t/\la\bigr)$. In particular $f^{-1}(R)\subset R$ and, since $\la>1$, for $t\le1 $ holds 
$$f^{-n}\bigl(FW^u_-(t)\bigr)=FW^u_-\bigl(t/{\la^n}\bigr)\xrightarrow{\ n\to \infty\ } z_-.$$ 
Hence $R\subseteq W^u_0(z_-)$.

By Step 1 we may write $W^u_0(z_-)=FW^u_-(I')$ with $I'\supseteq(-\infty,1]$. Since $R$ is already unbounded on the left, $I'\neq(-\infty,1]$ means that $I'$ contains some $t^*>1$, so no preliminary reduction is needed here. The arc $FW^u_-([0,t^*])$ meets the break locus $\{y=0\}$ of $f^{-1}$ exactly at the interior point $FW^u_-(1)=(u_\infty,0)$, so
\[
  f^{-1}\bigl(FW^u_-([0,t^*])\bigr)
  =\Lambda_-^{-1}\bigl(FW^u_-([0,1])\bigr)\ \cup\ \Lambda_+^{-1}\bigl(FW^u_-([1,t^*])\bigr)
\]
is a union of two segments meeting at $f^{-1}(u_\infty,0)=FW^u_-\bigl(\frac1\la\bigr)$, with directions $(\la,1)$, fixed up to the factor $\frac1\la$ by $D\Lambda_-^{-1}$, and $D\Lambda_+^{-1}(\la,1)=\bigl(1,-\frac{\la+a}{b}\bigr)$. Using $\la^2+b=a\la$, the determinant of these two vectors is $-\frac{\la^2+a\la+b}{b}=-\frac{2a\la}{b}\neq0$, so the union has a genuine corner at $FW^u_-\bigl(\frac1\la\bigr)$, a point interior to the straight arc $R$ because $0<\frac1\la<1$. As in Step 2, this leads to a contradiction. Thus, $W^u_0(z_-)=R$.
\end{proof}

\begin{proof}[Proof of Lemma~\ref{lem:het-point}]
The curve $FW^u_-$ has slope $\frac{1}{\la}$ and $FW^s_+$ has a vertical slope $-\frac{b}{\la}$. Thus, since $\frac{b}{\la}\cdot\frac{1}{\la} = \frac{b}{\la^2} < 1$, the intersection point between $FW^u_-$ and $FW^s_+$ exists and is unique.

We verify that the intersection point is $(\nu,-\nu)$. First, observe that $(\nu,-\nu) \in FW^u_-$. Next, by \eqref{eq:zeta-nu},
\begin{align*}
    \nu - \zeta_+ = \nu\Bigl(1 - \frac{\la-b}{\la+b}\Bigr)
             = \frac{2b\,\nu}{\la+b}
             = \frac{2b(\la-1)}{(\la+1)(\la+b)}, \\
             -\nu - \zeta_+ = -\nu\Bigl(1 + \frac{\la-b}{\la+b}\Bigr)
              = -\frac{2\la\,\nu}{\la+b}
              = -\frac{2\la(\la-1)}{(\la+1)(\la+b)},
\end{align*}
which proves the formulas in (2). In particular, the offsets satisfy $\Delta_x = -\frac{b}{\la}\,\Delta_y$, i.e., the point $(\nu,-\nu) = z_+ + \Delta_y\,\bigl(-\frac{b}{\la},\,1\bigr)$ lies on the line through $z_+$ with direction $(-\mu, 1)$, which is exactly $FW^s_+$. Hence $(\nu,-\nu)$ is the intersection point between $FW^u_-$ and $FW^s_+$.

The intersection point lies in the fourth quadrant because $\la > 1$ gives $\nu > 0 > -\nu$.

Finally, since $-\nu < 0$, we have that $(\nu,-\nu) \in FW^u_- \cap \{y \leq 0\} = W^u_0(z_-)$. Thus proving (1).
\end{proof}

\begin{proof}[Proof of Proposition~\ref{prop:het}]
Since $W^u_0(z_-) \subset FW^u_-$ and $W^s_0(z_+) \subset FW^s_+$, Lemma~\ref{lem:het-point} shows that the only possible point of $W^u_0(z_-) \cap W^s_0(z_+)$ is $(\nu,-\nu)$, and that $(\nu,-\nu) \in W^u_0(z_-)$ unconditionally. Hence the geometric condition in the statement of the proposition reduces to $(\nu,-\nu) \in W^s_0(z_+)$.

We first prove \eqref{eq:het-t0}. Since $\nu > 0$, we have $f(\nu,-\nu) = \Lambda_+(\nu,-\nu)$. Now, since $(\nu,-\nu) \in FW^s_+$ with $x$-offset $\Delta_x$ from $z_+$, and $\Lambda_+$ multiplies offsets along $FW^s_+$ by the eigenvalue $-\mu$, we conclude that the $x$-offset of $f(\nu,-\nu)$ is $-\mu\,\Delta_x$. By factorizing $\la^2 - b\la - 2b^2 = (\la - 2b)(\la + b),$ we compute
\[
\pi_1 \circ f(\nu,-\nu)
  = \zeta_+ - \mu\,\Delta_x
  = \frac{\la-1}{(\la+1)(\la+b)}\Bigl[(\la - b) - \frac{2b^2}{\la}\Bigr]
  = \frac{(\la-1)(\la-2b)}{\la(\la+1)}.
\]

Suppose that $b > 0$. By Proposition~\ref{prop:WS-plus}, we know that $W^s_0(z_+)$ consists exactly of the points of $FW^s_+$ whose $x$-coordinate belongs to $\bigl[0, \zeta_+\Bigl(1 + \frac{\la}{b}\Bigr)\bigr]$. Since $\nu > 0$, we obtain
\[
(\nu,-\nu) \in W^s_0(z_+)
\iff \nu \leq  \zeta_+\Bigl(1 + \frac{\la}{b}\Bigr)
\iff \Delta_x \leq \frac{\la}{b}\,\zeta_+.
\]
Recalling that $\frac{\la}{b}\,\zeta_+  = \frac{\la(\la-1)(\la-b)}{b(\la+1)(\la+b)}$ and using the factorization above again,
\[
\frac{\la}{b}\,\zeta_+ - \Delta_x
  = \frac{\la-1}{(\la+1)(\la+b)}\Bigl[\frac{\la(\la-b)}{b} - 2b\Bigr]
  = \frac{(\la-1)(\la^2 - b\la - 2b^2)}{b(\la+1)(\la+b)}
  = \frac{(\la-1)(\la-2b)}{b(\la+1)}.
\] Consequently, the sign of
$\frac{\la}{b}\,\zeta_+ - \Delta_x$ and the sign of $\pi_1 \circ f(\nu,-\nu)$ both agree with the sign of $\la - 2b$. Therefore
\[
(\nu,-\nu) \in W^s_0(z_+) \text{ and } \pi_1 \circ f(\nu,-\nu) > 0
\iff  \la > 2b
\iff a > k_{\mathrm{het}}(b),
\]
the last equivalence being Lemma~\ref{lem:khet}. This completes the proof.
\end{proof}

\subsection{Graph transformations}\label{app:proof-gt}

\begin{proof}[Proof of Lemma~\ref{lem:graph-transf-lines-A}] \textit{Item (1):}
Note that $\omega_-:=\omega \cap \{y\leq0\}$ is a vertical line segment joining a point $q_0 \in \{y=0\}$ to a point $q_B \in E_A^B$. Since $E_A^B\subset \{y<0\}$ is contained in the unstable direction $W_0^u(z_-)$, we have $$f^{-1}(E_A^B) = \La_-^{-1}(E_A^B) \subset E_A^B.$$ Consequently, $\La_-^{-1}(q_B)$ lies on $E_A^B$ in between the points $z_-$ and $q_B$.

On the other hand, note that $f^{-1}(q_0) = \La_-^{-1}(q_0) \in \{x=0\}$. Thus, two possibilities arise. The point $f^{-1}(q_0)$ lies in the vertical $\{x=0\}$ either above or below the intersection point between $f(Y_-)$ and $\{x=0\}$. Now we prove that only the first case holds.

If we denote $q_0 = (u,0)$, we have $\La_-^{-1}(q_0) = (0,w)$ with $$
w = \frac{a-b-1-u}{b}.
$$
By direct computation, we know that $FW^s_+$ intersects the horizontal $\{y=0\}$ at the point $(\frac{(\lambda-1)(\lambda-b)}{\lambda(\lambda+1)}, 0)$. Since $q_0 \in A$ and $E^R_A = \beta_1$ lies on $FW^s_+$, we have $u \le \frac{(\lambda-1)(\lambda-b)}{\lambda(\lambda+1)}$. As $a-b-1 = \frac{(\lambda-1)(\lambda-b)}{\lambda}$, we get
\[
w \;\ge\; \frac{(\lambda-1)(\lambda-b)}{b(\lambda+1)}.
\]
On the other hand, $f(Y_-)$ is the ray through $f(p)$ with slope $-\frac1a$, so it meets $\{x=0\}$ at height
\[
\nu_0 + \frac{\nu_1}{a}
\;=\; \frac{(\lambda-1)(\lambda^2+\lambda-b)}{(\lambda+1)(\lambda^2+b)}.
\]
A direct computation gives
\[
\frac{(\lambda-1)(\lambda-b)}{b(\lambda+1)} - \left(\nu_0 + \frac{\nu_1}{a}\right)
\;=\; \frac{(\lambda-1)\,\lambda^2\,(\lambda-2b)}{b(\lambda+1)(\lambda^2+b)}
\;>\; 0,
\]
because $\lambda > 2b$ when $(a,b) \in P_{\mathrm{het}}$
(Lemma~\ref{lem:khet}). This proves the $(0,w)$ lies strictly above the intersection point between $f(Y_-)$ and $\{x=0\}$. Therefore $\Gamma_-(\omega)= \Lambda_-^{-1}(\omega_-)$ is a regular vertical segment joining $E^B_A$ to a point strictly above $E^T_A$ while remaining disjoint from $E^L_A$ and $E^R_A$. In other words,  $\Gamma_-(\omega)\cap A$ is a regular vertical line segment with joining $E^T_A$ and $E^B_A$.

Finally, let $\omega \prec \omega'$ with bottom endpoints $q_B, q_B' \in E^B_A$. Recall that $E^B_A$ is contained in $FW^u_-$. Since the unstable multiplier of the fixed point $z_-$ is positive, we have the ordering $\Lambda_-^{-1}(q_B)< \Lambda_-^{-1}(q_B')$ along the segment $FW^u_-$. Since  $\Lambda_-^{-1}(\omega)$ and $\Lambda_-^{-1}(\omega')$ are disjoint, we conclude that $\Lambda_-^{-1}(\omega) < \Lambda_-^{-1}(\omega')$.

\textit{Item (2):} 
Note that $\omega$ intersects $f(Y_+)$ at a single point $q_Y \in f(Y_+) \cap \omega$, and has an endpoint $q_T \in E_A^T \subset f(Y_-)$. Let $\omega_+$ be the segment along $\omega$ joining $q_Y$ to $q_T$. Observe that $\Lambda_+^{-1}(\omega_+)$ is a vertical line segment joining $Y_+$ to $Y_-$. Since $\Lambda_+^{-1}(\omega_+) = \Gamma_+(\omega) \cap A$, we conclude the first affirmation.

It remains to check that $\Gamma_+$ is decreasing with respect to $\prec$. Let $\omega \prec \omega'$, with upper endpoints $q_T, q_T' \in E^T_A$. Note that $\pi_1(q_T) < \pi_1(q_T')$. The ray $f(Y_-)$ is a regular horizontal curve with a negative slope of $-\frac1a$, which implies that  $\pi_2(q_T) > \pi_2(q_T')$. Using $\pi_1 \circ \La_+^{-1} = \pi_2$, the endpoints on $E^B_{\hat{C}}$ satisfy
\[
\pi_1\bigl(\La_+^{-1}(q_T)\bigr) = \pi_2(q_T) \;>\; \pi_2(q_T')
= \pi_1\bigl(\La_+^{-1}(q_T')\bigr).
\]
Since  $\Lambda_+^{-1}(\omega)$ and $\Lambda_+^{-1}(\omega')$ are disjoint, we conclude that $\Lambda_+^{-1}(\omega) > \Lambda_+^{-1}(\omega')$.

\textit{Item (3):}
We recall that $z_- = (\zeta_-,\zeta_-)$ and that $FW^u_-$ is the graph of $h_-(x) = \frac1\lambda(x-\zeta_-)+\zeta_-$. If $q = (x,h_-(x)) \in FW^u_-$, then $\pi_2\bigl(\La_-(q)\bigr) = x$, and since $FW^u_-$ is $\La_-$-invariant we get $\La_-(q) = (X,h_-(X))$ with $h_-(X) = x$, that is, $X - \zeta_- = \lambda(x-\zeta_-)$. Hence $\La_-^{-1}$ contracts $FW^u_-$ towards $z_-$ by the exact factor $\frac1\lambda$, which is the first identity, the bottom endpoint of $\Gamma_-(\omega) \cap A$ being $\La_-^{-1}(q_B)$ by the proof of item (1).
 
For the slopes, write $\omega$ as the vertical curve $x = \omega(y)$ with $\omega' \equiv k_\omega$. Using the expression $\La_-^{-1}(X,Y) = \bigl(Y, \frac{aY+a-b-1-X}{b}\bigr)$, the image of the point $(\omega(y),y)$ is given by \(\Bigl(y,\ \frac{ay + a-b-1-\omega(y)}{b}\Bigr),\) so the image is the vertical curve of slope\( k_{\Gamma_-(\omega)} = \frac{b}{a - k_\omega}. \)
The two fixed points of $k \mapsto \frac{b}{a-k}$ are the roots $\lambda$ and $\frac{b}{\lambda}$ of $k^2 - ak + b = 0$, the latter being the slope of $FW^s_-$. Since $\omega$ is regular we have $|k_\omega| \le \frac{b}{\lambda}$, hence $a - k_\omega \ge a - \frac{b}{\lambda} = \lambda$ and
\[
\Bigl| \frac{b}{a-k_\omega} - \frac{b}{\lambda} \Bigr|
= \frac{b}{\lambda\,(a-k_\omega)} \Bigl| k_\omega - \frac{b}{\lambda} \Bigr|
\le \frac{b}{\lambda^2} \Bigl| k_\omega - \frac{b}{\lambda} \Bigr| .
\qedhere
\]
\end{proof}
\section{Sign analysis of the polynomials \texorpdfstring{$\phi$}{phi} and \texorpdfstring{$\psi$}{psi}}\label{app:signs}

In this appendix we carry out the sign analysis of the polynomials $\phi$ and $\psi$ introduced in Section~\ref{sec:C2}, and we prove Theorems~\ref{thm:C2-renormalizable}, \ref{thm_3trapcurve} and \ref{thm_b_quarter}.

Theorems~\ref{thm:C2-renormalizable} and~\ref{thm_3trapcurve} are proved using the same argument presented in the next lemma, applied to $\phi$ and to $\psi$.

\begin{lemma}\label{lem:curve}
Let $F(\la,b)$ be a real polynomial, let $k\ge0$ be an integer, and put $\wt F(\la,b)=\la^{-k}F(\la,b)$. Let $\la_0>1$ and $0<b_0\le\tfrac12$. Assume that
\begin{enumerate}
\item[(i)] $\dfrac{\partial\wt F}{\partial\la}>0$ on $P_{\textup{het}}^\la\cap\{\la\le\la_0,\ b\le b_0\}$;
\item[(ii)] $\dfrac{\partial F}{\partial b}>0$ on $P_{\textup{het}}^\la\cap\{\la\le\la_0\}$;
\item[(iii)] $F(\la_0,0)=0$, and $F(\la,b)\ge0$ for every $(\la,b)\in P_{\textup{het}}^\la$ with $\la\ge\la_0$;
\item[(iv)] $F(1,b_0)=0$, and $F(1,b)<0$ for every $0\le b<b_0$.
\end{enumerate}
Then there exists a decreasing analytic bijection $\la_*\colon[0,b_0)\to(1,\la_0]$ such that, for every $(\la,b)\in P_{\textup{het}}^\la$, the following holds
\begin{align*}
  F(\la,b)<0 \iff 0\le b<b_0 \quad \textup{and}\quad 1<\la<\la_*(b).
\end{align*}
\end{lemma}

\begin{proof}
Recall that $P_{\textup{het}}^\la$ is the set of $(\la,b)$ with $\la>\max\{1,2b\}$ and $0\le b\le1$. Since $b_0\le\tfrac12$, it contains every $(\la,b)$ with $\la>1$ and $0\le b\le b_0$, and if $(\la,b)\in P_{\textup{het}}^\la$, then $(\la,b')\in P_{\textup{het}}^\la$ for every $0\le b'\le b$. By (iv), the constant $b_0$ satisfies $F(1,b_0)=0$ and $F(1,b)<0$ for every $0\le b<b_0$. Note also that, by (iii), we have $F(\la_0,0)=0$, and therefore (ii) gives
\begin{align*}
    F(\la_0,b)>0\qquad\text{for every }0<b\leq b_0 .
\end{align*}

We first construct the curve $\la_*$. Fix $0<b<b_0$. Since the sign of $\wt F$ coincides with the sign of $F$, we have $\wt F(1,b)<0$ and $\wt F(\la_0,b)>0$, so the Intermediate Value Theorem provides some $\la\in(1,\la_0)$ with $\wt F(\la,b)=0$. Since $b<b_0$, hypothesis (i) shows that $\la\mapsto\wt F(\la,b)$ is strictly increasing on $[1,\la_0]$, so such a $\la$ is unique; we call it $\la_*(b)$. We extend $\la_*$ to a function on the interval $[0,b_0)$ by setting $\la_*(0)=\la_0$. Note that the function $\la_*$ is characterized by
\begin{align*}
    \wt F\left(\la_*(b),b\right)=0,\qquad \la_*(b)\in\left(1,\la_0\right].
\end{align*}
Since $\wt F$ is analytic on $\{\la>0\}$ and $\tfrac{\partial\wt F}{\partial\la}>0$ on $(1,\la_0]\times[0,b_0]$ by (i), the Implicit Function Theorem applies at every point of the graph of $\la_*$, including the endpoint $(\la_0,0)$, and shows that $\la_*$ is analytic on $[0,b_0)$ with
\begin{align*}
    \la_*'(b)=-\frac{\dfrac{\partial\wt F}{\partial b}\left(\la_*(b),b\right)}
    {\dfrac{\partial\wt F}{\partial\la}\left(\la_*(b),b\right)} .
\end{align*}
The denominator is positive by (i), and the numerator is positive because $\tfrac{\partial\wt F}{\partial b}=\la^{-k}\tfrac{\partial F}{\partial b}>0$ by (ii). Hence $\la_*'<0$. In particular, $\la_*(b)$ has a limit $L\ge1$ as $b\to b_0$, and $\wt F(L,b_0)=0$ by continuity. Since $\wt F(1,b_0)=0$ and $\la\mapsto\wt F(\la,b_0)$ is strictly increasing on $[1,\la_0]$ by (i), we get $L=1$, so $\la_*$ is a decreasing analytic bijection from $[0,b_0)$ onto $(1,\la_0]$.

We now prove the stated equivalence, distinguishing three cases according to the position of $(\la,b)\in P_{\textup{het}}^\la$.

Suppose first that $b\geq b_0$. Since $\wt F(1,b_0)=0$ and $\la\mapsto\wt F(\la,b_0)$ is strictly increasing on $[1,\la_0]$ by (i), we get $F(\la,b_0)>0$ for every $1<\la\leq\la_0$, and therefore $F(\la,b)\geq F(\la,b_0)>0$ by (ii); and $F(\la,b)\geq0$ for $\la\geq\la_0$ by (iii). Hence $F(\la,b)\geq0$ for any $(\la,b)\in P_{\textup{het}}^\la$ with $b\geq b_0$.

Suppose next that $0\leq b<b_0$ and $\la\geq\la_0$. By (iii) we have $F(\la,b)\geq0$.

Now, suppose that $0\leq b<b_0$ and $1<\la<\la_0$. In this range $\la\mapsto\wt F(\la,b)$ is strictly increasing and vanishes exactly at $\la_*(b)$, so
\begin{align*}
    \wt F(\la,b)<0\iff1<\la<\la_*(b).
\end{align*}
Combining the three cases and recalling that the sign of $\wt F$ coincides with the sign of $F$, we conclude that $F(\la,b)<0$ if and only if $0\leq b<b_0$ and $1<\la<\la_*(b)$.
\end{proof}
\subsection{The polynomial \texorpdfstring{$\phi$}{phi} and the proof of Theorem \texorpdfstring{\ref{thm:C2-renormalizable}}{3.2}}\label{sec:estimatephi}\label{sec:monotonicityphi}\label{sec:C2-renormalizable}

We first study the sign of $\phi$ on distinguished subsets of $P_{\textup{het}}^\la$: the region $\{\la\geq2\}$, and the segments $\{b=0\}$ and $\{\la=1\}$.

\begin{lemma}[\textbf{Region $\boldsymbol{\{\la\geq2\}}$}]\label{lem:f-positive-large-lambda}
If $\la\geq2$ and $0\leq b\leq1$, then $\phi(\la,b)>0$.
\end{lemma}

\begin{proof}
Substituting $\la=t+2$, the polynomial $\phi$ becomes a polynomial of degree $8$ in $t$,
\begin{align*}
    \wt\phi(t,b)=\sum_{n=0}^{8}c_nt^n&=t^8+(16-2b)t^7+(2b^2-24b+110)t^6\\
    &\quad+(16b^2-116b+424)t^5+(8b^3+40b^2-284b+1000)t^4\\
    &\quad+(60b^3+8b^2-352b+1472)t^3\\
    &\quad+(4b^4+164b^3-114b^2-160b+1312)t^2\\
    &\quad+(16b^4+196b^3-168b^2+64b+640)t\\
    &\quad+14b^4+88b^3-72b^2+64b+128 .
\end{align*}
We claim that every coefficient is positive for $0\leq b\leq1$. Indeed, discarding the monomials with positive coefficients and estimating the remaining quadratic polynomials on $[0,1]$, we obtain
\begin{align*}
    c_0&=128+64b-72b^2+88b^3+14b^4\geq128+64b-72b^2\geq120,\\
    c_1&=640+64b-168b^2+196b^3+16b^4\geq640+64b-168b^2\geq536,\\
    c_2&=1312-160b-114b^2+164b^3+4b^4\geq1312-160b-114b^2\geq1038,\\
    c_3&=1472-352b+8b^2+60b^3\geq1472-352b\geq1120,\\
    c_4&=1000-284b+40b^2+8b^3\geq1000-284b\geq716,\\
    c_5&=424-116b+16b^2\geq424-116b\geq308,\\
    c_6&=110-24b+2b^2\geq110-24b\geq86,\\
    c_7&=16-2b\geq14,\\
    c_8&=1 .
\end{align*}
Hence $\wt\phi(t,b)>0$ for every $t\geq0$ and every $0\leq b\leq1$. Since $\la\geq2$ corresponds to $t\geq0$, we conclude that $\phi(\la,b)>0$ for every $\la\geq2$ and every $0\leq b\leq1$.
\end{proof}

The case $b=0$, which corresponds to the tent-like degeneration of the Lozi family, is especially simple, and serves as the comparison point from which the whole renormalizable region is described.

\begin{lemma}[\textbf{Segment $\boldsymbol{\{b=0\}}$}]\label{lem:f-tent}
If $b=0$, then $\phi(\la,0)=\left(\la^2-2\right)\la^6$. In particular, for $\la\geq1$,
\begin{enumerate}
    \item $\phi(\la,0)<0$ when $\la<\sqrt2$;
    \item $\phi(\la,0)=0$ when $\la=\sqrt2$;
    \item $\phi(\la,0)>0$ when $\la>\sqrt2$.
\end{enumerate}
\end{lemma}

\begin{proof}
Setting $b=0$ in the definition of $\phi$ leaves only the two monomials $\la^8-2\la^6$.
\end{proof}

The following lemma gives the constant $b_{2,\mathrm{re}}$ from Section \ref{sec:c2_criteria} which is mentioned in Theorem~\ref{thm:C2-renormalizable}.

\begin{lemma}[\textbf{Segment $\boldsymbol{\{\lambda=1\}}$}]\label{lem:f-lambda1}
There exists a unique $b_{0}\in(0,1)$ with $\phi(1,b_{0})=0$; it satisfies
$b_{0}\in\left(\tfrac13,\tfrac25\right)$, and numerically $b_{0}=0.374881\ldots$. Moreover, $\phi(1,\cdot)$ changes sign exactly at $b_{0}$:
\[
    \phi(1,b)<0 \quad\text{for } 0\leq b<b_{0},
    \qquad\text{and}\qquad
    \phi(1,b)>0 \quad\text{for } b_{0}<b\leq 1 .
\]
\end{lemma}

\begin{proof}
Evaluating $\phi$ at $\la=1$ gives $\phi(1,b)=2b^4+4b^3+2b-1$. Since
\begin{align*}
    \frac{\partial\phi(1,b)}{\partial b}=8b^3+12b^2+2>0
\end{align*}
for every $b\geq0$, the function $b\mapsto\phi(1,b)$ is strictly increasing on $[0,1]$, so it has at most one zero there. On the other hand,
\begin{align*}
    \phi\left(1,\tfrac13\right)=-\frac{13}{81}<0
    \qquad\text{and}\qquad
    \phi\left(1,\tfrac25\right)=\frac{67}{625}>0,
\end{align*}
which implies the existence of a zero $b_0\in\left(\tfrac13,\tfrac25\right)$. The rest now follows from the strict monotonicity.
\end{proof}

The next step towards Theorem~\ref{thm:C2-renormalizable} is to establish the monotonicity of the maps $b\longmapsto\phi(\la,b)$ and  $\la\longmapsto\la^{-6}\phi(\la,b)$. Both proofs reduce, after the change of variables $\la=t+1$, to the positivity of a polynomial on the interval $t\in[0,1]$, that is, when $1\leq\la\leq2$. Recall that the region $ P_\textup{het}^\la \cap \{\la \geq 2\}$ was already studied by Lemma \ref{lem:f-positive-large-lambda}.

On $ P_\textup{het}^\la \cap \{\la \leq 2\}$ it is no longer enough to inspect the coefficients one by one, because some of them are negative; the following elementary lemma is the substitute we shall use.

\begin{lemma}\label{lem:pol-lower-bound}
Let $p(t)=\sum_{n=0}^{d}c_nt^n$ be a polynomial with real coefficients. If $\sum_{n=0}^{j}c_n>0$ for every $0\leq j\leq d$, then
\begin{align*}
    p(t)\geq\left(\sum_{n=0}^{d}c_n\right)t^d\qquad\text{for every }t\in[0,1].
\end{align*}
In particular, $p(t)>0$ for every $t\in[0,1]$.
\end{lemma}

\begin{proof}
We proceed by induction on the degree $d$. When $d=0$ the inequality reads $c_0\geq c_0$, which is immediate. Assume that the statement holds for polynomials of degree $k$, and let $p$ have degree $k+1$. Applying the induction hypothesis to the truncation $\sum_{n=0}^{k}c_nt^n$, whose partial sums are among those of $p$, we obtain
\begin{align*}
    p(t)=\left(\sum_{n=0}^{k}c_nt^n\right)+c_{k+1}t^{k+1}
    \geq\left(\sum_{n=0}^{k}c_n\right)t^k+c_{k+1}t^{k+1}
\end{align*}
for every $t\in[0,1]$. Since $\sum_{n=0}^{k}c_n>0$ and $t^k\geq t^{k+1}$ for $t\in[0,1]$, it follows that
\begin{align*}
    p(t)\geq\left(\sum_{n=0}^{k}c_n\right)t^{k+1}+c_{k+1}t^{k+1}
    =\left(\sum_{n=0}^{k+1}c_n\right)t^{k+1},
\end{align*}
which is the desired inequality. In particular, $p(t)>0$ for $t\in(0,1]$, because $c_0>0$ by hypothesis.
\end{proof}

We now use Lemma~\ref{lem:pol-lower-bound} to show that, within $P^ \la_{\textup{het}}\cap \{\la \leq 2\}$, the map $\phi$ is strictly increasing in $b$.

\begin{lemma}\label{lem:C2-mono-b}
If $(\lambda, b) \in P_\textup{het}^\la \cap \{\la \leq 2\}$, then $\dfrac{\partial\phi(\la,b)}{\partial b}>0$.
\end{lemma}

\begin{proof}
Substituting $\la=t+1$, the polynomial $\phi$ becomes
\begin{align*}
    \wt\phi(t,b)&=t^8+(8-2b)t^7+(2b^2-10b+26)t^6+(4b^2-14b+44)t^5\\
    &\quad+(8b^3-10b^2+6b+40)t^4+(28b^3-32b^2+34b+16)t^3\\
    &\quad+(4b^4+32b^3-28b^2+34b-2)t^2+(8b^4+16b^3-8b^2+14b-4)t\\
    &\quad+2b^4+4b^3+2b-1 ,
\end{align*}
and therefore its partial derivative with respect to $b$ is the polynomial of degree $7$ in $t$
\begin{align*}
    p(t)=\frac{\partial\wt\phi(t,b)}{\partial b}=\sum_{n=0}^{7}c_nt^n
    &=-2t^7+(4b-10)t^6+(8b-14)t^5+(24b^2-20b+6)t^4 +(84b^2-64b+34)t^3\\
    &\quad+(16b^3+96b^2-56b+34)t^2 +(32b^3+48b^2-16b+14)t+8b^3+12b^2+2 .
\end{align*}
We estimate the partial sums of the coefficients of $p$ for $b\in[0,1]$. Discarding in each of them the cubic monomial, which is nonnegative, and minimizing the quadratic polynomial over
$b\in\mathbb R$, we obtain
\begin{align*}
    c_0&=2+12b^2+8b^3>0,\\
    c_0+c_1&=4\left(4-4b+15b^2+10b^3\right)\geq4\left(4-4b+15b^2\right)\geq\tfrac{224}{15},\\
    \sum_{n=0}^{2}c_n&=2\left(25-36b+78b^2+28b^3\right)\geq2\left(25-36b+78b^2\right)\geq\tfrac{542}{13},\\
    \sum_{n=0}^{3}c_n&=4\left(21-34b+60b^2+14b^3\right)\geq4\left(21-34b+60b^2\right)\geq\tfrac{971}{15},\\
    \sum_{n=0}^{4}c_n&=2\left(45-78b+132b^2+28b^3\right)\geq2\left(45-78b+132b^2\right)\geq\tfrac{1473}{22},\\
    \sum_{n=0}^{5}c_n&=4\left(19-37b+66b^2+14b^3\right)\geq4\left(19-37b+66b^2\right)\geq\tfrac{3647}{66},\\
    \sum_{n=0}^{6}c_n&=2\left(33-72b+132b^2+28b^3\right)\geq2\left(33-72b+132b^2\right)\geq\tfrac{510}{11},\\
    \sum_{n=0}^{7}c_n&=8\left(8-18b+33b^2+7b^3\right)\geq8\left(8-18b+33b^2\right)\geq\tfrac{488}{11}.
\end{align*}
All the partial sums are positive, so Lemma~\ref{lem:pol-lower-bound} gives $p(t)>0$ for every $t\in[0,1]$ and every $b\in[0,1]$. Since $1\leq\la\leq2$ corresponds to $0\leq t\leq1$, we conclude that $\tfrac{\partial\phi(\la,b)}{\partial b}>0$ on the stated region.
\end{proof}

The polynomial $\phi$ is not monotone in $\la$, but the auxiliary function obtained by dividing it by $\la^6$ is, and this is enough for our purposes, since for $\la>0$ the sign of $\la^{-6}\phi$ equals the sign of $\phi$. 

\begin{lemma}\label{lem:C2-mono-lambda}
Let $\Phi(\la,b):=\la^{-6}\phi(\la,b)$. If $(\lambda, b) \in P_\textup{het}^\la \cap \{  b\leq\tfrac25\}$, then $\dfrac{\partial\Phi(\la,b)}{\partial\la}>0$.
\end{lemma}

\begin{proof}
Dividing $\phi$ by $\la^6$ we obtain
\begin{align*}
    \Phi(\la,b)&=\la^2-2b\la+\left(4b+2b^2-2\right)+\left(4b-8b^2\right)\la^{-1}
    +\left(-4b+8b^3\right)\la^{-2}\\
    &\quad+\left(8b^2-4b^3\right)\la^{-3}+\left(-2b^2-4b^3+4b^4\right)\la^{-4}
    +4b^3\la^{-5}-2b^4\la^{-6}.
\end{align*}
Since $\la>0$, multiplying by $\la^7$ does not change the sign of $\tfrac{\partial\Phi}{\partial\la}$, so for convenience we work with
\begin{align*}
    \la^7\frac{\partial\Phi(\la,b)}{\partial\la}
    &=2\la^8-2b\la^7+\left(8b^2-4b\right)\la^5+\left(8b-16b^3\right)\la^4\\
    &\quad+\left(-24b^2+12b^3\right)\la^3+\left(8b^2+16b^3-16b^4\right)\la^2
    -20b^3\la+12b^4 .
\end{align*}
Substituting $\la=t+1$, this becomes the polynomial
\begin{align*}
    q(t,b)=\sum_{n=0}^{8}c_nt^n
    &=2t^8+(16-2b)t^7+(56-14b)t^6+\left(8b^2-46b+112\right)t^5+\left(-16b^3+40b^2-82b+140\right)t^4\\
    &\quad
    +\left(-52b^3+56b^2-78b+112\right)t^3 +\left(-16b^4-44b^3+16b^2-34b+56\right)t^2 \\[1ex]
    &\quad+\left(-32b^4-16b^3-16b^2-2b+16\right)t +\left(-4b^4-8b^3-8b^2+2b+2\right).
\end{align*}
Note that all coefficients are positive for $b\in\left[0,\tfrac25\right]$. Indeed, discarding in each coefficient the monomials with positive coefficient and evaluating the remaining decreasing polynomial at $b=\tfrac25$, we obtain
\begin{align*}
    c_0&=2+2b-8b^2-8b^3-4b^4\geq\left.\left(2-8b^2-8b^3-4b^4\right)\right|_{b=2/5}
    =\tfrac{66}{625},\\
    c_1&=16-2b-16b^2-16b^3-32b^4\geq\tfrac{6748}{625},\\
    c_2&=56-34b+16b^2-44b^3-16b^4
    \geq\left.\left(56-34b-44b^3-16b^4\right)\right|_{b=2/5}=\tfrac{24484}{625},\\
    c_3&=112-78b+56b^2-52b^3
    \geq\left.\left(112-78b-52b^3\right)\right|_{b=2/5}=\tfrac{9684}{125},\\
    c_4&=140-82b+40b^2-16b^3
    \geq\left.\left(140-82b-16b^3\right)\right|_{b=2/5}=\tfrac{13272}{125},\\
    c_5&=112-46b+8b^2>0,\\
    c_6&=56-14b>0,\\
    c_7&=16-2b>0,\\
    c_8&=2 .
\end{align*}
Hence $q(t,b)>0$ for every $t\geq0$ and every $b\in\left[0,\tfrac25\right]$, which corresponds to $(\lambda, b) \in P_\textup{het}^\la \cap \{  b\leq\tfrac25\}$. Since $\la^7>0$, we conclude that $\tfrac{\partial\Phi(\la,b)}{\partial\la}>0$ on the stated region.
\end{proof}

\begin{proof}[Proof of Theorem~\ref{thm:C2-renormalizable}]
We apply Lemma~\ref{lem:curve} to $F=\phi$ with $k=6$, so that $\wt F=\Phi$, and with $\la_0=\sqrt2$ and $b_0=b_{2,\mathrm{re}}<\tfrac25$, the constant provided by Lemma~\ref{lem:f-lambda1}. Hypotheses (i) and (ii) are Lemmas~\ref{lem:C2-mono-lambda} and~\ref{lem:C2-mono-b}. For hypothesis (iii), we have $\phi\left(\sqrt2,0\right)=0$ by Lemma~\ref{lem:f-tent}; if $\sqrt2\leq\la\leq2$, then $\phi(\la,b)\geq\phi(\la,0)\geq0$ by Lemmas~\ref{lem:C2-mono-b} and~\ref{lem:f-tent}; and if $\la\geq2$, then $\phi(\la,b)>0$ by Lemma~\ref{lem:f-positive-large-lambda}. Hypothesis (iv) is Lemma~\ref{lem:f-lambda1}. Let $\la_{2,\mathrm{re}}:=\la_*$ be the decreasing analytic bijection given by Lemma~\ref{lem:curve}. Since $f_{\la,b}$ is period-doubling renormalizable if and only if $\phi(\la,b)<0$, for $b>0$ this is the stated equivalence. Finally, to show $\mathrm{graph}(\la_{2,\mathrm{re}})\subset P_{\textup{het}}^\la$, it suffices to note that $2b < 1 < \la_{2,\mathrm{re}}(b) $ for $0< b<b_{2,\mathrm{re}}$.
\end{proof}

\subsection{The polynomial \texorpdfstring{$\psi$}{psi} and the proof of Theorem \texorpdfstring{\ref{thm_3trapcurve}}{3.10}}\label{sec:estimatepsi}\label{sec:monotonicitypsi}\label{sec:proof3trap}

Now, we study the sign of $\psi$ on distinguished subsets of $P_{\textup{het}}^\la$: the segments $\{b=0\}$ and $\{\la=1\}$.

\begin{lemma}[\textbf{Segment $\{b=0\}$}]\label{lem_psi_b0}
    If $b=0$, then $\psi(\la,0) = \la^{2}\bigl(\la^{3}-2\la-2\bigr)$. In
    particular, for $\la \ge 1$,
    \begin{enumerate}
        \item $\psi(\la,0)<0$ when $\la<\la_3$;
        \item $\psi(\la,0)=0$ when $\la=\la_3$;
        \item $\psi(\la,0)>0$ when $\la>\la_3$.
    \end{enumerate}
\end{lemma}

\begin{proof}
    Setting $b=0$ in the definition of $\psi$ leaves only the three monomials $\la^{5}-2\la^{3}-2\la^{2}$. Writing $g(\la)=\la^{3}-2\la-2$, we have $\la^{5}-2\la^{3}-2\la^{2}=\la^2g(\la)$. Moreover, one has $g(1)=-3<0$ and $g'(\la)=3\la^{2}-2>0$ for $\la \ge 1$, so $g$ is strictly increasing on $[1,\infty)$ and $\la_3$ is its only root there.
\end{proof}

The following lemma gives the constant $b_{3,\mathrm{trap}}$ used in Theorem \ref{thm_3trapcurve}.
\begin{lemma}[\textbf{Segment $\{\la=1\}$}]\label{lem_psi_la1}
    There exists a unique $b_{3,\mathrm{trap}} \in (0,1)$ such that $\psi(1,b_{3,\mathrm{trap}})=0$. Moreover, $\psi(1,\, \cdot)$ changes sign exactly at $b_{3,\mathrm{trap}} $, that is,
    $$\psi(1,b)<0 \quad \text{for } 0\le b<b_{3,\mathrm{trap}} \qquad \text{and}\qquad \psi(1,b)>0 \quad \text{for } b_{3,\mathrm{trap}} <b \le 1.$$
\end{lemma}

\begin{proof}
    Evaluating $\psi$ at $\la=1$ gives $\psi(1,b)= 8b^2 + 8b -3$. In particular one has $\psi(1,0)<0$. Moreover, $$\frac{\partial\psi(1,b)}{\partial b}= 16b+8,$$
    therefore, the map $b \mapsto \psi(1,b)$ is strictly increasing for $b\geq0$ and $b_{3,\mathrm{trap}}$ is its unique root in $(0,1)$.
\end{proof}

The last ingredients to prove Theorem \ref{thm_3trapcurve} are analogs of monotonicity lemmas as we had in Section \ref{sec:monotonicityphi}.

\begin{lemma}\label{lem_psi_db}
    If $(\la,b) \in P_{\mathrm{het}}^\la$, then $\frac{\partial \psi(\la,b)}{\partial b}>0$.
\end{lemma}
\begin{proof}
    It is enough to observe that every coefficient of $\frac{\partial \psi(\la,b)}{\partial b}= \frac{\partial\psi}{\partial b}(\la,b) = 8b\la+8b+4\la^3+4\la^2$ is positive.
\end{proof}

\begin{lemma}\label{lem_Psi_monotone}
    Let $\Psi(\la,b) := \la^{-2}\psi(\la,b)$. If $(\la,b) \in P^\la_{\mathrm{het}} \cap \left\{b \leq \tfrac{1}{2}\right\}$, then $\frac{\partial \Psi(\la,b)}{\partial \la} > 0$.
\end{lemma}

\begin{proof}
    Dividing $\psi$ by $\la^2$ we obtain
    $$\Psi(\la,b)=\la^{3}-2\la-2+4b\la+4b+4b^{2}\la^{-1}+4b^{2}\la^{-2}.$$

    Since $\la>0$, multiplying by $\la^3$ does not change the sign of $\frac{\partial\Psi}{\partial\la}$, so for convenience we work with
    $$\la^3\frac{\partial \Psi(\la,b)}{\partial \la}= 3\la^{5}+(4b-2)\la^{3}-4b^{2}\la-8b^{2}.$$

    Recall that for $(\la,b) \in P_{\mathrm{het}}^\la$ one has $\la > \max\{1,2b\}$. Hence, for $(\la,b) \in P^\la_{\mathrm{het}} \cap \left\{b \leq \tfrac{1}{2}\right\}$ we have $\la>1$. Moreover, for $\la>1$ and $0\le b\le \tfrac{1}{2}$, one has $8b^2\le 4b\la^3$ and $4b^2\le 1$. Therefore, we have
    $$\la^3\frac{\partial \Psi(\la,b)}{\partial \la} \geq 3\la^{5}-2\la^{3}-\la,$$
    which is positive for $\la>1$.
\end{proof}

\begin{proof}[Proof of Theorem \ref{thm_3trapcurve}]
We apply Lemma~\ref{lem:curve} to $F=\psi$ with $k=2$, so that $\wt F=\Psi$, and with $\la_0=\la_3$ and $b_0=b_{3,\mathrm{trap}}=\frac{\sqrt{10}-2}{4}<\tfrac25$, the constant provided by Lemma~\ref{lem_psi_la1}. Hypotheses (i) and (ii) are Lemmas~\ref{lem_Psi_monotone} and~\ref{lem_psi_db}. For hypothesis (iii), we have $\psi(\la_3,0)=0$ by Lemma~\ref{lem_psi_b0}, and if $\la\geq\la_3$, then $\psi(\la,b)\geq\psi(\la,0)\geq0$ by Lemmas~\ref{lem_psi_db} and~\ref{lem_psi_b0}. Hypothesis (iv) is Lemma~\ref{lem_psi_la1}. Let $\la_{3,\mathrm{trap}}:=\la_*$ be the decreasing analytic bijection given by Lemma~\ref{lem:curve}. By \eqref{eq_r3_uinf}, the map $f_{\la,b}$ satisfies the $3$-trapping condition if and only if $\psi(\la,b)<0$, so for $b>0$ this is the stated equivalence. Finally, to show $\mathrm{graph}(\la_{3,\mathrm{trap}}) \subset P^\la_{\mathrm{het}}$, it suffices to note that $2b < 2b_{3,\mathrm{trap}} = \frac{\sqrt{10}-2}{2} < 1 < \la_{3,\mathrm{trap}}(b)$ for $0 < b < b_{3,\mathrm{trap}}$.
\end{proof}

\subsection{Proof of Theorem \texorpdfstring{\ref{thm_b_quarter}}{3.15}}\label{sec:proof_b_quarter}
\begin{proof}[Proof of Theorem \ref{thm_b_quarter}]
For $b\in\left[\tfrac15,\tfrac14\right]$ let $\lambda_*(b):=\lambda\left(k_{3,\mathrm{bif}}(b),b\right)$. We will show that $\phi\left(\lambda_*(b),b\right)<0$ and $\psi\left(\lambda_*(b),b\right)<0$ for every such $b$, by bounding $\lambda_*(b)$ from above and using the monotonicity of $\phi$ and $\psi$. We observe that $k_{3,\mathrm{bif}}(b)$ is decreasing on $\left[\tfrac15,\tfrac14\right]$, and since $\lambda(a,b)$ is increasing in $a$ and decreasing in $b$, we conclude that the function $\lambda_*$ is decreasing on $\left[\tfrac15,\tfrac14\right]$. Hence, $\lambda_*(\tfrac15)\ge\la_*(b)$ for every $b \in [\tfrac15,\tfrac14]$. Unfortunately, both $\phi$ and $\psi$ are positive at $\left(\lambda_*\bigl(\tfrac15\bigr),\tfrac14\right)$, so we need to split the interval at the auxiliary value $b=\tfrac9{40}$, obtaining a bound for $\lambda_*$ on $\left[\tfrac15,\tfrac{9}{40}\right]$ and on $\left[\tfrac{9}{40},\tfrac14\right]$ separately.

By direct computations one has
\[
  k_{3,\mathrm{bif}}\bigl(\tfrac15\bigr)=\frac75,
  \qquad
  k_{3,\mathrm{bif}}\bigl(\tfrac{9}{40}\bigr)=\frac{31+\sqrt{6245}}{80},
  \qquad
  k_{3,\mathrm{bif}}\bigl(\tfrac14\bigr)=\frac{3+\sqrt{61}}{8}.
\]
By estimating $\sqrt{6245}$ from above and $\sqrt{61}$ from below, we obtain
\[
  k_{3,\mathrm{bif}}\bigl(\tfrac{9}{40}\bigr)<\frac{31+80}{80}=\frac{111}{80}
  \qquad\text{and}\qquad
  k_{3,\mathrm{bif}}\bigl(\tfrac14\bigr)>\frac{3+7}{8}=\frac54 .
\]
In particular, for every $b \in [\tfrac15,\tfrac14]$, it holds that
\[
  k_{\mathrm{het}}(b)\le1<k_{\mathrm{hyp}}(b)\le\tfrac54<k_{3,\mathrm{bif}}(b),
\]
and hence $\left(k_{3,\mathrm{bif}}(b),b\right)\in P_{\mathrm{het}}$.

We now bound $\lambda_*$. Since $\la_*$ is decreasing, the estimates above give
\begin{align*}
  1<\lambda_*(b)&\le\lambda_*\bigl(\tfrac15\bigr)=\frac{7+\sqrt{29}}{10}=\frac{35+\sqrt{725}}{50}<\frac{35+27}{50}=\frac{31}{25}
  &&\text{for } b\in\left[\tfrac15,\tfrac{9}{40}\right],\\
  1<\lambda_*(b)&\le\lambda_*\bigl(\tfrac{9}{40}\bigr)<\lambda\bigl(\tfrac{111}{80},\tfrac{9}{40}\bigr)=\frac{111+81}{160}=\frac65
  &&\text{for } b\in\left[\tfrac{9}{40},\tfrac14\right].
\end{align*}

Thus $\lambda_*(b)<\tfrac{31}{25}$ and $b\le\tfrac{9}{40}$ on the first interval, while $\lambda_*(b)<\tfrac65$ and $b\le\tfrac14$ on the second one. Since, by Lemmas~\ref{lem:C2-mono-b} and~\ref{lem_psi_db}, $\phi$ and $\psi$ are increasing in $b$, and $\Phi$ and $\Psi$, which have the same signs as $\phi$ and $\psi$, are increasing in $\lambda$ by Lemmas~\ref{lem:C2-mono-lambda} and~\ref{lem_Psi_monotone}, it suffices to prove that $\phi$ and $\psi$ are negative at $\left(\tfrac{31}{25},\tfrac{9}{40}\right)$ and at $\left(\tfrac65,\tfrac14\right)$. Direct computations give
\[
  \phi\bigl(\tfrac{31}{25},\tfrac{9}{40}\bigr)=-\frac{1282994598047}{2^{11}\cdot5^{16}}<0
  \qquad\text{and}\qquad
  \psi\bigl(\tfrac{31}{25},\tfrac{9}{40}\bigr)=-\frac{7879323}{2\cdot5^{10}}<0 ,
\]
\[
  \phi\bigl(\tfrac65,\tfrac14\bigr)=-\frac{4953097}{5\cdot10^{7}}<0
  \qquad\text{and}\qquad
  \psi\bigl(\tfrac65,\tfrac14\bigr)=-\frac{1621}{12500}<0 .
\]
Therefore, $\phi\left(\lambda_*(b),b\right)<0$ and $\psi\left(\lambda_*(b),b\right)<0$ for every $b\in\left[\tfrac15,\tfrac14\right]$, and consequently \[\left(k_{3,\mathrm{bif}}(b),b\right)\in P_{2,\mathrm{re}}\cap P_{3,\mathrm{trap}}\cap\kappa_{3,\mathrm{bif}}.\qedhere\]
\end{proof}
\section*{Declaration of generative AI and AI-assisted technologies in the writing process}
The work on this paper started in 2021, as a collaboration of the first and second named authors, parallel to the work of the second author on \cite{Ou22}, motivated by computer simulations done with {\it Mathematica}. This constituted roughly 45\% of the work. After the departure of the second named author from Kraków, the third and fourth named authors joined the project and continued the work with the first author, together contributing about 50\%. This resulted in a preprint that had all the results and proofs written without any input from AI. Subsequently, in the Fall of 2026, for the remaining 5\%, Claude was used to proofread, improve exposition and writing, identify gaps in the arguments, and recreate hand-drawn figures in computer graphics, that was followed by final revisions by the authors.  

\bibliographystyle{plain} 
\bibliography{references,new-references}

 \end{document}